\documentclass[11pt]{amsart}
\usepackage{amssymb,amsfonts}
\usepackage{enumitem}
\usepackage{mathrsfs}
\usepackage{tikz}
\usepackage{cite}
\usepackage{hyperref}
\usepackage{color}
\usepackage{fullpage}
\usepackage{eucal}
\usepackage{thmtools}
\newcommand{\un}{\mathbf{1}}
\newcommand{\re}{\textup{Re}}  %real part

\newcommand{\cA}{\mathcal A}
\newcommand{\cB}{\mathcal B}
\newcommand{\cC}{\mathcal C}
\newcommand{\cD}{\mathcal D}

\newcommand{\cR}{\mathcal R}

\newcommand{\fA}{\mathfrak A}
\newcommand{\balpha}{\boldsymbol{\alpha}} % vector of controls (\alpha^1,\ldots,\alpha^m)
\newcommand{\bbeta}{\boldsymbol{\beta}}
\newcommand{\bgamma}{\boldsymbol{\gamma}}
\newcommand{\bsigma}{\boldsymbol{\sigma}} % family of noise coefficients
\newcommand{\sfE}{\mathsf E}

\newcommand{\bbb}{\mathbb B}
\newcommand{\ccc}{\mathbb C}    %% complex numbers

\newcommand{\hhh}{\mathbb H}

\newcommand{\kkk}{\mathbb K}
\newcommand{\mmm}{\mathbb M}
\newcommand{\nnn}{\mathbb N}  %% natural numbers

\newcommand{\qqq}{\mathbb Q} %% rational numbers
\newcommand{\rrr}{\mathbb R}    %% real numbers

\newcommand{\www}{\mathbb W}

\newcommand{\llangle}{\langle\!\langle}
\newcommand{\rrangle}{\rangle\!\rangle}

\newcommand{\dd}{\mathrm{d}} % upright differential
\newcommand{\id}{\begin{tikzpicture}
\draw (0.05, 0) --(0.05, 0.21);
\draw (0.09, 0) -- (0.09, .25);
\draw (0, 0) -- (0.15, 0);
\draw (0.09, .25) -- (0.02, .18);

\end{tikzpicture}  } %blackboard 1

\newcommand{\Lag}{\mathscr{L}}  %Lagrangian
\newcommand{\Act}{\mathscr{A}}  %Action (could also by mathscr{S})
\newcommand{\Val}{\mathscr{V}}  %Value function
\newcommand{\Fin}{\mathscr{G}}  %Final cost
\newcommand{\Run}{\mathscr{F}}  %State-dependent running cost

\def\XXint#1#2#3{{\setbox0=\hbox{$#1{#2#3}{\int}$ }
\vcenter{\hbox{$#2#3$ }}\kern-.6\wd0}}

\newtheorem{thm}{Theorem}[section]
\newtheorem{cor}[thm]{Corollary}
\newtheorem{prop}[thm]{Proposition}
\newtheorem{lem}[thm]{Lemma}

\theoremstyle{definition}
\newtheorem{defn}[thm]{Definition}

\newtheorem{exmp}[thm]{Example}
\newtheorem{exmps}[thm]{Examples}
\newtheorem{notn}[thm]{Notation}

\theoremstyle{remark}
\newtheorem{rem}[thm]{Remark}

\numberwithin{equation}{section}
\AtBeginDocument{\let\origtheHequation\theHequation}
\newcommand{\Htag}[1]{\def\theHequation{tag.#1}}
\newcommand{\Hreset}{\let\theHequation\origtheHequation}

\newcommand{\ind}{\mathfrak i}

\title[Relaxed Liouville--von Neumann control]{Optimal control of the Liouville--von Neumann equation in tracial von Neumann algebras via relaxation}
\author{John Seale Hopper and Oliver Tse}
\date{\today}

\begin{document}
\begin{abstract}
    We study optimal control of the Liouville--von Neumann equation in tracial von Neumann algebras, with a time-dependent Hamiltonian as the control. We prove that the equation is well-posed, both with and without free multiplicative noise, for controls that are square-integrable in time and take values in unbounded operators. In infinite dimensions, the direct method of the calculus of variations fails; we instead use a relaxation based on convergence in law. For running costs $\Run(X, U)+\frac12\|\alpha-\gamma\|^2_2$ and final costs $\Fin(X, U)$ that are continuous with respect to the joint law of the variables and data, minimizers exist in a larger von Neumann algebra, with no change in the value. This result holds with ambient noise and, for bounded, time-regularized controls, with regulator noise. As applications, we characterize geodesics on the unitary group of a tracial von Neumann algebra and show that, without noise and for smooth costs, relaxed minimizers lie in the original algebra either at all times or at no time. Finally, we give an example on the hyperfinite II$_1$ factor with convex costs in which no minimizer exists in the original algebra, showing that the relaxation cannot be avoided.
\end{abstract}
\maketitle
%\tableofcontents

\section{Introduction}

 We are concerned with the Liouville--von Neumann equation, which describes the evolution of a density operator $X_t$ in the Schr\"odinger picture under a time-dependent Hamiltonian $\alpha_t$:
\begin{equation}\label{eq:neumannctrl}
    \dd X_t = -i[\alpha_t, X_t]\,\dd t,\qquad X_0\ \text{given}.
\end{equation}
The evolution is generated by the propagator $U_t$, which solves the Schr\"odinger equation
\begin{equation}\label{eq:neumanunitary}
    \dd U_t = -i\alpha_tU_t\,\dd t,\qquad U_0 = \un_{\cA},
\end{equation}
and the two equations are connected by the change of variables
\begin{equation}\label{eq:neumannchangeovari}
    X_t = U_tX_0U_t^*.
\end{equation}

We regard $\alpha$ as a control, chosen to minimize an action of the form
\begin{equation*}
    \Act(\alpha) =\int_0^T\Lag(\alpha_t, X_t, U_t)\,\dd t + \Fin (X_T, U_T),\qquad \Lag(\alpha, X, U) := \Run(X, U) + \frac12\|\alpha-\gamma\|_2^2,
\end{equation*}
with running cost $\Lag$ and final cost $\Fin$. The running cost consists of a state-dependent part $\Run$ and the control cost $\frac12\|\alpha-\gamma\|_2^2$, where $\gamma$ is a fixed reference Hamiltonian, the control that incurs no cost. Our main results assume this quadratic control cost. Such problems are the subject of quantum optimal control \cite{glaser2015training, koch2022quantum, brif2010control, dalessandro2021introduction}, with applications such as pulse design in NMR \cite{khaneja2005optimal} and pulse-based quantum computing \cite{intropulsebased, magann2021pulses, Tsepulsebased}.

In practice, the evolution is perturbed by noise \cite{breuer2002theory, wiseman2009quantum}, and we treat the noisy equations in a general framework. We model the noise by freely independent free Brownian motions, which are the large-dimensional limits of Hermitian matrix Brownian motions. They enter multiplicatively through anti-commutators $\{x, y\}:=xy+yx$. We consider two types of noise sources:
	\begin{enumerate}
		\item \emph{Ambient} noises $B^k$, $k\in I_A$, which are inherent to the experimental setup, and whose coefficients $\sigma^k$ are fixed operators, possibly time-dependent. Together with an uncontrolled drift $\sigma^0$, they form the uncontrolled family $\bsigma$.
		\item \emph{Regulator} noises $B^\ell$, $\ell\in I_R$, which model errors in the implementation of the controls. There are several controls $\alpha^{\ell}$, $\ell\in I_R$, each applied with a noise proportional to itself, with coefficient $\kappa_\ell\alpha^{\ell}$ for a fixed intensity $\kappa_\ell\in\rrr$. The total control Hamiltonian is $\alpha^0:=\sum_{\ell\in I_R}\alpha^{\ell}$.
	\end{enumerate}
The propagator then solves the \emph{free stochastic Schr\"odinger equation}
\Htag{SSE.intro}\begin{equation}\label{eq:introcontrolled}\tag{\textrm{SSE}}
    \dd U_t = -i\bigl(\dd M_t+(\sigma^0_t+\alpha^0_t)\,\dd t\bigr)U_t-\frac12\mathsf{G}_t\,U_t\,\dd t,\qquad U_0=\un_{\cA},
\end{equation}\Hreset
and the state solves the \emph{stochastic Liouville--von Neumann equation}
\Htag{SLvN.intro}\begin{equation}\label{eq:introcontrolledX}\tag{\textrm{SLvN}}
    \dd X_t = -i\bigl[\dd M_t+(\sigma^0_t+\alpha^0_t)\,\dd t, X_t\bigr]+\mathsf{L}_t(X_t)\,\dd t,\qquad X_0\ \text{given},
\end{equation}\Hreset
with the total noise
\[
    \dd M_t:=\sum_{k\in I_A}\bigl\{\sigma^k_t, \dd B^k_t\bigr\}+\sum_{\ell\in I_R}\kappa_\ell\bigl\{\alpha^\ell_t, \dd B^\ell_t\bigr\}.
\]
Writing $a_1, a_2, \ldots$ for the noise coefficients $\sigma^k_t$ and $\kappa_\ell\alpha^\ell_t$, the It\^o correction $\mathsf{G}_t:=\sum_{j}\mathsf{J}_{a_j}(\un_{\cA})$ keeps a solution $U$ of \eqref{eq:introcontrolled} unitary, so that \eqref{eq:neumannchangeovari} still holds, and
\[
	\mathsf{L}_t(X):=\sum_{j}\Bigl(\mathsf{J}_{a_j}(X)-\frac12\{\mathsf{J}_{a_j}(\un_{\cA}), X\}\Bigr)
\]
is a Lindbladian, where $\mathsf{J}_a(Y):=\tau(Y)a^2+2\tau(aY)a+\tau(a^2Y)\un_{\cA}$. Both the drift and noise terms depend on the controls, which enter quadratically through $\mathsf{G}$ and $\mathsf{L}$. With background Hamiltonians $\gamma^\ell$, $\ell\in I_R$, the running cost then becomes
\[
	\Lag(\balpha, X, U) := \Run(X, U) + \frac12\sum_{\ell\in I_R}\|\alpha^{\ell}-\gamma^\ell\|_2^2.
\]
%\[
%    \Act(\balpha)=\int_0^T\biggl(\Run(X_t, U_t)+\frac12\sum_{\ell\in I_R}\|\alpha^\ell_t-\gamma^\ell\|_2^2\biggr)\dd t+\Fin(X_T, U_T).
%\]
Without any noise, \eqref{eq:introcontrolled} and \eqref{eq:introcontrolledX} reduce to \eqref{eq:neumanunitary} and \eqref{eq:neumannctrl}.

We also consider an \emph{ensemble} of $d$ states $X=(X^{(\ind)})_{1\leq\ind\leq d}$ driven by the same controls. This makes the theory more applicable to non-commutative probability, where $d$-tuples of states generalize $d$-dimensional measures. Control $\alpha^\ell$ acts on state $\ind$ with coupling weight $c_{\ell, \ind}\geq 0$, so state $\ind$ follows \eqref{eq:introcontrolled} and \eqref{eq:introcontrolledX} with drift $\sigma^{0, \ind}+\sum_{\ell}c_{\ell, \ind}\alpha^\ell$, ambient coefficients $\sigma^{k, \ind}$ and regulator coefficients $\kappa_\ell c_{\ell, \ind}\alpha^\ell$. The $d$ equations are decoupled. The states interact only through the shared controls and through the costs $\Run(X, U)$ and $\Fin(X, U)$, which depend on the $d$-tuples $X$ and $U=(U^{(\ind)})_{1\leq\ind\leq d}$. For simplicity, we write such tuples without the index and let all operations act componentwise, so that, for instance, $X_t=U_tX_0U_t^*$.

The systems of interest are large: in quantum chemistry, the relevant matrix algebras can have dimensions on the order of Avogadro's number, and quantum computers continue to grow. Moreover, finite-dimensional approximations are justified only once the infinite-dimensional problem is understood. Infinite-dimensional bilinear control systems also behave differently from their finite-dimensional counterparts. For instance, they are not exactly controllable with scalar controls \cite{ball1982controllability}. See also \cite{borzi2017formulation} for quantum control problems in infinite dimensions. We therefore work in tracial von Neumann algebras $(\cA, \tau)$. They include matrix algebras as a special case, and their non-commutative Lebesgue spaces $L^p(\cA)$ can accommodate unbounded operators, including many Hamiltonians of interest. They are also non-commutative probability spaces.

\subsection{Why relaxation}

In finite dimensions, compactness guarantees the existence of minimizers. In infinite dimensions, however, the direct method of the calculus of variations fails for both the state and control variables. For the states, sets of unitaries are relatively compact only in the weak operator topology (WOT), and weak limits of unitaries need not be unitary. For the controls, the action is not lower semicontinuous under weak convergence, since the equations are nonlinear in the control. In particular, convexity of the costs does not necessarily provide existence, in contrast to linear dynamics. Already on Hilbert spaces, control problems can fail to have minimizers even when they are fairly regular \cite{gomes2015minimizers}. In classical probability, the existence of minimizers, such as those that give Nash equilibria and solutions of Euler--Poisson equations \cite{gangbo2009euler, CardaliaguetMFG}, often relies on compactness in the space of laws \cite{ambrosio2008hamiltonian, gangbo2014weak, nurbekyan2012weak}.

We follow the same idea and use the fact that laws of bounded families of operators are compact under convergence in law, i.e., convergence of all moments. Along a minimizing sequence, the joint laws of the bounded quantities converge after passing to a subsequence, and the limit law is realized in a larger von Neumann algebra $\cB\supseteq\cA$ by the GNS construction. The limit minimizes the same problem in $\cB$, and passing to $\cB$ does not lower the value. This is a relaxation in the sense of the calculus of variations, i.e., of $\Gamma$-convergence \cite{braidesGamma}, with convergence in law as the underlying notion of convergence, and it is the analog of weak solutions in stochastic control and of Young measures. Relaxation in this sense does not seem to have been used for von Neumann algebras before.

\subsection{Main results}

We present the results in the order in which they are proved. After establishing well-posedness, we first carry out the relaxation procedure for the fixed-endpoint problem on the unitary group, and then for general costs and free noise.

\subsubsection*{Well-posedness of the state equation.} In Section~\ref{sec:wellpossed}, we show that \eqref{eq:introcontrolled} and \eqref{eq:introcontrolledX} are well-posed for progressively measurable controls in $L^2([0, T], L^2(\cA)_{sa})$, including the noiseless equations \eqref{eq:neumannctrl} and \eqref{eq:neumanunitary}. We consider multiplicative noise $\sum_k\{\sigma^k_t, \dd B^k_t\}$ with progressively measurable coefficients $\sigma^k\in L^2([0, T], L^2(\cA)_{sa})$, which covers both ambient and regulator noise. In every case, we obtain the existence of unitary solutions, uniqueness among bounded solutions, and continuous dependence on the control and the coefficients in $L^2([0, T], L^2(\cA))$ (cf.\ Sections~\ref{sec:wellposedunitary} and~\ref{sec:wellposedvN}). 

Without noise, the solutions are additionally unique among all continuous solutions, the propagator is absolutely continuous and depends Lipschitz continuously on the control, and so does the state for bounded initial states (cf.\ Corollaries~\ref{cor:noiselessunitary} and~\ref{cor:noiselessvN}). The proofs follow the Picard--Lindel\"of scheme, with an energy identity in place of Gr\"onwall's inequality to handle unbounded controls. Throughout Section~\ref{sec:wellpossed}, we take $d=1$ and drop $c_{\ell,\ind}$, since well-posedness of the $d$-tuple follows from well-posedness of each component.

\subsubsection*{Geodesics on the unitary group.} The first application of the relaxation is the noiseless fixed-endpoint problem without running cost, i.e., the problem of geodesics.
\begin{restatable}{thm}{Unitgeo}\label{prop:Unitgeo}
    Let $\cA$ be a tracial von Neumann algebra with separable pre-dual, and let $V_0, V_1\in \mathscr{U}(\cA)$. Then
    \[
    	\inf\biggl\{ \frac12\int_0^1 \|\dot{U}_t\|_{L^2(\cA)}^2\,\dd t \,:\, U\in AC_2([0, 1], \mathscr{U}(\cA)),\ U_0=V_0,\ U_1=V_1\biggr\}
    \]
    is attained by $U_t = e^{-i\alpha t}V_0$ for some $\alpha\in \cA_{sa}$ with $\|\alpha\|_\infty\leq \pi$.
\end{restatable}
The statement is expected, with geodesics given by the exponential map and the logarithm as control. Geodesics on the unitary group measure the complexity of quantum computations \cite{nielsen2006quantum}, and are closely related to time-optimal control \cite{khaneja2001time}. The difficulty is in the proof: a small change in the control can change the endpoint a lot, and the Baker--Campbell--Hausdorff formula makes competitors hard to compare directly. We first find a minimizer in a relaxation $\cB$ (Proposition~\ref{prop:geodrelax}). The Euler--Lagrange equation in $\cB$ (Lemma~\ref{lem:EulerLag}) shows that the control is constant, and its value is then attained by the logarithm in $\cA$ itself (Theorem~\ref{thm:unitarygeo}). 

In \cite[Theorem 5.1]{FeeVisc}, minimizers of similar problems were shown to be constant controls, assuming that minimizers exist. The relaxation removes this assumption. The same tools apply to $d=1$, $c_{\ell, \ind}=1$, and final cost $\langle X_T, H\rangle$ for a fixed observable $H\in\cA_{sa}$ and a bounded initial state $X_0\in\cA_{sa}$. Since $H$ evolves in the Heisenberg picture as $U_t^*HU_t$, and $\langle X_T, H\rangle=\tau(X_TH)=\tau(X_0U_T^*HU_T)$, this is the expected value of $H$ at time $T$, which we can compute in either picture. The problem reads
\begin{equation} \label{eq:introfixedpoint}
    \inf_{\alpha\in L^2([0, T], L^2(\cA)_{sa})} \biggl\{\frac12\int_0^T\|\alpha_t-\gamma\|_2^2\,\dd t +\langle X^\alpha_T, H\rangle\biggr\},\qquad \dot{X}^\alpha_t = -i[\alpha_t, X^\alpha_t],\quad X^\alpha_0=X_0.
\end{equation}
For $T<1/(4\|H\|_\infty\|X_0\|_\infty)$, Proposition~\ref{prop:contractmin} shows that the infimum is attained in $\cA$ itself, by a unique control.

\subsubsection*{Existence of relaxed minimizers.} Our general relaxation result extends this approach to general costs and to ambient noise. Let $\cA:=\cA_0*W^*(\{B^k_r: r\in[0, T],\ k\in I_A\})$ be the free product of a tracial von Neumann algebra $\cA_0$ with separable pre-dual and freely independent free Brownian motions $B^k$, equipped with its natural filtration $(\cA_t)$, and consider \eqref{eq:introcontrolled} and \eqref{eq:introcontrolledX} with ambient noise only, with bounded progressively measurable coefficients $\sigma^{k, \ind}$. Each state $\ind$ now has its own control $\alpha^{(\ind)}$ in the drift, so the noise coefficients do not depend on the control, and the control cost is $\frac12\|\alpha-\gamma\|_{L^2(\cA)^d}^2$.

\begin{thm}[Relaxed minimizers with ambient noise, cf.\ Theorem~\ref{thm:genrelax}]
    Let $\gamma\in L^2(\cA_0)_{sa}^d$ and $X_0\in L^\infty(\cA_0)_{sa}^d$, and let $\Run$ and $\Fin$ be bounded below and continuous with respect to the joint law of $(X, U)$ with the data in $\cA_0$. 
    
    Then there are a tracial von Neumann algebra $\cB$ with a trace-preserving inclusion $\imath:\cA\hookrightarrow\cB$ and a filtration $(\cB_t)\supseteq(\cA_t)$ for which the $B^k$ remain freely independent free Brownian motions, such that the infimum of $\Act$ over progressively measurable controls is attained in $\cB$ and has the same value in $\cA$ and in $\cB$. 
\end{thm}
The dependence on more than the individual laws of the states is essential. Since each $X_t^{(\ind)}$ is unitarily conjugate to $X_0^{(\ind)}$, a cost depending only on the law of a single $X_T^{(\ind)}$ would be constant. The cost may instead depend on the joint law of the states with each other and with $\cA_0$ (see Remark~\ref{rem:genrelaxcosts} for examples). The `relaxed' algebra $\cB$ is constructed from a minimizing sequence and depends on the problem. Its filtration is generated by $\cA_t$ and the optimal path up to time $t$, as for weak solutions in stochastic control. In the proof, we remove the ambient noise by passing to the interaction picture, so only a noiseless path has to converge in law. Existence of minimizers was left open in \cite[Section 5.3]{FeeVisc}, and the theorem makes Euler--Lagrange equations available at a minimizer in $\cB$.

\medskip
For regulator noise, the control multiplies the noise and cannot be removed by passing to the interaction picture. Fast oscillations of the control can then produce noise without drift in the limit, so the limit is not of the controlled form. We therefore restrict to bounded controls and penalize their time derivative. In the following, let $\cA:=\cA_0*W^*(\{B^k_r: r\in[0, T],\ k\in I_A\sqcup I_R\})$ carry ambient noises $B^k$, $k\in I_A$, and regulator noises $B^\ell$, $\ell\in I_R$, with intensities $\kappa_\ell\in\rrr$, as in the controlled setting of Section~\ref{sec:noisesetting}.

\begin{thm}[Relaxed minimizers with regulator noise, cf.\ Theorem~\ref{thm:genrelaxreg}]
    Let the uncontrolled family $\bsigma$ be constant in time, with coefficients $\sigma^{k, \ind}\in L^\infty(\cA_0)_{sa}$, let $\gamma^{\ell}\in L^2(\cA_0)_{sa}$ for $\ell\in I_R$, $c_{\ell, \ind}\geq 0$ for $\ell\in I_R$ and $1\leq \ind\leq d$, and $X_0\in L^\infty(\cA_0)_{sa}^d$, let $\Run$ and $\Fin$ be as in the previous theorem, and let $K, \nu>0$. Consider $\Act$ with the running cost
    \[
    	\Lag(\balpha, \dot{\balpha}, X, U) = \Run(X,U) + \frac12\sum_{\ell\in I_R}\Big(\|\alpha^\ell-\gamma^\ell\|^2_2 + \nu\|\dot{\alpha}^\ell\|^2_2\Big).
    \]
    
    Then there are a tracial von Neumann algebra $\cB$ with a trace-preserving inclusion $\imath:\cA\hookrightarrow\cB$ and a filtration $(\cB_t)\supseteq(\cA_t)$ for which the $B^k$ remain freely independent free Brownian motions, such that the infimum of $\Act$ over adapted controls $\balpha=(\alpha^\ell)_{\ell\in I_R}$ with $\alpha^\ell_t\in\cA_{sa}$, $\|\alpha^\ell_t\|_\infty\leq K$ and $\alpha^\ell\in AC_2([0, T], L^2(\cA))$ is attained in $\cB$ and has the same value in $\cA$ and in $\cB$.
\end{thm}

Without noise and for smooth running costs $\Run=\Run(X)$ depending only on the state, the state and the control of a relaxed minimizer either lie in $\cA$ at all times or at no time (cf.\ Proposition~\ref{prop:iffstayrelax}), so it suffices to check for a single time. The second scenario does occur, even for well-behaved problems. Proposition~\ref{prop:counterexampletoinfacheived} gives a noiseless problem whose infimum is not attained in $\cA$, where $\cA$ is the hyperfinite II$_1$ factor. The running cost is $\frac12\|\alpha\|^2_2$, which is strongly convex, and the final cost is the $L^2$-distance $\|X_T-Y\|_2$ of the state to a target $Y\in\cA$, which is convex. The target can be approached arbitrarily well at bounded cost, but never reached in $\cA$. The infimum is attained in a relaxation, and every relaxed minimizer lies outside $\cA$ at all times, already at $t=0$ (cf.\ Corollary~\ref{cor:counterexamplerelaxed}). So the relaxation is needed even for convex costs on a hyperfinite factor.

\subsection{Related work}

Viewing the Hamiltonian as a control is not new. It is used in pulse-based methods for quantum computing \cite{intropulsebased,Tsepulsebased}, for Hamilton--Jacobi equations in non-commutative variables \cite{FeeVisc}, and in the Schr\"odinger picture \cite{Dart2026affiliated}. Control with free noise was recently considered in \cite{FeeVisc, schluchtermann2026pontryagin}. For finite-dimensional quantum systems, necessary conditions for optimality are usually derived from the Pontryagin maximum principle \cite{boscain2021introduction}. The Euler--Lagrange equations of Section~\ref{sec:Geodproblem} play this role in the relaxed setting. These lines of work motivated this paper.

The novelty of our well-posedness results lies in the low regularity of the controls, which are unbounded operators and only measurable in time. Previous work on the noisy equations in infinite dimensions either assumes a uniformly continuous drift \cite{FeeVisc}, which $-i[\alpha, X]$ and $-i\alpha U$ are not, or considers controls that are bounded continuous perturbations of a fixed unbounded operator in a linearized equation, or piecewise constant unbounded controls \cite{Dart2026affiliated}. Neither \cite{FeeVisc} nor \cite{Dart2026affiliated} considers multiplicative noise. Multiplicative free stochastic equations are studied in \cite{Biacollection, FreeStocCalcBS, BrownmeasureKempdriver, triprocess, kargin2011free, chandra2025noncommutative}, among others, but, to our knowledge, always with locally Lipschitz, uniformly continuous, or constant coefficients. Regulator noise, in which the noise multiplies a measurable control, appears to be new. Costs on laws of self-adjoint tuples, as in \cite{Jekelcoupleings} and \cite{FeeVisc}, are included as the special case of costs that depend only on the joint law of $(X, U)$, without data from $\cA_0$.

\subsection{Organization of the paper}

Section~\ref{sec:Background} collects background on absolutely continuous curves, tracial von Neumann algebras, laws and the GNS construction, the Borel functional calculus, Bochner integration and free It\^o calculus. Most of these facts are well known, but for those missing a reference, or requiring a slight modification, we provide a proof in Appendix~\ref{app:background}.

Section~\ref{sec:wellpossed} introduces the noise models and proves the well-posedness of \eqref{eq:introcontrolled} and \eqref{eq:introcontrolledX} for noise with general coefficients, which covers ambient and regulator noise. It then specializes to the noiseless equations \eqref{eq:neumannctrl} and \eqref{eq:neumanunitary}, and shows that every $AC_2$ path of unitaries starting at $\un_\cA$ is generated by a control.

Section~\ref{sec:Geodproblem} treats the fixed-endpoint problem and introduces the main tools: the rotating frame, limits in law of controlled paths, and the Euler--Lagrange equation. It proves the relaxation for the fixed-endpoint problem and Theorem~\ref{thm:unitarygeo}, which is a general version of Theorem~\ref{prop:Unitgeo}, and identifies the geodesic distance on the unitary group (cf.\ Corollary~\ref{cor:geoddist}). It further solves \eqref{eq:introfixedpoint} for short times, and explains why the direct method fails (cf.\ Example~\ref{ex:minimizersnotcompact}).

Section~\ref{sec:genresult} proves the relaxation results, namely Theorem~\ref{thm:genrelax} for ambient noise and Theorem~\ref{thm:genrelaxreg} for regulator noise, and shows a dichotomy for relaxed minimizers without noise (cf.\ Proposition~\ref{prop:iffstayrelax}). Section~\ref{sec:relaxnecissary} presents an example on the hyperfinite II$_1$ factor where the infimum is not attained in the original algebra and where every relaxed minimizer lies outside it at all times (cf.\ Proposition~\ref{prop:counterexampletoinfacheived} and Corollary~\ref{cor:counterexamplerelaxed}).

Finally, Section~\ref{sec:furtherdirections} discusses connections to quantum operator simulation, pulse-based quantum algorithms and quantum noise, and Hamilton--Jacobi equations in non-commutative variables, and lists several open problems.

\section{Background and existing theory}\label{sec:Background}
This section collects the background that we use. Since it draws on several areas, it is organized by topic: absolutely continuous curves (Section~\ref{sec:AC}), tracial von Neumann algebras (Section~\ref{sec:vNalg}), laws, the GNS construction and free probability (Section~\ref{sec:laws}), the Borel functional calculus (Section~\ref{sec:Borelcalc}), Bochner integration (Section~\ref{sec:Bochner}), and free It\^o calculus (Section~\ref{sec:noisepreliminaries}). Most of these facts are known. We state only the results here, and we give proofs in Appendix~\ref{app:background} for those that are not taken from the literature.

\subsection{Absolutely continuous curves}\label{sec:AC}

Absolute continuity measures the size of derivatives in a purely metric sense, so it applies to curves in $L^2(\cA)$ and to curves of unitaries alike. We follow the notation of \cite{ambrosioGradientFlow}.
\begin{defn}
    Given a complete metric space $(X, \varrho)$, we say that a curve $f: [0, T]\to X$ is \emph{absolutely continuous} ($AC$), if there is a nonnegative $m \in L^1([0, T])$, such that
    \[
    	\varrho(f(t), f(s))\le \int_s^t m(r)\,\dd r\qquad\text{for all $0\leq s\leq t\leq T$}.
    \]
    Among all such $m$, there is a smallest one almost everywhere \cite[Theorem~1.1.2]{ambrosioGradientFlow}, called the \emph{metric derivative}. We say a curve is $AC_p$ for $p\in[1, \infty]$ if the metric derivative $m$ is in $L^p([0, T])$.
\end{defn}

Energies of the form $ \int_0^T h (m(t))\,\dd t$ are lower semicontinuous under pointwise convergence of distances, even when the curves live in different metric spaces, as the following variant of \cite[Section~3.3]{ambrosioGradientFlow} shows.

\begin{lem}\label{lem:limofAC}
    Let $h:[0, +\infty)\to\rrr$ be non-decreasing, convex and superlinear at infinity, i.e., $h(x)/x\to+\infty$ as $x\to+\infty$. For $n\in\nnn$, let $f_n:[0, T]\to (X_n, \varrho_n)$ be absolutely continuous curves in complete metric spaces $(X_n, \varrho_n)$ with metric derivatives $m_n$ and $\sup_n\int_0^Th(m_n(t))\,\dd t<+\infty$. Further, let $f:[0, T]\to (X, \varrho)$ be a curve in a complete metric space $(X, \varrho)$ satisfying
    \[\varrho\big(f(s), f(t)\big)\leq\liminf_{n\to\infty}\varrho_n\big(f_n(s), f_n(t)\big)\qquad\text{for all $s, t\in [0, T]$.}\]
    Then, $f$ is absolutely continuous, and its metric derivative $m$ satisfies
    \[\int_0^Th(m(t))\,\dd t\leq\liminf_{n\to\infty}\int_0^Th(m_n(t))\,\dd t.\]
    In particular, for $h(x)=x^p$ with $1<p<\infty$, $f$ is $AC_p$.
\end{lem}

\subsection{Tracial von Neumann algebras}\label{sec:vNalg}
%\color{red} inlcude some things for normal operators including dBiV\color{black}
Part of this section recalls definitions and constructions from operator algebra theory, for which we refer to \cite{PopaClaire,conway} and \cite{TakesakitheoryofopI}. Much of the historical theory of von Neumann algebras focused on abstract characterizations of when these algebras can be represented as operators on Hilbert spaces, and on less well-behaved algebras (e.g., those without a trace). For simplicity, we state the definitions only for algebras represented as bounded operators on complex Hilbert spaces.

\begin{defn}
    A \emph{von Neumann algebra} is a subalgebra $\cA\subseteq \mathscr{B}(\hhh)$ of the bounded operators on a Hilbert space $\hhh$ that is closed under taking adjoints, closed in the weak operator topology (WOT), and contains the identity $\un$. It is equipped with the operator norm $\|\cdot\|_{\mathrm{op}}$.

    We say that $\cA$ is tracial if it has a normal faithful tracial state, which we call the \emph{trace} of $\cA$, i.e., a linear map $\tau: \cA\to \ccc$ such that
    \begin{enumerate}
        \item $\tau(\un)=1$,
        \item (\emph{normal}) $\tau$ is WOT-continuous when restricted to the unit ball of $\cA$,
        \item (\emph{faithful}) $\tau(a^*a)\geq 0$ for all $a\in \cA$, with equality only if $a=0$,
        \item (\emph{tracial}) $\tau(ab)=\tau(ba)$ for all $a, b\in\cA$.
    \end{enumerate}
\end{defn}

Using the trace, we can define associated Banach spaces of potentially unbounded operators.

\begin{defn}
    For $1\leq p<+\infty$ and $a\in \cA$, let $\|a\|_{L^p(\cA)}^p :=\tau(|a|^p)$, and let $\|\cdot\|_{L^\infty(\cA)} := \|\cdot\|_{\mathrm{op}}$. We then define $L^p(\cA)$ as the completion of $\cA$ with respect to $\|\cdot\|_{L^p(\cA)}$.
\end{defn}

When the algebra is clear from the context, we abbreviate $\|\cdot\|_p:=\|\cdot\|_{L^p(\cA)}$. We keep the full notation $\|\cdot\|_{L^p(\cA)}$ when several algebras are involved.

It is an exercise to check that $\{L^p(\cA)\}_{p\in [1, +\infty]}$ are nested Banach spaces, i.e., there is a natural inclusion $L^p(\cA)\hookrightarrow L^q(\cA)$ for $p\geq q$ and that $\|a\|_p\geq \|a\|_q$. Furthermore, $L^\infty(\cA)=\cA$, though we will keep this notation to better see the connections to measure theory. Moreover, $L^2(\cA)$ is a Hilbert space on which $\cA$ is represented by left multiplication. From now on, we assume that the Hilbert space $\hhh$ in the definition of $\cA$ is $L^2(\cA)$ and that $\cA$ acts by left multiplication. This is a special case of the celebrated GNS construction, known as the standard representation. The trace extends continuously to $L^1(\cA)$, and we have H\"older's inequality
	\[
		\|ab\|_p\leq \|a\|_q\|b\|_r\qquad\text{for}\quad\frac{1}{p} = \frac{1}{q} + \frac{1}{r}.
	\]
	
We use the following standard terminology for an element $x\in\cA$. It is \emph{self-adjoint} if $x^*=x$, \emph{unitary} if $x^*x=xx^*=\un_\cA$, and a \emph{contraction} if $\|x\|_\infty\leq 1$. We write $\cA_{sa}=L^\infty(\cA)_{sa}$ for the self-adjoint elements and $\mathscr{U}(\cA)$ for the unitaries. For $1\leq p<\infty$, $L^p(\cA)_{sa}$ denotes the $L^p$-closure of $\cA_{sa}$, whose elements are exactly the self-adjoint elements of $L^p(\cA)$, i.e., those fixed by the isometric extension of $x\mapsto x^*$ to $L^p(\cA)$. For tuples we write $L^p(\cA)^d_{sa}:=(L^p(\cA)_{sa})^d$. 

The inner product of $L^2(\cA)$ is $\langle a, b\rangle:=\tau(b^*a)$, which is linear in the first argument. On $L^2(\cA)_{sa}$ it is real-valued with $\langle x, y\rangle=\tau(xy)$, since $\overline{\tau(xy)}=\tau(yx)=\tau(xy)$. Thus, $L^2(\cA)_{sa}$ is a real Hilbert space. 

\begin{rem}\label{rem:finite}
	Let $(\cA, \tau)$ be a tracial von Neumann algebra. If $V\in\cA$ satisfies $V^*V=\un$, then $\un-VV^*\geq 0$ and $\tau(\un-VV^*)=\tau(V^*V)-\tau(VV^*)=0$, so $VV^*=\un$ by faithfulness. Hence, every isometry in $\cA$ is a unitary, i.e., $\cA$ is \emph{finite}. Consequently, for every $x\in\cA$, the partial isometry in the polar decomposition of $x$ extends to a unitary $V\in\cA$ with $x=V|x|$ (cf.\ \cite[Chapter~V]{TakesakitheoryofopI}). 
	
	A \emph{II$_1$ factor} is an infinite-dimensional tracial von Neumann algebra with trivial center. In a II$_1$ factor, any two projections $P$, $Q$ with $\tau(P)=\tau(Q)$ are equivalent, i.e., there is a partial isometry $W$ with $W^*W=P$ and $WW^*=Q$ (cf.\ \cite[Chapter~V]{TakesakitheoryofopI}). We will use this fact in Section~\ref{sec:relaxnecissary}.
\end{rem}

If $F:L^2(\cA)_{sa}\to\rrr$ is Fr\'echet differentiable at $x$, its \emph{gradient} $\nabla F(x)\in L^2(\cA)_{sa}$ is the Riesz representative of the Fr\'echet derivative, i.e., the unique element with
\[
	F(x+h)=F(x)+\tau\big(\nabla F(x)h\big)+o(\|h\|_2)\qquad\text{as\; $\|h\|_2\to 0$\; in $L^2(\cA)_{sa}$.}
\]
For example, $\nabla F(x)=2(x-a)$ for $F(x)=\|x-a\|_2^2$ with $a\in L^2(\cA)_{sa}$.

\medskip
Two familiar examples are the following.
\begin{exmps}
    If $\hhh = L^2([0, 1], \ccc)$, then $\cA =L^\infty([0,1])$ acts on $\hhh$ by pointwise multiplication, so that $\cA\subset \mathscr{B}(\hhh)$. In this case, the trace is $\tau(a) = \int_0^1 a(t)\,\dd t$ and $L^p(\cA) = L^p([0, 1])$.

    If $\hhh = \mmm_{n\times n}(\ccc)$ with the normalized Frobenius norm, then we can let $\cA = \mmm_{n\times n}(\ccc)$ acting by matrix multiplication. In this case $\tau$ is the normalized trace (so the trace of the identity is $1$), and $L^p(\cA) = \mmm_{n\times n}(\ccc)$ is equipped with the normalized $p$-Schatten norm.
\end{exmps}

We will also talk about important types of maps between von Neumann algebras.
\begin{defn}\label{defn:inclu}
    Let $\cA$ and $\cB$ be tracial von Neumann algebras. We say that a map $T: \cA \to\cB$ is a \emph{trace-preserving $*$-homomorphism}, or a \emph{trace-preserving inclusion}, if for all $x, y\in \cA$ and $a, b\in \ccc$ we have $\tau_{\cB}(T(x)) =\tau_{\cA}(x)$, $T(ax+by) = aT(x)+bT(y)$, $T(xy) =T(x)T(y)$, and $T(x^*)=T(x)^*$. We will often denote such maps with hooked arrows to emphasize that these are inclusions of algebras.
    
    These properties imply that $T$ is injective and has a unique continuous extension to a bounded linear operator $T: L^2(\cA)\to L^2(\cB)$. With a slight abuse of notation, we will denote the original map and this extension by the same letter. We say that a map $T$ is a \emph{trace-preserving $*$-isomorphism} if $T$ is invertible and its inverse is also a trace-preserving $*$-homomorphism. 
\end{defn}

\begin{defn}\label{defn:W}
    We write $\www$ for the class of tracial von Neumann algebras $(\cA, \tau)$ with separable pre-dual. We identify two such algebras if there is a trace-preserving $*$-isomorphism between them, and we always work with a fixed representative of each class. Thus, $\cA\in\www$ means that $\cA$ is a tracial von Neumann algebra with separable pre-dual. This convention follows \cite{Jekelcoupleings} and \cite[Section~2.3]{FeeVisc}.
\end{defn}

\subsection{Laws, the GNS construction, and free probability}\label{sec:laws}

Non-commutative random variables are compared via their laws, which are the non-commutative analog of the distribution of a random variable. Our relaxations are built from limits of laws. For the GNS construction and its properties, see \cite{PopaClaire,conway} and \cite[Chapter~5]{AGZ2010}. For laws and convergence in law, see also \cite{MingoSpeicher2017,Jekelcoupleings}. In this subsection, $J$ denotes a countable index set and $\ccc\langle x_j, x_j^*: j\in J\rangle$ the $*$-algebra of non-commutative $*$-polynomials in the variables $x_j$, $j\in J$. Its involution is the conjugate-linear anti-multiplicative map with $x_j\mapsto x_j^*$, and $p$ is \emph{formally self-adjoint} if $p^*=p$. Since $p(y)^*=p^*(y)$, this means $p(y)$ is self-adjoint for every family $y$ of bounded elements, not just a particular one. Conversely, if $p(y)$ is self-adjoint, then $p(y)=q(y)$ for the formally self-adjoint $q:=\frac12(p+p^*)$.

\begin{defn}\label{defn:law}
    Let $(\cA, \tau)$ be a tracial von Neumann algebra and $y=(y_j)_{j\in J}$ a family of bounded elements of $\cA$. The \emph{law} of $y$ is the linear functional
    \[
    	\mu_y:\ccc\langle x_j, x_j^*: j\in J\rangle\to\ccc, \qquad \mu_y(p) := \tau(p(y)).
    \]
    Families $y$ in $\cA$ and $z$ in $\cB$ have the \emph{same law} if $\mu_y=\mu_z$. 
    
    A sequence of linear functionals $\mu_n$ on $\ccc\langle x_j, x_j^*: j\in J\rangle$ \emph{converges weakly-$*$} to a linear functional $\mu$ if $\mu_n(p)\to\mu(p)$ for every non-commutative $*$-polynomial $p$. A sequence of families $y^{(n)}=(y^{(n)}_j)_{j\in J}$ of bounded elements of tracial von Neumann algebras $(\cA_n, \tau_n)$ \emph{converges in law} to a family $y$ of bounded elements of a tracial von Neumann algebra if $\mu_{y^{(n)}}$ converges weakly-$*$ to $\mu_y$.
\end{defn}

For a single self-adjoint element $y$, $\mu_y$ is determined by the moments $\tau(y^k)$, so we identify it with the spectral distribution $\mu_y$ of $y$ (Section~\ref{sec:Borelcalc} below).

We will use some notions from free probability (see \cite{PopaClaire,Freemonograph,NicaSpeicher2006,MingoSpeicher2017}). For a set $S$ of elements of a von Neumann algebra $\cA$, or of operators affiliated with $\cA$, we write $W^*(S)$ for the von Neumann subalgebra generated by $S$ and $\un_\cA$. If $S$ contains unbounded affiliated operators, $W^*(S)$ is generated by their spectral projections. The following facts are standard (see \cite[Chapter~5]{AGZ2010}, \cite{Jekelcoupleings} and \cite[Section~2.3]{FeeVisc}).

\begin{lem}\label{lem:lawcompact}\leavevmode
    \begin{enumerate}
        \item Every sequence of families $y^{(n)}=(y^{(n)}_j)_{j\in J}$ of contractions, $y^{(n)}_j\in\cA_n$, has a subsequence whose laws converge weakly-$*$ to a linear functional $\mu$. Moreover, $\mu$ is the law of a family $y=(y_j)_{j\in J}$ of contractions that generates a tracial von Neumann algebra $\cB$ with separable pre-dual, i.e., $\cB\in\www$, so the subsequence converges in law to $y$.
        \item If families $y$ in $\cA$ and $z$ in $\cB$ of bounded elements have the same law, then $p(y)\mapsto p(z)$ is well defined and extends to a trace-preserving $*$-isomorphism $W^*(y)\to W^*(z)$. In particular, the algebra $\cB$ in (1) is determined by $\mu$ up to trace-preserving $*$-isomorphism.
    \end{enumerate}
\end{lem}

\begin{rem}\label{rem:normlsc}
    Operator norms are lower semicontinuous under convergence in law. This means that if $y^{(n)}\to y$ in law, then $\|y_j\|_\infty\leq\liminf_{n\to\infty}\|y^{(n)}_j\|_\infty$ for every $j\in J$. Indeed, taking $x:=y_j^*y_j$ and $x^{(n)}:=(y^{(n)}_j)^*y^{(n)}_j$, and using the fact that \[
    		\tau(x^m)=\lim_{n\to\infty}\tau((x^{(n)})^m) \le \liminf_{n\to\infty}\|y^{(n)}_j\|_\infty^{2m}\qquad\text{for every $m\in\nnn$},
    	\]
    	we conclude that
    	\[
    		\|y_j\|_\infty^2=\|x\|_\infty=\lim_{m\to\infty}\tau(x^m)^{1/m} \le \liminf_{n\to\infty}\|y^{(n)}_j\|_\infty^2.
    	\]
    	In particular, if $\|y^{(n)}_j\|_\infty\leq K$ for all $n\in\nnn$, then also $\|y_j\|_\infty\leq K$.
\end{rem}

We say that $\cB$ in Lemma~\ref{lem:lawcompact} is \emph{the GNS realization} of $\mu$. By part (2), $y$ and $z$ have the same law if and only if there are a tracial von Neumann algebra $\cC$ and trace-preserving inclusions $\imath_1:W^*(y)\hookrightarrow\cC$ and $\imath_2:W^*(z)\hookrightarrow\cC$ with $\imath_1(y)=\imath_2(z)$. We use this to embed the original algebra into the limit.

\begin{lem}\label{lem:lawembedding}
    Let $\cA\in\www$ be generated by a family $a=(a_k)_{k\in\nnn}$ of contractions, and let $z^{(n)}=(z^{(n)}_j)_{j\in J}$ be families of contractions in $\cA$ such that $(a, z^{(n)})$ converges in law to $(a', z)$ with GNS realization $\cB$. Then, there is a trace-preserving inclusion $\imath:\cA\hookrightarrow\cB$ with $\imath(a_k)=a'_k$. Moreover, for any $b_1, \dots, b_m\in\cA$ and every $*$-polynomial $p\in\ccc\langle u_i, u_i^*, x_j, x_j^*: 1\leq i\leq m,\ j\in J\rangle$,
    \[\lim_{n\to\infty}\tau_{\cA}\big(p(b_1, \dots, b_m, z^{(n)})\big)=\tau_{\cB}\big(p(\imath(b_1), \dots, \imath(b_m), z)\big).\]
\end{lem}

The next lemma shows that convergence in law is stable under approximations that are uniform in $L^2$, as long as all elements stay bounded in operator norm.

\begin{lem}\label{lem:lawapprox}
    Let $y^{(n)}=(y^{(n)}_j)_{j\in J}$ and $y=(y_j)_{j\in J}$ be families of elements of tracial von Neumann algebras with operator norms at most $C\ge 1$. Suppose that, for every $L\in\nnn$, there are families $y^{(n), L}$ in the same algebras as $y^{(n)}$, and $y^L$ in the same algebra as $y$, with operator norms at most $C$, such that $y^{(n), L}\to y^L$ in law as $n\to\infty$ and, for every $j\in J$,
    \[
    	\lim_{L\to\infty}\biggl(\sup_{n\in\nnn}\|y^{(n), L}_j-y^{(n)}_j\|_2+\|y^L_j-y_j\|_2\biggr)=0.
    \]
    Then $y^{(n)}\to y$ in law.
\end{lem}

In particular, convergence in law is preserved by so-called \emph{noncommutative continuous functions} (cf.\ \cite{JekelLiShlyakhtenko2022}), which we define as follows.

\begin{defn}\label{defn:nccont}
    Let $K>0$ and $m\in\nnn$. For a $*$-polynomial $p\in\ccc\langle x_1, \dots, x_m, x_1^*, \dots, x_m^*\rangle$, let
    \[
    	\|p\|_K:=\sup\Bigl\{\|p(z)\|_\infty: z=(z_1, \dots, z_m)\ \text{in a tracial von Neumann algebra with}\ \|z_j\|_\infty\leq K\Bigr\}.
    \]
    The completion $\mathcal{F}_K$ of $\ccc\langle x_1, \dots, x_m, x_1^*, \dots, x_m^*\rangle$ with respect to $\|\cdot\|_K$ is the space of \emph{noncommutative continuous functions} on families of operators with norm at most $K$. For $F\in\mathcal{F}_K$ and any such tuple $z$, define $F(z):=\lim_{k\to\infty} p_k(z)$ in operator norm, where $(p_k)$ is any sequence of $*$-polynomials satisfying $\|p_k-F\|_K\to0$.
\end{defn}

\begin{rem}
	By the triangle inequality and the submultiplicativity of the operator norm, $\|p(z)\|_\infty$ is bounded by a constant depending only on $K$ and the coefficients of $p$. Hence, the seminorm $\|p\|_K$ is finite.  By definition, $\|p(z)\|_\infty\leq\|p\|_K$ for every $*$-polynomial $p$. Since $p_k\to F$ in $\|\cdot\|_K$, the sequence $(p_k)$ is Cauchy in $\|\cdot\|_K$, and so $\|p_k(z)-p_{k'}(z)\|_\infty\leq\|p_k-p_{k'}\|_K\to0$. Hence $(p_k(z))$ converges in operator norm. If also $q_k\to F$, then $\|p_k(z)-q_k(z)\|_\infty\leq\|p_k-F\|_K+\|F-q_k\|_K\to0$, so the limit is independent of the sequence. Thus $F(z)$ is well defined, and $\|F(z)\|_\infty=\lim_{k\to\infty}\|p_k(z)\|_\infty\leq\lim_{k\to\infty}\|p_k\|_K=\|F\|_K$. Since $\|p\,q\|_K\leq\|p\|_K\|q\|_K$, the space $\mathcal{F}_K$ is also closed under products.
\end{rem}

\begin{cor}\label{cor:lawfunc}
    Let $y^{(n)}\to y$ in law, where $y^{(n)}=(y^{(n)}_1, \dots, y^{(n)}_m)$ and $y=(y_1, \dots, y_m)$ have operator norms at most $K$, and let $F\in\mathcal{F}_K$. Then $(y^{(n)}, F(y^{(n)}))\to(y, F(y))$ in law.
\end{cor}

\begin{rem}\label{rem:nccont}
	Corollary~\ref{cor:lawfunc} applies in particular to $F=e^{ix_1}$, to $F=f(\frac12(x_1+x_1^*))$ with $f$ continuous on $[-K, K]$, which lies in $\mathcal{F}_K$ by the Weierstrass approximation theorem, and to finite products of such functions.
\end{rem}

Combined with an equicontinuity bound in $L^2$, Lemmas~\ref{lem:lawcompact} and~\ref{lem:lawembedding} give a compactness theorem for curves of contractions. It is an analog of the Arzel\`a--Ascoli theorem, with convergence in law in place of pointwise convergence (cf.\ \cite[Proposition~3.3.1]{ambrosioGradientFlow}). The $L^\infty$ bound provides compactness at each time, and the modulus of continuity in the weaker $L^2$-norm provides equicontinuity.

\begin{lem}\label{lem:curvelimit}
    Let $\cA\in\www$, and let $\omega:[0, \infty)\to[0, \infty)$ with $\omega(r)\to 0$ as $r\to 0$. For $n\in\nnn$, let $Y^{(n)}=(Y^{(n)}_j)_{j\in J}$ be a family of paths of contractions $Y^{(n)}_j:[0, T]\to\cA$ with
    \[
    	\|Y^{(n)}_{j, t}-Y^{(n)}_{j, s}\|_2\leq\omega(|t-s|)\qquad\text{for all $n$, $j\in J$ and $s, t\in [0, T]$}.
    \]
    Then, after passing to a subsequence, there are $\cB\in\www$, a trace-preserving inclusion $\imath:\cA\hookrightarrow\cB$, and paths of contractions $Y_j:[0, T]\to\cB$, $j\in J$, with the same modulus $\omega$, such that $\cB=W^*\big(\imath(\cA)\cup\{Y_{j, t}: j\in J,\ t\in [0, T]\}\big)$ and the following hold:
    \begin{enumerate}
        \item for every $a_1, \dots, a_l\in\cA$, $j_1, \dots, j_m\in J$, $t_1, \dots, t_m\in [0, T]$ and every $*$-polynomial $p$,
        \[\lim_{n\to\infty}\tau_\cA\big(p(a_1, \dots, a_l, Y^{(n)}_{j_1, t_1}, \dots, Y^{(n)}_{j_m, t_m})\big)=\tau_\cB\big(p(\imath(a_1), \dots, \imath(a_l), Y_{j_1, t_1}, \dots, Y_{j_m, t_m})\big),\]
        \item if the $Y^{(n)}_j$ are self-adjoint, or unitary, for all $n\in\nnn$, then so is $Y_j$.
    \end{enumerate}
\end{lem}

\medskip
Costs in control problems usually compare the state with fixed reference elements, such as a target state or an observable. Such costs do not depend on the law of the state alone. For instance, $X\mapsto\|X-H\|_2$ takes different values on elements with the same law. They depend instead on the joint law of the state with the fixed data. Since our relaxations always contain the algebra $\cA_0$ that carries the data, we use the following notion.

An \emph{extension} of $\cA_0\in\www$ is a pair $(\cB, \imath)$ of an algebra $\cB\in\www$ and a trace-preserving inclusion $\imath:\cA_0\hookrightarrow\cB$. Given an extension $(\cB, \imath)$, $X=(X^{(\ind)})_{1\leq \ind \leq d}\in\cB_{sa}^d$ and $U=(U^{(\ind)})_{1\leq \ind\leq d}\in\mathscr{U}(\cB)^d$, the \emph{joint moments of $(X, U)$ with $\cA_0$} are the numbers
\begin{equation}\label{eq:jointmoments}
    m_{\cB, \imath}(X, U;\, p, a_1, \dots, a_l) := \tau_\cB\big(p(X^{(1)}, U^{(1)}, (U^{(1)})^*, \dots, X^{(d)}, U^{(d)}, (U^{(d)})^* , \imath(a_1), \dots, \imath(a_l))\big),
\end{equation}
indexed by $l\geq 0$, $a_1, \dots, a_l\in\cA_0$ and non-commutative polynomials $p\in\ccc\langle x_1, \dots, x_{l+3d}\rangle$. 

\medskip
\textit{Convention for $d$-tuples.} For notational simplicity, we write elements $X=(X^{(\ind)})_{1\leq\ind\leq d}\in \cB^d$ without the index, and have sums, products, adjoints, commutators, the inclusion $\imath$ and the functional calculus act componentwise. For instance, $UXU^*:=(U^{(\ind)}X^{(\ind)}(U^{(\ind)})^*)_{1\leq\ind\leq d}$ for $U\in\mathscr{U}(\cB)^d$ and $X\in\cB^d_{sa}$. We further set $\|X\|_\infty:=\max_{1\leq\ind\leq d}\|X^{(\ind)}\|_\infty$, and have $L^2(\cB)^d$ carry the norm of the Hilbert direct sum. Joint moments and convergence in law of tuples always refer to all components together, as in \eqref{eq:jointmoments}. 
%Since $X$ is self-adjoint and $\cA_0$ is closed under adjoints, these numbers include all $*$-moments of $(X, U, \imath(a_1), \dots, \imath(a_l))$.

\begin{defn}\label{defn:relativecost}
    A \emph{cost relative to $\cA_0$} in $d$ variables assigns to every extension $(\cB, \imath)$ of $\cA_0$ a function
    \[
    	\mathscr{C}_{\cB}:\cB_{sa}^d\times\mathscr{U}(\cB)^d\to\rrr,
    \]
    such that the following holds.
    \begin{enumerate}
        \item (Invariance) If $(\cB, \imath)$ and $(\cB', \imath')$ are extensions of $\cA_0$, $X\in\cB_{sa}^d$, $U\in\mathscr{U}(\cB)^d$, $X'\in\cB'^d_{sa}$, $U'\in\mathscr{U}(\cB')^d$, and
        \[m_{\cB, \imath}(X, U;\, p, a_1, \dots, a_l)=m_{\cB', \imath'}(X', U';\, p, a_1, \dots, a_l)\]
        for every $l$, $p$ and $a_1, \dots, a_l\in\cA_0$, then $\mathscr{C}_{\cB}(X, U)=\mathscr{C}_{\cB'}(X', U')$.
    \end{enumerate}
    The cost is \emph{continuous} if, in addition, the following holds:
    \begin{enumerate}[resume]
        \item (Continuity) Let $(\cB_n, \imath_n)$, $n\in\nnn$, and $(\cB, \imath)$ be extensions, and let $X_n\in(\cB_n)_{sa}^d$, $U_n\in\mathscr{U}(\cB_n)^d$, $X\in\cB_{sa}^d$ and $U\in\mathscr{U}(\cB)^d$. If $\sup_n\|X_n\|_\infty<\infty$ and
        \[
        	\lim_{n\to\infty} m_{\cB_n, \imath_n}(X_n, U_n;\, p, a_1, \dots, a_l) = m_{\cB, \imath}(X, U;\, p, a_1, \dots, a_l)
        \]
        for every $l$, $p$ and $a_1, \dots, a_l$, then $\mathscr{C}_{\cB_n}(X_n, U_n)\to\mathscr{C}_{\cB}(X, U)$.
    \end{enumerate}
    We write $\mathscr{C}_\cB$ rather than $\mathscr{C}_{\cB, \imath}$ when the inclusion is clear from the context.
\end{defn}

Clearly, invariance follows from continuity, by applying (2) to a constant sequence. Invariance says that $\mathscr{C}_\cB(X, U)$ is a function of the joint law of $X$, $U$ and $\imath(\cA_0)$. Continuity says that this function is continuous for convergence of these joint moments, as long as the states stay bounded. Examples of continuous costs are $\sum_{\ind}\tau_\cB(X^{(\ind)}\imath(H^{(\ind)}))$ and $\|X-\imath(H)\|_{L^2(\cB)^d}$ for a fixed $H\in(\cA_0)^d_{sa}$, and every function of the law of $(X, U)$ alone that is continuous for weak-$*$ convergence of laws.

\begin{lem}\label{lem:costbounded}
    Let $\mathscr{C}$ be a continuous cost relative to $\cA_0$ in $d$ variables. Then the following are true:
    \begin{enumerate}
        \item For every $R>0$,
        \[
        	\sup\Big\{|\mathscr{C}_\cB(X, U)|: (\cB, \imath)\text{ an extension of }\cA_0,\ X\in\cB_{sa}^d,\ \|X\|_\infty\leq R,\ U\in\mathscr{U}(\cB)^d\Big\}<\infty.
        \]
        \item If $(\cB, \imath)$ is an extension, $X_n, X\in\cB_{sa}^d$ with $\sup_n\|X_n\|_\infty<\infty$, $U_n, U\in\mathscr{U}(\cB)^d$, and $X_n\to X$, $U_n\to U$ in $L^2(\cB)^d$, then $\mathscr{C}_\cB(X_n, U_n)\to\mathscr{C}_\cB(X, U)$.
    \end{enumerate}
\end{lem}

\begin{defn}\label{defn:freeness}
    Let $(\cA, \tau)$ be a tracial von Neumann algebra.
    \begin{enumerate}
        \item Von Neumann subalgebras $\cC_1, \dots, \cC_n\subseteq \cA$ are \emph{free} if $\tau(a_1a_2\cdots a_k)=0$ whenever $k\geq 1$, $a_j\in \cC_{\ell_j}$ with $\tau(a_j)=0$ for all $j$, and $\ell_1\neq \ell_2\neq\cdots\neq \ell_k$ (consecutive indices differ). Families of elements are \emph{free} if the von Neumann algebras they generate are free.
        \item A self-adjoint $s\in \cA$ has the \emph{semi-circular distribution of variance $t>0$} if its spectral distribution is
        \[	
        	\mu_{\mathtt{SC}, t}(\dd x) =\frac{1}{2\pi t}\sqrt{4t-x^2}\,\id_{[-2\sqrt{t}, 2\sqrt{t}]}(x)\,\dd x.
       	\]
        \item Given tracial von Neumann algebras $(\cA_1, \tau_1)$ and $(\cA_2, \tau_2)$, their \emph{free product} $(\cA_1*\cA_2, \tau)$ is a tracial von Neumann algebra with trace-preserving inclusions $\cA_1, \cA_2\hookrightarrow\cA_1*\cA_2$, such that the images of $\cA_1$ and $\cA_2$ are free and together generate $\cA_1*\cA_2$. It exists and is unique up to trace-preserving $*$-isomorphism \cite{Freemonograph}. Moreover, if $\cA_1, \cA_2\in\www$, then also $\cA_1*\cA_2\in\www$.
    \end{enumerate}
\end{defn}

Uniqueness of the free product has the following consequence. If $\cC_1, \cC_2\subseteq\cA$ are free von Neumann subalgebras, then the algebra $W^*(\cC_1\cup\cC_2)$ is canonically isomorphic to $\cC_1*\cC_2$, and we use the two notations interchangeably (cf.\ \cite[Lemma~2.1 and Corollary~2.2]{FeeVisc}).

\subsection{The Borel functional calculus}\label{sec:Borelcalc}

This subsection recalls the Borel functional calculus for self-adjoint operators affiliated with $\cA$.

Let $X\in L^1(\cA)_{sa}$ be a (possibly unbounded) self-adjoint operator affiliated with $\cA$. By the spectral theorem (cf.\ \cite[Theorem~VIII.6]{PhysicsRS} and \cite{KadisonRingrose1}), there exists a projection-valued measure $E^X$ such that $X =\int_\rrr \lambda\, E^X(\dd\lambda)$, with all its spectral projections lying in $\cA$. We write
\[
	\mu_X := \tau\big(E^X\big)= \langle E^X\un, \un\rangle
\]
for the \emph{spectral distribution} of $X$, which is a Borel probability measure on $\rrr$. For a Borel function $f:\rrr\to\ccc$, the operator $f(X):=\int_\rrr f(\lambda)\,E^X(\dd\lambda)$ is again affiliated with $\cA$ \cite{PopaClaire}.

\begin{prop}\label{prop:funccalcLp}
    Let $X\in L^1(\cA)_{sa}$, let $f:\rrr\to\ccc$ be a Borel function, and let $1\leq p<\infty$. Then $f(X)\in L^p(\cA)$ if and only if $\int_\rrr |f|^p\,\dd\mu_X<+\infty$. In this case, $\|f(X)\|_{L^p(\cA)}^p = \int_\rrr |f|^p\,\dd\mu_X$. 
    
    In particular, $X\in L^p(\cA)$ if and only if $\int_\rrr |\lambda|^p\,\mu_X(\dd\lambda)<+\infty$.
\end{prop}

%\color{red} definition of the func calc \color{black}

The next proposition compares $L^2$-distances before and after applying the functional calculus. It is a variant of \cite[Proposition~I.1]{76Connes}, where the finiteness of the trace allows us to weaken some assumptions.

\begin{prop} \label{prop:connesmod}
    Given a tracial von Neumann algebra $(\cA, \tau)$ and $X, Y\in L^2(\cA)_{sa}$, there exists a positive Borel measure $\nu$ on $\rrr^2$ such that the following hold:
    \begin{enumerate}
        \item $\nu$ is a coupling of $\mu_X$ and $\mu_Y$.
        \item For all Borel functions $f, g:\rrr\to\ccc$ with $f\in L^2(\mu_X)$ and $g\in L^2(\mu_Y)$ (or equivalently, by Proposition~\ref{prop:funccalcLp}, $f(X)$, $g(Y)\in L^2(\cA)$), one has that
        	\[
        		\|f(X)-g(Y)\|_{L^2(\cA)}^2 = \iint_{\rrr\times\rrr} |f(x)-g(y)|^2\, \nu(\dd x\,\dd y).
        	\]
        \item Let $S_X, S_Y\subseteq\rrr$ be Borel sets with $\mu_X(S_X)=\mu_Y(S_Y)=1$. Let $f, g:\rrr\to\ccc$ be Borel functions such that 
        \[
        	|f(x)-f(y)|\leq L |x-y|\leq |g(x)-g(y)|\qquad\text{for all $(x, y) \in S_X\times S_Y$.}
        \]
        Further assume that $g(X), g(Y)\in L^2(\cA)$. Then, \[\|f(X)- f(Y)\|_{L^2(\cA)}\leq L\|X-Y\|_{L^2(\cA)} \leq \|g(X)-g(Y)\|_{L^2(\cA)}.\]
    \end{enumerate}
\end{prop}

\subsection{Bochner integration}\label{sec:Bochner}
 This subsection follows Chapter 2 of \cite{Bochint}; see also \cite[Chapter~1]{HNVW2016}. Throughout, $(\bbb, \|\cdot\|_{\bbb})$ denotes a complex Banach space, and $(\hhh, \|\cdot\|_{\hhh})$ denotes a (not necessarily separable) complex Hilbert space. In this subsection, we work on $[0, T]$ with the standard Lebesgue measure, so a measurable function is a Lebesgue-measurable function from $[0, T]$. For a function $f:[0, T]\to\bbb$, we write $f_t:=f(t)$. We first recall standard facts and then give some extensions to functions with values in $L^p(\cA)$.

 \begin{defn}\label{defn:Bochner}
     We say that a function $f:[0, T]\to \bbb$ is \emph{Bochner measurable} if there is a sequence of simple functions $s^{(n)}_t = \sum_{k\in I_n} \xi^{(n)}_k\, \id_{E^{(n)}_k}(t)$, with finite index sets $I_n$, $\xi^{(n)}_k\in\bbb$ and Lebesgue-measurable $E^{(n)}_k$, such that $\|s^{(n)}_t- f_t\|_\bbb\to 0$ for almost every $t\in[0,T]$. 
     
     We say that $f$ is \emph{Bochner integrable} if there is a sequence of  simple functions $s^{(n)}: [0, T]\to \bbb$ such that $\lim_{n\to +\infty}\int_0^T\|f_t - s^{(n)}_t\|_{\bbb}\,\dd t =0$.
 \end{defn}

Checking Bochner measurability directly from its definition is rarely practical. The following criterion reduces the task to checking the measurability of scalar functions and verifying a separability condition on the range.

\begin{prop}\label{prop:Pettis}
    Let $f: [0, T]\to \bbb$. The following are equivalent:
    \begin{enumerate}
        \item $f$ is Bochner measurable.
        \item There is a null set $N\subset [0, T]$ such that $f([0, T]\backslash N)$ is contained in a separable linear subspace of $\bbb$ and $t\mapsto \eta(f_t)$ is a measurable function for every $\eta\in \bbb^*$.
        \item  There is a null set $N\subset [0, T]$ such that $f([0, T]\backslash N)$ is contained in a separable linear subspace of $\bbb$ and $f^{-1}(O)$ is Lebesgue-measurable for every open set $O\subseteq \bbb$.
    \end{enumerate}
\end{prop}

We collect the basic properties of the Bochner integral used throughout.

\begin{prop}\label{prop:Bochnerfacts}
    Let $f: [0, T]\to \bbb$.
    \begin{enumerate}
        \item If $f$ is Bochner measurable, then $f$ is Bochner integrable if and only if $t\mapsto\|f_t\|_{\bbb}$ is Lebesgue integrable.
        \item If $f$ is continuous, then it is Bochner integrable.
        \item If $f$ is Bochner integrable then $\|\int_0^T f_t\,\dd t\|_\bbb \leq \int_0^T \|f_t\|_\bbb\,\dd t$.
        \item If $\bbb=\hhh$, $\kkk$ is another Hilbert space, $f$ is Bochner integrable and $L: \hhh\to \kkk$ is a bounded linear operator, then $L(f)$ is Bochner integrable and $\int_0^T L(f_t)\, \dd t = L\bigl(\int_0^T f_t\,\dd t\bigr)$.
        \item If $f, g: [0, T]\to \hhh$ are Bochner integrable functions with $\int_0^T \big(\|f_t\|_\hhh^2 + \|g_t\|_\hhh^2\big)\,\dd t< +\infty$, then $t\mapsto \langle f_t,  g_t\rangle$ is a Lebesgue integrable function.
    \end{enumerate}
\end{prop}

\begin{defn}\label{defn:BochnerLp}
    For $1\leq p<\infty$, $L^p([0, T], \bbb)$ is the space of (equivalence classes of) Bochner measurable functions $f:[0, T]\to\bbb$ with
    \[
    	\|f\|_{L^p([0, T], \bbb)}:=\bigg(\int_0^T \|f_t\|_{\bbb}^p\, \dd t\bigg)^{1/p}<+\infty,
    \]
    and $L^\infty([0, T], \bbb)$ is the space of Bochner measurable functions $f$ with
    \[
    	\|f\|_{L^\infty([0, T], \bbb)}:=\operatorname*{ess\,sup}_{t\in [0, T]}\|f_t\|_{\bbb}<+\infty.
    \]
    These are Banach spaces \cite[Chapter~2]{Bochint}. For $\bbb=L^q(\cA)$, or a finite direct sum $L^q(\cA)^I:=\bigoplus_{k\in I}L^q(\cA)$, we abbreviate $\|\cdot\|_{L^pL^q}:=\|\cdot\|_{L^p([0, T], \bbb)}$.
\end{defn}

For functions with values in $L^\infty(\cA)$, Bochner measurability in the operator norm is too restrictive. We mostly use the following weaker notion.

\begin{defn}\label{defn:L2meas}
    Let $\cA$ be a tracial von Neumann algebra. A function $f:[0, T]\to L^\infty(\cA)$ is \emph{$L^2$-measurable} if it is Bochner measurable as an $L^2(\cA)$-valued function, and \emph{bounded} if
    \[
    	\|f\|_{L^\infty L^\infty}:=\operatorname*{ess\,sup}_{t\in [0, T]}\|f_t\|_\infty<+\infty.
    \]
    We write $L^\infty_2([0, T], \cA)$ for the space of bounded $L^2$-measurable functions, and, for a finite index set $I$, $L^\infty_2([0, T], \cA^I_{sa})$ for families $(h^k)_{k\in I}$ of such functions with self-adjoint values. Here and below, for a space $X$ we write $X^I:=\bigoplus_{k\in I}X$ for the families $(x^k)_{k\in I}$ in $X$.
\end{defn}

\begin{rem}
%Since the unit ball of $\cA$ is closed in $L^2(\cA)$, the map $x\mapsto\|x\|_\infty$ is lower semi-continuous on $L^2(\cA)$, so $t\mapsto\|f_t\|_\infty$ is measurable for $f\in L^\infty_2([0, T], \cA)$. 
On bounded subsets of $\cA$, the $L^2$ norm induces the strong operator topology, so $L^2$-measurability coincides with measurability in the strong operator topology. It is strictly weaker than Bochner measurability in $L^\infty(\cA)$. For example, take $\cA=L^\infty([0, 1])$ and $f_t=\id_{[0, t]}$. Then $f$ is continuous in $L^2(\cA)$, but $\|f_t-f_s\|_\infty=1$ for $s\neq t$. If $N\subset[0, 1]$ is a null set, then $f([0, 1]\backslash N)$ is an uncountable set of points at mutual distance $1$, so it is not contained in a separable subspace of $L^\infty(\cA)$. By Proposition~\ref{prop:Pettis}, $f$ is not Bochner measurable as an $L^\infty(\cA)$-valued function.
\end{rem}

The following standard extension of H\"older's inequality shows that products of Bochner integrable functions are again Bochner integrable, with explicit exponents.

\begin{lem} \label{lem:Bochcomposition}
    Let $\cA$ be a tracial von Neumann algebra and suppose that $f\in L^{p_1}([0, T], L^{p_2}(\cA))$ and $g\in L^{q_1}([0, T], L^{q_2}(\cA))$ with $p_i, q_i\in[1, \infty]$ and $\frac{1}{p_i}+\frac{1}{q_i}\leq 1$ for $i=1, 2$.% are Bochner integrable with respect to the $\|\cdot\|_{L^{p_2}(\cA)}$ and $\|\cdot\|_{L^{q_2}(\cA)}$ norms respectively. 
    Then, 
    \[
    	fg\in L^{r_1}([0, T], L^{r_2}(\cA)),\qquad\text{where}\quad\frac{1}{r_1} = \frac{1}{p_1} + \frac{1}{q_1},\;\; \frac{1}{r_2} = \frac{1}{p_2} + \frac{1}{q_2}.
    \]
\end{lem}

Lemma~\ref{lem:Bochcomposition} requires both factors to be Bochner measurable in their own norms. However, we will often multiply by a bounded function that is only $L^2$-measurable in the sense of Definition~\ref{defn:L2meas}. The next lemma covers this case.

\begin{lem}\label{lem:boundedproduct}
    Let $\cA$ be a tracial von Neumann algebra.
    \begin{enumerate}
        \item Let $p\in\{1, 2\}$, $f\in L^p(\cA)$, and let $h^{(n)}\in L^\infty(\cA)$ with $\sup_n\|h^{(n)}\|_\infty<\infty$ and $\|h^{(n)}\|_2\to 0$. Then, $\|fh^{(n)}\|_p+\|h^{(n)}f\|_p\to 0$.
        \item Let $f\in L^2([0, T], L^2(\cA))$, and let $h\in L^\infty_2([0, T], \cA)$. Then, 
        \begin{gather*}
        	\text{$t\mapsto f_th_t$,\qquad $t\mapsto h_tf_t$\qquad belong to $L^2([0, T], L^2(\cA))$,\;\; and}\\
        	\|f_th_t\|_2,\;\|h_tf_t\|_2\leq \|h\|_{L^\infty L^\infty}\|f_t\|_2\qquad\text{for almost every $t\in[0,T]$.}
        \end{gather*}
        \item Let $f^{(n)}\to f$ and $g^{(n)}\to g$ in $L^2([0, T], L^2(\cA))$, and let $h^{(n)}, h\in L^\infty_2([0, T], \cA)$ have a common bound $C$, such that $\|h^{(n)}_t-h_t\|_2\to 0$ for almost every $t\in[0,T]$. Then,
        \begin{gather*}
        	f^{(n)}h^{(n)}\to fh,\qquad h^{(n)}f^{(n)}\to hf\qquad \text{in $L^2([0, T], L^2(\cA))$,\;\;and}\\
        	f^{(n)}h^{(n)}g^{(n)}\to fhg,\qquad \tau(f^{(n)}h^{(n)})g^{(n)}\to \tau(fh)g\qquad\text{in $L^1([0, T], L^1(\cA))$.}
        \end{gather*}
    \end{enumerate}
\end{lem}

%\begin{lem} \label{lem:Bochcomposition}
%    If $f(t)\in L^p([0, T],\mathscr{B}(\hhh))$ is Bochner integrable (with the operator norm) and $g(t)\in L^q([0, T], \hhh)$, then $f(t)[g(t)] \in L^r([0, T], \hhh)$ where $\frac{r}{p}+\frac{r}{q} \leq 1$ and $r\geq 1$.
%\end{lem}

%\begin{proof}
%    First note that \begin{align*}
%        \int_0^T\|f(t)[g(t)]\|_{\hhh}^rdt &\leq \int_0^T \|f(t)\|_{\mathscr{B}(\hhh)}^r\|g(t)\|^r_{\hhh}\dd t\\
%        &\leq (\int_0^T \|f(t)\|^p_{\mathscr{B}(\hhh)}\dd t)^{r/p}(\int_0^T \|g(t)\|_{\hhh}^q)^{r/q}(\int_0^T 1\dd t)^{1-r/p -r/q} < +\infty.
 %   \end{align*}
 %   We then need to check Bochner measurability. We can not that there are sequences of measurable simple functions if $s_n = \sum_{i\in I_n} a_i\id_{E_i}(t) $ and $r_n=\sum_{i\in J_n} \eta_i\id_{F_i}(t)$ where $s_n\to f$ and $r_n\to g$ pointwise a.e. We can then consider $K_n = I_n\times J_n$ and for $(i, j)\in K_n$ define $G_{i, j} := E_i\cap F_j \subset [0, T]$ which is the intersection of (Lebesgue) measurable sets and thus measurable. Finally, we can let $\xi_{i, j} = a_i(\eta_j)$ we claim that $\lim_{n\to +\infty} \sum_{(i,j)\in K_n} \xi_{i, j}\id_{K_{i, j}} = f(t)[g(t)]$ pointwise a.e. as if pick $t$ not in either null sets where $s_n$ and $r_n$ do not converge we $s_n(t)\to f(t)$ in operator norm and $r_n(t)\to g(t)$ in norm then $s_n(t)[r_n(t)]\to f(t)[g(t)]$ in norm as we desired.
%\end{proof}

The following version of the fundamental theorem of calculus for Bochner functions connects the metric notion of Section~\ref{sec:AC} with Bochner integrals. For $p=q=2$, see also \cite[Lemma~A.1]{FeeVisc}.

\begin{prop}\label{prop:fundthmBoch}
    Let $\cA$ be a tracial von Neumann algebra, $1\leq p\leq +\infty$, $1< q< +\infty$, and $f: [0, T]\to L^q(\cA)$. Then the following are equivalent:
    \begin{enumerate}
        \item $f$ is $AC_p$.
        \item $f$ is differentiable a.e.\ and $f'\in L^p([0, T], L^q(\cA))$ with
        \[
        	f_t-f_s = \int_s^t f'_r\, \dd r \qquad\text{for all\; $0\leq s\leq t\leq T$}.
        \]
        \item There is a $g\in L^p([0, T], L^q(\cA))$ such that $f_t - f_s = \int_s^t g_r\,\dd r$ for all $0\leq s\leq t\leq T$. In this case, $g = f'$ almost everywhere, i.e., they are the same element of $L^p([0, T], L^q(\cA))$.
    \end{enumerate}
\end{prop}

\subsection{Free It\^o calculus}\label{sec:noisepreliminaries}

We recall the free It\^o calculus of \cite{FreeStocCalcBS} and extend it slightly for later use. Many of the techniques used here were first introduced in \cite{PiXu,triprocess,BianeFreeunitBM}.

Throughout this subsection, $\cA$ is a tracial von Neumann algebra with a \emph{filtration} $\fA=\{\cA_t\}_{t\in [0, T]}$, i.e., an increasing family of von Neumann subalgebras, $\cA_s\subseteq\cA_t$ for $s\leq t$. For a von Neumann subalgebra $\cC\subseteq\cA$, we write $\sfE_{\cC}$ for the unique trace-preserving conditional expectation from $\cA$ onto $\cC$. One can check that $\sfE_{\cC}=\imath^*$, where $\imath$ also denotes the $L^2$ extension of the inclusion map $\imath: \cC\hookrightarrow\cA$ (cf.\ Definition~\ref{defn:inclu}). It extends to a contraction from $L^p(\cA)$ onto $L^p(\cC)$ for every $p\in [1, \infty]$. 

A \emph{process} is a measurable map $f:[0, T]\to L^q(\cA)$, $q\in [1, \infty]$. A process is said to be \emph{adapted} if $f_t\in L^q(\cA_t)$ for all $t\in[0,T]$. We call $f$ \emph{progressively measurable}, and write $f\in L^p([0, T], L^q(\cA))^{pm}$, if $f|_{[0, t]}\in L^p([0, t], L^q(\cA_t))$ for all $t\in [0, T]$. A \emph{biprocess} is a process with values in $L^2(\cA\overline{\otimes}\cA)$, and we define $L^p([0, T], L^2(\cA\overline{\otimes}\cA))^{pm}$ in the same way, with $\cA_t\overline{\otimes}\cA_t$ in place of $\cA_t$. We write $L^\infty_2([0, T], \cA)^{pm}$ for the progressively measurable elements of $L^\infty_2([0, T], \cA)$. By Lemma~\ref{lem:boundedproduct}(2), products and adjoints of elements of $L^\infty_2([0, T], \cA)^{pm}$ again belong to $L^\infty_2([0, T], \cA)^{pm}$.

A \emph{free Brownian motion} adapted to a filtration $\fA$ is a process $(B_t)_{t\in [0, T]}$ with $B_0=0$ and $B_t\in\cA_t$, such that each increment $B_t-B_s$ is free from $\cA_s$ and has the semi-circular distribution of variance $t-s$. We say that free Brownian motions $B^1, \dots, B^N$ are \emph{freely independent} if, for all $s<t$, the increments $B^1_t-B^1_s, \dots, B^N_t-B^N_s$ are free from each other and jointly free from $\cA_s$.

The typical example of a filtration is generated by a fixed algebra and a free Brownian motion. Let $\cA_0\in\www$ and let $B=(B_r)_{r\in [0, T]}$ be a free Brownian motion that is free from $\cA_0$. By the uniqueness of the free product (Section~\ref{sec:laws}),
\[
	\cA_0*W^*(\{B_r: r\in [0, t]\}) = W^*\big(\cA_0\cup\{B_r: r\in [0, t]\}\big)\qquad\text{for every $t\in [0, T]$,}
\]
and these algebras form a filtration of $\cA_0*W^*(\{B_r: r\in [0, T]\})$ with respect to which $B$ is a free Brownian motion.

A \emph{simple adapted biprocess} is a map from $[0, T]$ to the tensor product $\cA\otimes\cA$ of the form
\[
	\psi_t = \sum_{j=0}^{J-1} \psi_j\, \id_{[t_j, t_{j+1})}(t),\qquad \psi_j\in \cA_{t_j}\otimes\cA_{t_j},
\]
for a partition $0=t_0<t_1<\cdots<t_J=T$. For $\xi=\sum_i a_i\otimes b_i\in\cA\otimes\cA$ and $x\in\cA$ we write $\xi\#x:=\sum_ia_ixb_i$, which does not depend on the representation of $\xi$. The It\^o integral of $\psi$ against a free Brownian motion $B$ is defined by
\begin{equation*}
    \int_0^T \psi_t\# \dd B_t := \sum_{j=0}^{J-1} \psi_j\#(B_{t_{j+1}}-B_{t_j}).
\end{equation*}

We write $\|\cdot\|$ for the norm of $L^2(\cA\overline{\otimes}\cA)$, and also use $\langle\cdot, \cdot\rangle$ for its inner product, so that $\langle a\otimes b, c\otimes d\rangle =\tau(c^*a)\tau(d^*b)$ and $\|a\otimes b\|=\|a\|_2\|b\|_2$.

\medskip
The following is an adaptation of \cite[Propositions 3.1.1 and 3.1.2]{FreeStocCalcBS}, proven in Appendix~\ref{app:Ito}.

\begin{prop}[It\^o isometry]\label{prop:itoisometry}
    Let $B^1, \dots, B^N$ be freely independent free Brownian motions and let $\psi, \eta$ be simple adapted biprocesses. Then
    \[
    	\Big\langle \int_0^T \psi_t\#\dd B^k_t , \int_0^T\eta_t\#\dd B^l_t\Big\rangle= \delta_{kl}\int_0^T\langle \psi_t, \eta_t\rangle\,\dd t,
    \]
    where the inner products are those of $L^2(\cA)$ and $L^2(\cA\overline{\otimes}\cA)$ respectively. 
    
    In particular, the map $\psi\mapsto \int_0^T \psi_t\# \dd B^k_t$ extends to an isometry from $L^2([0, T], L^2(\cA\overline{\otimes} \cA))^{pm}$ to $L^2(\cA)$. Moreover, $\sfE_{\cA_s}\big(\int_s^t\psi_r\#\dd B^k_r\big)=0$ for $s\leq t$, and $t\mapsto \int_0^t\psi_r\#\dd B^k_r$ is continuous in $L^2(\cA)$.
\end{prop}

The proof also gives the conditional expectations: for any $x\in\cA_s$,
\begin{equation}\label{eq:condexpincrement}
    \sfE_{\cA_s}\big((B^k_t-B^k_s)\,x\,(B^l_t-B^l_s)\big)=\delta_{kl}(t-s)\tau(x)\un_{\cA}.
\end{equation}

The integrands we use are built from bounded processes, which are generally not simple. However, we can approximate them by adapted step processes without increasing the operator norm (cf.\ \cite{FreeStocCalcBS}).

\begin{lem}\label{lem:simpleapprox}
    Let $f\in L^2([0, T], L^2(\cA))^{pm}$. Then there are processes $f^{(n)}$ of the form
    \[
    	f^{(n)}_t=\sum_{j=0}^{n-1}x_j\,\id_{[t_j, t_{j+1})}(t),\qquad t_j:=jT/n,\quad x_j\in L^2(\cA_{t_j}),
    \]
    such that $f^{(n)}\to f$ in $L^2([0, T], L^2(\cA))$. Furthermore, if $f$ is self-adjoint, then so are the $x_j$, and if $f\in L^\infty_2([0, T], \cA)^{pm}$, then $x_j\in\cA_{t_j}$ with $\|x_j\|_\infty\leq \|f\|_{L^\infty L^\infty}$.
\end{lem}

With this lemma, the operator norm bound of \cite[Theorem 3.2.1]{FreeStocCalcBS} extends from simple adapted biprocesses to finite sums of tensor products of bounded processes.

\begin{prop}\label{prop:BSbound}
    Let $a^1, \dots, a^J, b^1, \dots, b^J\in L^\infty_2([0, T], \cA)^{pm}$, let $\psi:=\sum_{j=1}^J a^j\otimes b^j$, and let $B$ be a free Brownian motion adapted to $\fA$. Then $\psi\in L^2([0, T], L^2(\cA\overline{\otimes}\cA))^{pm}$, and 
    \[
    	\biggl\|\int_s^t\psi_r\#\dd B_r\biggr\|_\infty\leq 2\sqrt2\,(t-s)^{1/2}\sum_{j=1}^J\|a^j\|_{L^\infty L^\infty}\|b^j\|_{L^\infty L^\infty}\qquad \text{for every $0\leq s\leq t\leq T$}.
    \]
\end{prop}

For integrands that are continuous in $L^2$, the integrals can be approximated by their values at finitely many times (cf.\ \cite{FreeStocCalcBS,triprocess}).

\begin{lem}\label{lem:leftpoint}
    Let $t\in[0, T]$, $C>0$ and $\omega:[0, \infty)\to[0, \infty)$ non-decreasing, and let $a, b\in L^\infty_2([0, T], \cA)^{pm}$ with $\|a_r\|_\infty, \|b_r\|_\infty\leq C$ and $\|a_r-a_s\|_2, \|b_r-b_s\|_2\leq\omega(|r-s|)$ for all $r, s$, and let $B$ be a free Brownian motion adapted to $\fA$. Let $0=t_0<\dots<t_J=t$ be a partition of mesh size at most $h$, and $\Delta B_j:=B_{t_{j+1}}-B_{t_j}$. Then,
    \begin{align*}
    	\biggl\|\int_0^t(a_r\otimes b_r)\#\dd B_r-\sum_ja_{t_j}\Delta B_jb_{t_j}\biggr\|_2&\leq 2Ct^{1/2}\omega(h),\\
    	\biggl\|\int_0^ta_rb_r\,\dd r-\sum_ja_{t_j}b_{t_j}(t_{j+1}-t_j)\biggr\|_2&\leq 2Ct\,\omega(h).
    \end{align*}
\end{lem}

For the rest of this subsection, let $B^1, \dots, B^N$ be freely independent free Brownian motions. An \emph{It\^o process} is a process of the form
\begin{equation}\label{eq:itoprocess}
	Z_t=Z_0+\int_0^tf_r\,\dd r+\sum_{k=1}^N\int_0^t\psi^k_r\#\dd B^k_r,\qquad t\in [0, T],
\end{equation}
with given initial value $Z_0\in L^2(\cA_0)$, drift $f\in L^1([0, T], L^1(\cA))^{pm}$, and noise coefficients $\psi^1, \dots, \psi^N\in L^2([0, T], L^2(\cA\overline{\otimes}\cA))^{pm}$. 

\begin{lem} \label{lem:traceint2term}
    Let $Z$ be an It\^o process as in \eqref{eq:itoprocess}, and set
    \[
    	R_t:=\int_0^t \Big(2\re\langle f_r, Z_r\rangle+\sum_{k=1}^N \|\psi_r^k\|^2\Big)\,\dd r.
    \]
    \begin{enumerate}
        \item If $f\in L^1([0, T], L^2(\cA))$, then $\|Z_t\|_2^2-\|Z_0\|_2^2=R_t$ for all $t\in [0, T]$.
        \item If $\sup_{t\in [0, T]}\|Z_t\|_\infty<\infty$, then $\|Z_t\|_2^2-\|Z_0\|_2^2\leq R_t$ for all $t\in [0, T]$.
    \end{enumerate}
\end{lem}

We also need a product rule. It is a slight extension of \cite[Theorem 4.1.2]{FreeStocCalcBS} to several Brownian motions and drifts. For biprocesses, we use the module operations $(a\otimes b)(\un\otimes y)=a\otimes by$ and $(x\otimes\un)(a\otimes b)=xa\otimes b$, and the contraction $\llangle a\otimes b, c\otimes d\rrangle:=\tau(bc)\,ad$.

\begin{lem}[Mixed It\^o formula] \label{lem:mixitoformula}
    Let $Z$ and $\tilde{Z}$ be two It\^o processes as in \eqref{eq:itoprocess}, with initial values $Z_0, \tilde{Z}_0\in\cA_0$, drifts $f, g\in L^\infty_2([0, T], \cA)^{pm}$, and noise coefficients $\psi^k, \eta^k$, respectively, each of which is a finite sum of biprocesses $a\otimes b$ with $a, b\in L^\infty_2([0, T], \cA)^{pm}$. Then, for every $t\in [0, T]$,
    \begin{align*}
        Z_t\tilde{Z}_t &= Z_0\tilde{Z}_0 + \int_0^{t} \biggl(f_r\tilde{Z}_r +Z_rg_r +\sum_{k=1}^N \llangle \psi_r^k, \eta_r^k \rrangle\biggr) \dd r \\
        &\hspace{8em}+ \sum_{k=1}^N\int_0^t  \Big(\psi_r^k(\un\otimes \tilde{Z}_r )+ (Z_r\otimes \un)\eta_r^k\Big)\# \dd B^k_r .
    \end{align*}
\end{lem}

Our relaxations require enlarging the algebra while keeping the noise. We therefore introduce the following notion.

\begin{defn}\label{defn:filteredext}
    Let $(B^k)_{k\in I}$ be freely independent free Brownian motions adapted to $(\cA_t)$. A \emph{filtered extension} of $\cA$ is a triple $(\cB, \imath, (\cB_t))$ of an algebra $\cB\in\www$, a trace-preserving inclusion $\imath:\cA\hookrightarrow\cB$, and a filtration $(\cB_t)_{t\in[0, T]}$ of $\cB$ with $\imath(\cA_t)\subseteq\cB_t$ for all $t$, such that the $\imath(B^k)$, $k\in I$, are freely independent free Brownian motions adapted to $(\cB_t)$.
\end{defn}

\begin{rem}\label{rem:inclusionIto}
    Let $(\cB, \imath, (\cB_t))$ be a filtered extension of $\cA$. Then $\imath$ extends to isometries $L^p(\cA)\to L^p(\cB)$, and thus commutes with Bochner integrals. It also commutes with It\^o integrals, i.e., for $\psi\in L^2([0, T], L^2(\cA\overline{\otimes}\cA))^{pm}$, we have that
    \[
    	\imath\biggl(\int_0^T\psi_t\#\dd B^k_t\biggr) = \int_0^T(\imath\otimes\imath)(\psi_t)\#\dd\imath(B^k_t).
    \]
    For simple biprocesses this holds by definition, and in general by Proposition~\ref{prop:itoisometry}, since both sides are isometric in $\psi$. In particular, $\imath$ maps solutions of \eqref{eq:thmnoisunitwellpose} and \eqref{eq:thmnoisvNeumanwellpose} with family $\bsigma$ to solutions with family $\imath(\bsigma)$.
\end{rem}

The next result states that limits in law, as in Lemma~\ref{lem:curvelimit}, are compatible with filtrations and free Brownian motions. It is based on the standard fact that freeness passes to limits in law \cite{MingoSpeicher2017}. We use it in Section~\ref{sec:genresult}.

\begin{lem}\label{lem:pathlimitadapted}
    In the setting of Lemma~\ref{lem:curvelimit}, let $(\cA_t)_{t\in [0, T]}$ be a filtration of $\cA$, suppose that each $Y^{(n)}_j$ is adapted, and let $\cB_t:=W^*\big(\imath(\cA_t)\cup\{Y_{j, r}: j\in J,\ r\in [0, t]\}\big)$. Then the following are true:
    \begin{enumerate}
        \item $(\cB_t)$ is a filtration of $\cB$ with $\imath(\cA_t)\subseteq\cB_t$, and each $Y_j$ is adapted to it.
        \item If $I$ is a finite index set and $(B^k)_{k\in I}$ are freely independent free Brownian motions adapted to $(\cA_t)$, then the same holds for $\imath(B^k)$ with respect to $(\cB_t)$. In particular, $(\cB, \imath, (\cB_t))$ is a filtered extension of $\cA$.
    \end{enumerate}
\end{lem}

\section{Well-posedness of the state equation} \label{sec:wellpossed}

In this section we prove well-posedness of the Schr\"odinger equation \eqref{eq:neumanunitary} and of the von Neumann equation \eqref{eq:neumannctrl}, with and without noise. We handle all cases at once. The equations are driven by a family $\bsigma=(\sigma^0, (\sigma^k)_{k\in I})$, consisting of a drift $\sigma^0$, the Hamiltonian applied to the system, and of the coefficients $\sigma^k$ of free noise $\sum_k\{\sigma^k_t, \dd B^k_t\}$. The coefficients may be fixed operators, as for ambient noise, or depend on the controls, as for regulator noise. The noiseless equations are the case $I=\emptyset$. In Section~\ref{sec:noisesetting}, we introduce the noise model and define what we mean by a solution. Sections~\ref{sec:wellposedunitary} and \ref{sec:wellposedvN} prove well-posedness of the Schr\"odinger and the von Neumann equation, respectively. In Section~\ref{sec:noiselesscase} we specialize to the noiseless case. In the absence of noise, we get more. The solutions are absolutely continuous, the stability estimate becomes linear, and uniqueness holds without assuming that the solution is bounded. Conversely, we show in Section~\ref{sec:unitarytoctrl} that every $AC_2$ curve of unitaries starting at $\un_{\cA}$ has a unique driving control.

The strategy is the same for both equations. For bounded drifts and coefficients a standard Picard--Lindel\"of argument gives a solution. An energy estimate then shows that these solutions depend continuously on $\bsigma$ in $L^2([0, T], L^2(\cA))$, which lets us pass to general $\bsigma$ by approximation. All convergences in these existence proofs are in norm.

\subsection{The noise models}\label{sec:noisesetting}

Throughout the rest of this section, $\cA$ is a tracial von Neumann algebra with a filtration $\{\cA_t\}_{t\in [0, T]}$, $I$ is a finite index set, and $(B^k)_{k\in I}$ are freely independent free Brownian motions adapted to it, as in Section~\ref{sec:noisepreliminaries}. The typical example is $\cA= \cA_0*W^*(\{B^k_s: s\in [0, T],\ k\in I\})$ with $\cA_t= \cA_0*W^*(\{B^k_s: s\in [0, t],\ k\in I\})$, as in Theorem~\ref{thm:genrelax}.

Let $\hat{I}:=\{0\}\sqcup I$. The equations of this paper are driven by a family $\bsigma=(\sigma^k)_{k\in\hat{I}}$ in the space $L^2([0, T], L^2(\cA)^{\hat{I}}_{sa})^{pm}$, where $\sigma^0$ is the \emph{drift}, and $\sigma^k$, $k\in I$, are the \emph{noise coefficients}. Here, $L^2(\cA)^{\hat{I}}=\bigoplus_{k\in\hat{I}}L^2(\cA)$ is the Hilbert direct sum. 
We write $\|\cdot\|_{L^2L^2}$ for the norm of $L^2([0, T], L^2(\cA))$ and of $L^2([0, T], L^2(\cA)^I)$ for finite $I$. 
The total noise is given by
\begin{equation}\label{eq:noisedef}
    M^{\bsigma}_t:=\sum_{k\in I}\int_0^t\bigl\{\sigma^k_r, \dd B^k_r\bigr\},
\end{equation}
where $\{x,y\}:=xy+yx$ denotes the anti-commutator. Here and below, an expression such as $a\,\dd B_s\,b$ stands for the It\^o integral of the biprocess $a\otimes b$, i.e., $(a\otimes b)\#\dd B_s$. For instance, $\{\sigma^k_s, \dd B^k_s\}U_s$ is the integral of $\sigma^k_s\otimes U_s+\un\otimes \sigma^k_sU_s$ against $\dd B^k_s$. Similarly, $\dd M^{\bsigma}_s\,U_s$ and $[\dd M^{\bsigma}_s, X_s]$ stand for the corresponding sums of It\^o integrals against the $\dd B^k$, $k\in I$. 

%A family indexed by a subset of $\hat{I}$ is extended by zero, so that all the objects below are defined for it, and families are added componentwise. For a process $\alpha$ we write $\bsigma+\alpha$ for the family with drift $\sigma^0+\alpha$ and the same noise coefficients. Truncated families and bounded solutions of the equations below lie in $L^\infty_2([0, T], \cA)^{pm}$ (Definition~\ref{defn:L2meas} and Section~\ref{sec:noisepreliminaries}).

\medskip
We have two types of noise in mind, \emph{ambient noise} and \emph{regulator noise}\footnote{We avoid the terms \emph{individual} and \emph{common noise} from mean-field games, where both kinds of noise are always on. Their analogs here are both ambient noise.}. Ambient noise is always on. One can think of it as noise inherent to the experimental setup (e.g., magnetic field fluctuations from lights in the lab). Its coefficients do not depend on the control. The simplest case is a constant multiple of the identity, $\sigma^k=\frac{s}{2}\un_{\cA}$ with $s\in\rrr$, for which $\{\sigma^k, \dd B^k\}=s\,\dd B^k$. Regulator noise comes from the mechanisms that implement the controls, and can be thought of as calibration error. We assume that each regulator's error is proportional to the strength of its control, and that different regulators have independent errors.

The \emph{controlled setting} combines both. Here, the noise index set is a disjoint union $I=I_A\sqcup I_R$ of finite sets, where $I_A$ labels the ambient noises and $I_R$ labels the controls and their regulators, and we write $\hat{I}_A:=\{0\}\sqcup I_A$. The \emph{uncontrolled} family $\bsigma=(\sigma^k)_{k\in\hat{I}_A}$, consisting of an uncontrolled drift and the ambient coefficients, is independent of the controls. The controls are $\balpha=(\alpha^\ell)_{\ell\in I_R}\in L^2([0, T], L^2(\cA)^{I_R}_{sa})^{pm}$, and each regulator has an intensity $\kappa_\ell\in\rrr$. The \emph{controlled drift} is the total Hamiltonian applied by the controls,
\[
    \alpha^0:=\sum_{\ell\in I_R}\alpha^\ell,\qquad\text{so that}\qquad \|\alpha^0\|_2\leq|I_R|^{1/2}\|\balpha\|_2,\quad \|\balpha\|_2^2:=\sum_{\ell\in I_R}\|\alpha^\ell\|_2^2.
\]
We write $\kappa\balpha$ for the family with drift $\alpha^0$ and noise coefficients $(\kappa_\ell\alpha^\ell)_{\ell\in I_R}$. The total noise then splits into an ambient and a regulator part,
\begin{equation}\label{eq:controlledcoeff}
    M^{\bsigma}_t=\sum_{k\in I_A}\int_0^t\bigl\{\sigma^k_r, \dd B^k_r\bigr\},\qquad M^{\kappa\balpha}_t:=\sum_{\ell\in I_R}\int_0^t\kappa_\ell\bigl\{\alpha^\ell_r, \dd B^\ell_r\bigr\}.
\end{equation}

To keep the propagator unitary, so that the change of variables \eqref{eq:neumannchangeovari} still holds, the noisy equations need It\^o corrections, which we now derive. The free It\^o calculus rules are 
\[
	\dd B^{k}\,a\,\dd B^{k'}=\delta_{kk'}\,\tau(a)\un_{\cA}\,\dd t\qquad \text{and}\qquad \dd B^{k}\,a\,\dd t=0\qquad \text{for $a\in\cA_t$ and $k,k'\in I$}.
\]
Furthermore, expanding $\{\sigma^k,\dd B^k\}\,Y\,\{\sigma^k,\dd B^k\}$ into four terms gives
\[
    \{\sigma^k,\dd B^k\}\,Y\,\{\sigma^k,\dd B^k\}=\mathsf{J}_{\sigma^k}(Y)\,\dd t,\qquad \mathsf{J}_a(Y):=\tau(Y)a^2+2\tau(aY)a+\tau(a^2Y)\un_{\cA},
\]
and the cross terms between different noises vanish. Hence, $\dd M^{\bsigma}_t\,\dd M^{\bsigma}_t=\mathsf{G}^{\bsigma}_t\,\dd t$, where
\begin{equation}\label{eq:noiseG}
    \mathsf{G}^{\bsigma}:=\sum_{k\in I}\mathsf{J}_{\sigma^k}(\un_{\cA}).
\end{equation}
Writing $a^2-b^2 = a(a-b)+(a-b)b$ and using $|\tau(a)|\leq \|a\|_1\leq \|a\|_2$, one checks that
\begin{equation}\label{eq:Jbounds}
    \|\mathsf{J}_a(\un_{\cA})\|_1\leq 4\|a\|_2^2,\qquad \|\mathsf{J}_a(\un_{\cA})-\mathsf{J}_b(\un_{\cA})\|_1\leq 4(\|a\|_2+\|b\|_2)\|a-b\|_2,
\end{equation}
i.e., $\mathsf{J}_a(\un_{\cA})\in L^1(\cA)$ for every $a\in L^2(\cA)$ and $a\mapsto \mathsf{J}_a(\un_{\cA})$ is locally Lipschitz.

With the mixed It\^o formula, Lemma~\ref{lem:mixitoformula}, the unitary evolution under this noise is the free stochastic Schr\"odinger equation (cf.\ \eqref{eq:introcontrolled})
\begin{equation}\label{eq:noiseunitary}
    \dd U_t = -i\big(\dd M^{\bsigma}_t+\sigma^0_t\,\dd t\big)U_t - \frac12\mathsf{G}^{\bsigma}_t\,U_t\,\dd t,\qquad U_0 = \un_{\cA},
\end{equation}
where the It\^o correction $-\frac12\mathsf{G}^{\bsigma}_tU_t\,\dd t$ keeps $U_t$ unitary (see the proof of Theorem~\ref{thm:wellposenoisyunitary}).

The mixed It\^o formula applied to $X=UX_0U^*$ then gives the stochastic Liouville--von Neumann equation (cf.\ \eqref{eq:introcontrolledX})
\begin{equation}\label{eq:noisevNeum}
    \dd X_t = -i\big[\dd M^{\bsigma}_t+\sigma^0_t\,\dd t, X_t\big] + \mathsf{L}_{\bsigma_t}(X_t)\,\dd t,
\end{equation}
with the Lindbladian
\begin{equation}\label{eq:lindbladian}
    \mathsf{L}_{\bsigma}(X) := \sum_{k\in I}\Big(\mathsf{J}_{\sigma^k}(X)-\tfrac12\{\mathsf{J}_{\sigma^k}(\un_{\cA}),X\}\Big).
\end{equation}
For $\sigma^k=\frac{s}{2}\un_{\cA}$, the $k$-th term is $s^2(\tau(X)\un_{\cA}-X)$, the free depolarizing generator.

In the controlled setting, families indexed by subsets of $\hat{I}$ are extended by zero and added componentwise. So $\bsigma+\kappa\balpha$ is the family with drift $\sigma^0+\alpha^0$ and noise coefficients $\sigma^k$, $k\in I_A$, and $\kappa_\ell\alpha^\ell$, $\ell\in I_R$. We write $U^{\balpha}:=U^{\bsigma+\kappa\balpha}$ and $X^{\balpha}:=X^{\bsigma+\kappa\balpha, X_0}$ for the corresponding solutions, and speak of the equations \emph{with control $\balpha$}. All the objects above are sums over the index set, so the total noise is $M^{\bsigma}+M^{\kappa\balpha}$, the total It\^o correction is $\mathsf{G}^{\bsigma}+\mathsf{G}^{\kappa\balpha}$, and similarly for $\mathsf{L}$ and for $\Gamma$ below. Since $\mathsf{J}_{\kappa a}=\kappa^2\mathsf{J}_a$, the regulator parts are
\[
    \mathsf{G}^{\kappa\balpha}=\sum_{\ell\in I_R}\kappa_\ell^2\mathsf{J}_{\alpha^\ell}(\un_{\cA}),\qquad \mathsf{L}_{\kappa\balpha}(X)=\sum_{\ell\in I_R}\kappa_\ell^2\Big(\mathsf{J}_{\alpha^\ell}(X)-\tfrac12\{\mathsf{J}_{\alpha^\ell}(\un_{\cA}),X\}\Big).
\]
When $I=\emptyset$, we have $M^{\bsigma}\equiv 0$, $\mathsf{G}^{\bsigma}=0$, and $\mathsf{L}_{\bsigma}=0$, so \eqref{eq:noiseunitary} and \eqref{eq:noisevNeum} reduce to \eqref{eq:neumanunitary} and \eqref{eq:neumannctrl}, respectively, with control $\alpha:=\sigma^0$.

For $d>1$, state $\ind$ is driven by the drift $\sigma^{0, \ind}+\sum_{\ell\in I_R}c_{\ell, \ind}\alpha^\ell$ and the regulator noise coefficients $\kappa_\ell c_{\ell, \ind}\alpha^\ell$, as in the introduction. The $d$ equations are decoupled, so well-posedness follows componentwise, and for the rest of this section we take $d=1$ and $c_{\ell, \ind}=1$.

\begin{rem}\label{rem:noiselessalgebra}
    When $I=\emptyset$, the equations below do not involve Brownian motions. The results of this section then hold, with the same proofs, for an arbitrary tracial von Neumann algebra $\cA$ without Brownian motions, and the constant filtration $\cA_t=\cA$. In that case, progressive measurability is no restriction, i.e., $L^2([0, T], L^2(\cA)_{sa})^{pm} = L^2([0, T], L^2(\cA)_{sa})$.
\end{rem}

\begin{rem}\label{rem:lindbladdoublecomm}
    The Lindbladian can be expressed as an averaged double commutator. Indeed, let $\bsigma\in L^2(\cA_0)^I_{sa}$ be constant in time, so that $M^{\bsigma}_t=\sum_k\{\sigma^k,B^k_t\}$. Since the $B^k_t$ are free from $\cA_0$ and from each other, we have that for $Y\in\cA_0$,
    \begin{equation}\label{eq:freecontraction}
        \sfE_{\cA_0}(B^{k}_t\,YB^{k'}_t)=t\,\delta_{kk'}\,\tau(Y)\un_{\cA},\qquad \sfE_{\cA_0}(B^{k}_t\,Y)=\sfE_{\cA_0}(YB^{k}_t)=0.
    \end{equation}
    Hence, for $X\in\cA_0$ and every $t>0$,
    \begin{equation}\label{eq:lindbladdoublecomm}
        \mathsf{L}_{\bsigma}(X)=\frac1t\sfE_{\cA_0}\Big(M^{\bsigma}_t X M^{\bsigma}_t-\tfrac{1}{2}\{(M^{\bsigma}_t)^2,X\}\Big)=-\frac1{2t}\sfE_{\cA_0}\big([M^{\bsigma}_t,[M^{\bsigma}_t,X]]\big).
    \end{equation}
    The same holds when $\cA_0$ is replaced by $\cA_s$ and $B^k_t$ by the increments $B^k_{s+t}-B^k_s$, for $\bsigma\in L^2(\cA_s)^I_{sa}$ and $X\in\cA_s$. Consequently, $\mathsf{L}_{\bsigma}(\un_{\cA})=0$, $\tau(\mathsf{L}_{\bsigma}(X))=0$, and $\tau(Y\mathsf{L}_{\bsigma}(X))=\tau(\mathsf{L}_{\bsigma}(Y)X)$ for any $X, Y\in\cA_0$. Moreover, since $\tau\circ \sfE_{\cA_0}=\tau$ and $[M^{\bsigma}_t,X]^*=-[M^{\bsigma}_t,X]$ for self-adjoint $X$, we also get
    \[
    	\tau(X\mathsf{L}_{\bsigma}(X))=-\frac1{2t}\|[M^{\bsigma}_t,X]\|_2^2\leq 0.
    \]
    Lemma~\ref{lem:energyidentity}(2) below proves this dissipation identity directly, for all $\bsigma\in L^2(\cA)^{\hat{I}}_{sa}$ and $X\in\cA_{sa}$.
\end{rem}

We now make precise what it means to solve \eqref{eq:noiseunitary} and \eqref{eq:noisevNeum}. We use the integral form, in which the drift is a Bochner integral in $L^1(\cA)$ and the noise terms are It\^o integrals in $L^2(\cA)$.

\begin{defn}\label{defn:solution}
    Let $\bsigma\in L^2([0, T], L^2(\cA)^{\hat{I}}_{sa})^{pm}$.

    A \emph{solution} of \eqref{eq:noiseunitary} is an adapted process $U\in C([0, T], L^2(\cA))$, i.e., $U_t\in L^2(\cA_t)$, such that
    \Htag{SSE.defn}\begin{equation}\label{eq:thmnoisunitwellpose}\tag{SSE$_{\bsigma}$}
        U_t = \un_{\cA} - \int_0^ti\bigl(\dd M_s^{\bsigma} + \sigma^0_s\,\dd s\bigr) U_s - \frac{1}{2}\int_0^t\mathsf{G}^{\bsigma}_sU_s\,\dd s
    \end{equation}\Hreset
    holds in $L^1(\cA)$ for every $t\in [0, T]$. If the initial value $\un_{\cA}$ in \eqref{eq:thmnoisunitwellpose} is replaced by some $Y_0\in L^2(\cA_0)$, we speak of a solution of \eqref{eq:thmnoisunitwellpose} with initial value $Y_0$.

    Given $X_0\in L^2(\cA_0)_{sa}$, a \emph{solution} of \eqref{eq:noisevNeum} is an adapted process $X\in C([0, T], L^2(\cA))$ such that
    \Htag{SLvN.defn}\begin{equation}\label{eq:thmnoisvNeumanwellpose}\tag{SLvN$_{\bsigma}$}
        X_t = X_0-\int_0^t i [\dd M_s^{\bsigma} + \sigma^0_s\,\dd s, X_s]  +\int_0^t \mathsf{L}_{\bsigma_s}(X_s)\,\dd s
    \end{equation}\Hreset
    holds in $L^1(\cA)$ for every $t\in [0, T]$.

    A solution is \emph{bounded} if $\sup_{t\in [0, T]}\|U_t\|_\infty<\infty$ (respectively $\sup_{t\in[0, T]}\|X_t\|_\infty<\infty$).
\end{defn}

For bounded solutions, all terms are well defined. By Lemma~\ref{lem:boundedproduct}(2), the biprocesses $\sigma^k\otimes U+\un\otimes \sigma^kU$ belong to $L^2([0, T], L^2(\cA\overline{\otimes}\cA))^{pm}$, while the drift belongs to $L^1([0, T], L^1(\cA))$ by \eqref{eq:Jbounds}. The same holds for \eqref{eq:thmnoisvNeumanwellpose}. Without boundedness, the equations remain meaningful in two cases. For \eqref{eq:thmnoisunitwellpose}, take $I=\emptyset$. Then $\sigma^0 U\in L^1([0, T], L^1(\cA))$ by Lemma~\ref{lem:Bochcomposition}. For \eqref{eq:thmnoisvNeumanwellpose}, assume bounded noise coefficients, $\sigma^k\in L^\infty_2([0, T], \cA_{sa})^{pm}$ for $k\in I$. Then $[\sigma^0, X]\in L^1([0, T], L^1(\cA))$, the biprocesses $\sigma^k\otimes X+\un\otimes \sigma^kX-X\sigma^k\otimes\un-X\otimes \sigma^k\in L^2([0, T], L^2(\cA\overline{\otimes}\cA))$, and $\mathsf{L}_{\bsigma}(X)\in L^1([0, T], L^2(\cA))$. 
%In the noiseless case, with $\alpha:=\sigma^0$, \eqref{eq:thmnoisvNeumanwellpose} is the equation
%\[
%	X_t=X_0-\int_0^t i[\alpha_s, X_s]\,\dd s\qquad\text{in $L^1(\cA)$}.
%\]

\medskip
The following algebraic identities underlie uniqueness and stability. They express that the It\^o corrections exactly compensate for the quadratic variation of the noise.

For $\bsigma\in L^2(\cA)^{\hat{I}}_{sa}$ and $Y\in L^\infty(\cA)$, let
\begin{equation}\label{eq:quadvar}
    \Gamma_{\bsigma}(Y):=\sum_{k\in I}\big\|\sigma^k\otimes Y+\un\otimes \sigma^kY-Y\sigma^k\otimes\un-Y\otimes \sigma^k\big\|^2
\end{equation}
be the sum of the squared norms of the noise biprocesses in \eqref{eq:thmnoisvNeumanwellpose}. By the It\^o isometry, Proposition~\ref{prop:itoisometry}, $\Gamma_{\bsigma_t}(X_t)\,\dd t$ is the quadratic variation of the noise terms of \eqref{eq:thmnoisvNeumanwellpose}.

\begin{lem}\label{lem:energyidentity}\leavevmode
    \begin{enumerate}
        \item For every $\bsigma\in L^2(\cA)^{\hat{I}}_{sa}$ and $Y\in L^\infty(\cA)$,
        \begin{equation}\label{eq:energyidentity}
            -2\,\re\bigl\langle \bigl(i\sigma^0 +\tfrac12\mathsf{G}^{\bsigma}\bigr)Y, Y\bigr\rangle +\sum_{k\in I}\|\sigma^k\otimes Y+\un\otimes \sigma^k Y\|^2=0.
        \end{equation}
        \item For every $\bsigma\in L^2(\cA)^{\hat{I}}_{sa}$ and $Y\in L^\infty(\cA)_{sa}$,
        \begin{equation}\label{eq:dirichletform}
            2\,\tau\big(Y\mathsf{L}_{\bsigma}(Y)\big)+\Gamma_{\bsigma}(Y)=0.
        \end{equation}
        \item Let $\bsigma\in L^2([0, T], L^2(\cA)^{\hat{I}}_{sa})^{pm}$, and $Y$ be a bounded solution of \eqref{eq:thmnoisunitwellpose} with initial value $Y_0$. Then $\|Y_t\|_2\leq\|Y_0\|_2$ for all $t\in [0, T]$. In particular, $Y_0=0$ implies $Y\equiv 0$.
    \end{enumerate}
\end{lem}

\begin{proof}
    For (1), note that $Y^*\sigma^0 Y$ is self-adjoint and in $L^1(\cA)$, so
    \[
    	2\re\langle -i\sigma^0 Y, Y\rangle = 2\re\big(-i\tau(Y^*\sigma^0 Y)\big)=0.
    \]
    Since $\mathsf{G}^{\bsigma}$ is self-adjoint, $2\re\langle -\frac12\mathsf{G}^{\bsigma} Y, Y\rangle = -\tau(Y^*\mathsf{G}^{\bsigma} Y)$, and by \eqref{eq:noiseG}, this splits into one term for each $k\in I$. Therefore, it suffices to show that $\tau(Y^*\mathsf{J}_a(\un_{\cA})Y)=\|a\otimes Y+\un\otimes aY\|^2$ for each $a=\sigma^k$. On the one hand,
    \[\tau(Y^*\mathsf{J}_a(\un_{\cA})Y) = \tau(Y^*a^2Y)+2\tau(a)\tau(Y^*aY)+\tau(a^2)\tau(Y^*Y).\]
    On the other hand,
    \[
    	\|a\otimes Y+\un\otimes aY\|^2 = \tau(a^2)\tau(Y^*Y)+2\tau(a)\tau(Y^*aY) + \tau(Y^*a^2Y),
    \]
    since $\langle a\otimes Y, \un\otimes aY\rangle =\tau(a)\tau((aY)^*Y)$, and $\tau(a)$ and $\tau(Y^*aY)$ are real.

	\smallskip
    For (2), we treat each $k\in I$ separately, and write $a=\sigma^k$. Since $a$ and $Y$ are self-adjoint, all the traces below are real. By the definition of $\mathsf{J}_a$ and the trace property, we find
    \begin{align*}
        &2\tau\bigl(Y\mathsf{J}_a(Y)-\tfrac12Y\{\mathsf{J}_a(\un_{\cA}), Y\}\bigr) \\
        &\hspace{4em} = 4\tau(Y)\tau(a^2Y)+4\tau(aY)^2-2\tau(a^2Y^2)-4\tau(a)\tau(aY^2)-2\tau(a^2)\tau(Y^2).
    \end{align*}
    On the other hand, we simply expand the squared norm of $a\otimes Y+\un\otimes aY-Ya\otimes\un-Y\otimes a$ with $\langle a_1\otimes b_1, a_2\otimes b_2\rangle=\tau(a_2^*a_1)\tau(b_2^*b_1)$ and find that it is the negative of the right-hand side above.

	\smallskip
    For (3), we note that the drift $(i\sigma^0+\frac12\mathsf{G}^{\bsigma})Y$ lies in $L^1([0, T], L^1(\cA))$ by \eqref{eq:Jbounds}, and $Y$ is bounded. So Lemma~\ref{lem:traceint2term}(2) shows that $\|Y_t\|_2^2-\|Y_0\|_2^2$ is at most the time integral of the left-hand side of \eqref{eq:energyidentity} with $(\bsigma, Y)=(\bsigma_r, Y_r)$, which then vanishes by (1).
\end{proof}

\subsection{Well-posedness of the Schr\"odinger equation}\label{sec:wellposedunitary}

We show that \eqref{eq:thmnoisunitwellpose} has exactly one bounded solution for each family $\bsigma$, and that it is unitary (Theorems~\ref{thm:unitaryuniqueness} and~\ref{thm:wellposenoisyunitary}). We denote it by $U^{\bsigma}$. We split well-posedness into three results. Uniqueness and stability are a priori statements about bounded solutions, and both follow from the energy identity (Lemma~\ref{lem:energyidentity}). We prove them first, and then use them to construct solutions.

Throughout this subsection, we assume the standing assumptions of Section~\ref{sec:noisesetting}.

\begin{thm}[Uniqueness]\label{thm:unitaryuniqueness}
    Let $\bsigma\in L^2([0, T], L^2(\cA)^{\hat{I}}_{sa})^{pm}$. Then \eqref{eq:thmnoisunitwellpose} has at most one bounded solution $U\in C([0, T], L^2(\cA))$.
\end{thm}

\begin{proof}
    If $U$ and $\tilde U$ are bounded solutions, then $\tilde U-U$ is a bounded solution of \eqref{eq:thmnoisunitwellpose} with initial value $0$, since the equation is linear. By Lemma~\ref{lem:energyidentity}(3), we then conclude that $\tilde U=U$.
\end{proof}

\begin{thm}[Stability]\label{thm:unitarystability}
    Let $\bsigma, \tilde{\bsigma}\in L^2([0, T], L^2(\cA)^{\hat{I}}_{sa})^{pm}$, and suppose that bounded solutions $U^{\bsigma}$ and $U^{\tilde{\bsigma}}$ exist and are unitary for every $t\in[0,T]$. Then,
    \begin{equation}\label{eq:generalstability}
        \sup_{t\in [0, T]}\|U^{\bsigma}_t-U^{\tilde{\bsigma}}_t\|_{2}^2\leq C\biggl(\!\sqrt{T}\|\sigma^0-\tilde{\sigma}^0\|_{L^2L^2} + \sum_{k\in I}\big(\|\sigma^k\|_{L^2L^2}+\|\tilde{\sigma}^k\|_{L^2L^2}\big)\|\sigma^k-\tilde{\sigma}^k\|_{L^2L^2}\!\biggr),
    \end{equation}
    for some universal constant $C>0$.
\end{thm}

\begin{proof}
    Write $U:=U^{\bsigma}$ and $V:=U^{\tilde{\bsigma}}$. The difference $W:=U-V$ then satisfies $\|W_t\|_\infty\leq 2$ and
    \begin{align*}
        W_t =& -\sum_{k\in I}\int_0^ti\Big(\{\sigma^k_s, \dd B^k_s\}W_s+\{\sigma^k_s-\tilde{\sigma}^k_s, \dd B^k_s\}V_s\Big)-\int_0^t\Big(i\sigma^0_s+\frac12\mathsf{G}^{\bsigma}_s\Big)W_s\,\dd s+\int_0^tE_s\,\dd s,
    \end{align*}
    with $E:=-i(\sigma^0-\tilde{\sigma}^0)V-\frac12(\mathsf{G}^{\bsigma}-\mathsf{G}^{\tilde{\bsigma}})V$. We now write the biprocess of $B^k$ as $-i(a^k+F^k)$, with $a^k:=\sigma^k\otimes W+\un\otimes \sigma^kW$ and $F^k:=(\sigma^k-\tilde{\sigma}^k)\otimes V+\un\otimes (\sigma^k-\tilde{\sigma}^k)V$. These biprocesses lie in $L^2([0, T], L^2(\cA\overline{\otimes}\cA))^{pm}$ by Lemma~\ref{lem:boundedproduct}(2), the drift lies in $L^1([0, T], L^1(\cA))$ by \eqref{eq:Jbounds}, and $W$ is bounded. Hence, Lemma~\ref{lem:traceint2term}(2) applies. Furthermore, expanding $\|a^k+F^k\|^2$, the terms that are quadratic in $W$ cancel by Lemma~\ref{lem:energyidentity}(1), and we obtain
    \[
    	\|W_t\|_2^2\leq\int_0^t 2\re\langle E_r, W_r\rangle+\sum_{k\in I}\Big(2\re\langle a_r^k, F_r^k\rangle+\|F_r^k\|^2\Big)\,\dd r.
    \]
    Using $\|W\|_2\leq \|W\|_\infty\leq 2$, that $V$ is unitary, and \eqref{eq:Jbounds}, we deduce the estimates
    \begin{align*}
        2|\langle E, W\rangle| &\leq 2\|\sigma^0-\tilde{\sigma}^0\|_2\|W\|_2+\sum_k\|\mathsf{J}_{\sigma^k}(\un_{\cA})-\mathsf{J}_{\tilde{\sigma}^k}(\un_{\cA})\|_1\|W\|_\infty\\
        &\leq 4\|\sigma^0-\tilde{\sigma}^0\|_2+8\sum_k(\|\sigma^k\|_2+\|\tilde{\sigma}^k\|_2)\|\sigma^k-\tilde{\sigma}^k\|_2,\\
        \|a^k\|&\leq \|\sigma^k\|_2\|W\|_2+\|\sigma^k W\|_2\leq 4\|\sigma^k\|_2,\qquad \|F^k\|\leq 2\|\sigma^k-\tilde{\sigma}^k\|_2.
    \end{align*}
    Hence, the integrand is at most
    \begin{align*}
    	&4\|\sigma^0_r-\tilde{\sigma}^0_r\|_2+\sum_k\Big(24(\|\sigma^k_r\|_2+\|\tilde{\sigma}^k_r\|_2)\|\sigma^k_r-\tilde{\sigma}^k_r\|_2+4\|\sigma^k_r-\tilde{\sigma}^k_r\|_2^2\Big) \\
    	&\hspace{12em}\leq 4\|\sigma^0_r-\tilde{\sigma}^0_r\|_2+28\sum_k(\|\sigma^k_r\|_2+\|\tilde{\sigma}^k_r\|_2)\|\sigma^k_r-\tilde{\sigma}^k_r\|_2,
    \end{align*}
    where we used $\|\sigma^k-\tilde{\sigma}^k\|_2\leq\|\sigma^k\|_2+\|\tilde{\sigma}^k\|_2$. Integrating over $[0, T]$ and applying the Cauchy--Schwarz inequality in time then gives \eqref{eq:generalstability} as asserted.
\end{proof}

In the controlled setting, \eqref{eq:generalstability} takes the following form.

\begin{cor}\label{cor:controlledstability}
    In the controlled setting, let $\balpha, \bbeta\in L^2([0, T], L^2(\cA)^{I_R}_{sa})^{pm}$, and suppose that bounded solutions $U^{\balpha}$ and $U^{\bbeta}$ exist and are unitary for every $t\in[0,T]$. Then,
    \begin{equation}\label{eq:unitarystability}
        \sup_{t\in [0, T]}\|U^{\balpha}_t-U^{\bbeta}_t\|_{2}^2\leq C\Big((|I_R|T)^{1/2} + \kappa_{\max}^2\big(\|\balpha\|_{L^2L^2}+\|\bbeta\|_{L^2L^2}\big)\Big)\|\balpha-\bbeta\|_{L^2L^2},
    \end{equation}
    for some universal constant $C>0$, where $\kappa_{\max}:=\max_{\ell\in I_R}|\kappa_\ell|$.
\end{cor}

\begin{proof}
    Apply Theorem~\ref{thm:unitarystability} to the families $\bsigma+\kappa\balpha$ and $\bsigma+\kappa\bbeta$. The uncontrolled components agree, and the drifts differ by $\alpha^0-\beta^0$, with $\|\alpha^0-\beta^0\|_2\leq|I_R|^{1/2}\|\balpha-\bbeta\|_2$. The regulator coefficients are $\kappa_\ell\alpha^\ell$ and $\kappa_\ell\beta^\ell$, so by the Cauchy--Schwarz inequality in $\ell$, we obtain
    \[
        \sum_{\ell\in I_R}\kappa_\ell^2\big(\|\alpha^\ell\|_{L^2L^2}+\|\beta^\ell\|_{L^2L^2}\big)\|\alpha^\ell-\beta^\ell\|_{L^2L^2}\leq \kappa_{\max}^2\big(\|\balpha\|_{L^2L^2}+\|\bbeta\|_{L^2L^2}\big)\|\balpha-\bbeta\|_{L^2L^2}.
    \]
    Together, this yields the assertion.
\end{proof}

For existence, we begin with bounded coefficients, where a Picard--Lindel\"of argument applies.

\begin{lem}\label{lem:gennoisewellpose}
    Let $a^j, b^j\in L^\infty_2([0, T], \cA)^{pm}$ and $k_j\in I$ for $j=1, \dots, J$, let $D\in L^\infty_2([0, T], \cA)^{pm}$, and let $Y_0\in\cA_0$. Then there is a unique $Y\in L^\infty([0, T], L^2(\cA))^{pm}$ such that
    \begin{equation}\label{eq:linearSDE}
        Y_t=Y_0+\sum_{j=1}^J\int_0^ta^j_s\,\dd B^{k_j}_s\,b^j_sY_s+\int_0^tD_sY_s\,\dd s\qquad\text{for all $t\in [0, T]$}.
    \end{equation}
    Moreover, $Y$ is bounded and $Y\in C([0, T], L^2(\cA))$.
\end{lem}

\begin{proof}
    Set $K:=\sum_j\|a^j\|_{L^\infty L^\infty}\|b^j\|_{L^\infty L^\infty}+\|D\|_{L^\infty L^\infty}$, and let $\Phi(Y)$ denote the right-hand side of \eqref{eq:linearSDE}. For $Y$, $Y'$ on an interval $[t_0, t_0+h]$ with the same value at $t_0$, the It\^o isometry gives
    \[
    	\sup_{t\in [t_0, t_0+h]}\|\Phi(Y)_t-\Phi(Y')_t\|_2\leq K(\sqrt{h}+h)\sup_{t\in [t_0, t_0+h]}\|Y_t-Y'_t\|_2.
    \]
    If $Y$, $Y'$ are bounded, then the biprocess $(a^j\otimes b^j)(\un\otimes(Y-Y'))=a^j\otimes b^j(Y-Y')$ is a tensor product of processes in $L^\infty_2([0, T], \cA)^{pm}$, so Proposition~\ref{prop:BSbound} gives the same estimate with $\|\cdot\|_\infty$ in place of $\|\cdot\|_2$ and $2\sqrt2K$ in place of $K$. Now choose $h$ with $2\sqrt{2}K(\sqrt{h}+h)<1$. Then by the same proposition, $\Phi$ maps bounded processes in $L^\infty([0, h], L^2(\cA))^{pm}$ to bounded ones. On $[0, h]$ the map $\Phi$ is then a contraction and the Picard iterates starting from $Y_0$ converge both in $\sup_t\|\cdot\|_2$ and in $\sup_t\|\cdot\|_\infty$. Their limit is the unique fixed point of $\Phi$ in $L^\infty([0, h], L^2(\cA))^{pm}$, and it is bounded. Since $h$ does not depend on $Y_0$, we may repeat this on $[h, 2h], [2h, 3h], \ldots$. Finally, continuity in $L^2(\cA)$ follows directly from the It\^o isometry, Proposition~\ref{prop:itoisometry}.
\end{proof}

\begin{thm}[Existence]\label{thm:wellposenoisyunitary}
    Let $\bsigma\in L^2([0, T], L^2(\cA)^{\hat{I}}_{sa})^{pm}$. Then \eqref{eq:thmnoisunitwellpose} has a bounded solution $U^{\bsigma}$, which is unique by Theorem~\ref{thm:unitaryuniqueness}, and unitary for every $t\in [0, T]$. Consequently, the stability estimate \eqref{eq:generalstability} holds for all $\bsigma, \tilde{\bsigma}\in L^2([0, T], L^2(\cA)^{\hat{I}}_{sa})^{pm}$, and \eqref{eq:unitarystability} holds in the controlled setting. 
    
    In particular, if $\bsigma^{(n)}\to \bsigma$ in $L^2([0, T], L^2(\cA))$, then $U^{\bsigma^{(n)}}_t\to U^{\bsigma}_t$ in $L^2(\cA)$ uniformly in $t\in[0,T]$, and hence in the strong operator topology for every $t\in[0,T]$.
\end{thm}

\begin{proof}
    \textit{Step 1: Bounded families.} Let $\bsigma\in L^\infty_2([0, T], \cA^{\hat{I}}_{sa})^{pm}$. Then $\mathsf{G}^{\bsigma}$ is bounded as well, and \eqref{eq:thmnoisunitwellpose} is the equation \eqref{eq:linearSDE} with $Y_0=\un_{\cA}$ and $D=-i\sigma^0-\frac12\mathsf{G}^{\bsigma}$. The noise coefficients are $(a, b)=(-i\sigma^k, \un_{\cA})$ and $(-i\un_{\cA}, \sigma^k)$ for each $B^k$. By Lemma~\ref{lem:gennoisewellpose}, we then obtain a unique bounded solution $U$, which lies in $C([0, T], L^2(\cA))$.

    To see that $U_t$ is unitary, note that $\dd M^{\bsigma}$ is self-adjoint, so $\dd U^*_t=iU^*_t\,\dd M^{\bsigma}_t+U_t^*(i\sigma^0_t-\frac12\mathsf{G}^{\bsigma}_t)\dd t$. The drifts of $U$ and $U^*$ lie in $L^\infty_2([0, T], \cA)^{pm}$, and their noise coefficients are finite sums of tensor products of such processes, so the mixed It\^o formula (Lemma~\ref{lem:mixitoformula}) applies and gives
    \[
        \dd(U^*_tU_t) = \dd U^*_t\,U_t+U^*_t\,\dd U_t+\dd U^*_t\,\dd U_t
%        &=iU_t^*\dd M^{\bsigma}_tU_t+U_t^*\Big(i\sigma^0_t-\frac12\mathsf{G}^{\bsigma}_t\Big)U_t\,\dd t-iU_t^*\dd M^{\bsigma}_tU_t-U_t^*\Big(i\sigma^0_t+\frac12\mathsf{G}^{\bsigma}_t\Big)U_t\,\dd t+U_t^*\dd M^{\bsigma}_t\,\dd M^{\bsigma}_t\,U_t\\
        = -U_t^*\mathsf{G}^{\bsigma}_tU_t\,\dd t+U_t^*\mathsf{G}^{\bsigma}_tU_t\,\dd t =0,
    \]
    where we used $\dd M^{\bsigma}_t\,\dd M^{\bsigma}_t=\mathsf{G}^{\bsigma}_t\dd t$. Thus, $U_t^*U_t=\un_{\cA}$. Since $\cA$ is tracial, every isometry in $\cA$ is a unitary by Remark~\ref{rem:finite}, so $U_t$ is unitary.

	\smallskip
    \textit{Step 2: Truncation.} Let $\bsigma\in L^2([0, T], L^2(\cA)^{\hat{I}}_{sa})^{pm}$, and let $\varphi_n(x)=\max\{-n, \min\{x, n\}\}$. We consider the truncation of each component $\bsigma^{(n)}_t:=(\varphi_n(\sigma^k_t))_{k\in\hat{I}}$ for almost every $t\in[0,T]$. For $x\in L^2(\cA_t)_{sa}$, we have $\varphi_n(x)\in L^\infty(\cA_t)_{sa}$, with $\|\varphi_n(x)\|_\infty\leq n$ and $\|\varphi_n(x)\|_2\leq \|x\|_2$. Since $\varphi_n$ is $1$-Lipschitz, Proposition~\ref{prop:connesmod}(3) shows that $x\mapsto\varphi_n(x)$ is $1$-Lipschitz on $L^2(\cA)_{sa}$. So $\bsigma^{(n)}$ is $L^2$-measurable, and $\bsigma^{(n)}\in L^\infty_2([0, T], \cA^{\hat{I}}_{sa})^{pm}$. Moreover, by Proposition~\ref{prop:funccalcLp}, we have that
    \[
    	\|\varphi_n(x)-x\|_2^2=\int_\rrr|\varphi_n(\lambda)-\lambda|^2\,\mu_x(\dd\lambda)\to 0\qquad\text{by dominated convergence.}
    \]
    Since this is at most $\|x\|_2^2$, dominated convergence in time gives $\bsigma^{(n)}\to \bsigma$ in $L^2([0, T], L^2(\cA))$.

	\smallskip
    \textit{Step 3: General families.} Now let $U^{(n)}$ be the unitary solution from Step 1 for the truncated family $\bsigma^{(n)}$ from Step 2. By Theorem~\ref{thm:unitarystability}, we deduce that $(U^{(n)})_n$ is a Cauchy sequence in $C([0, T], L^2(\cA))$ with the supremum norm. Let $U$ be its limit. Each $U_t$ is an $L^2$-limit of unitaries, so $\|U_t\|_\infty\leq 1$ and $\|U_t\|_2=1$. Thus, $\un_{\cA}-U_t^*U_t\geq 0$ has trace zero, so $U_t^*U_t=\un_{\cA}$ and $U_t$ is a unitary. Moreover, $U_t\in \cA_t$, since $L^2(\cA_t)$ is closed in $L^2(\cA)$.

    We now pass to the limit in \eqref{eq:thmnoisunitwellpose} using Lemma~\ref{lem:boundedproduct}(3) with $h^{(n)}=U^{(n)}$ and $f^{(n)}$, $g^{(n)}$ among the components of $\bsigma^{(n)}$. This gives $\varphi_n(\sigma^k)U^{(n)}\to \sigma^k U$ in $L^2([0, T], L^2(\cA))$ for each $k\in\hat{I}$. Since $\|a\otimes b\|=\|a\|_2\|b\|_2$, the biprocesses $\varphi_n(\sigma^k)\otimes U^{(n)}+\un\otimes\varphi_n(\sigma^k)U^{(n)}$ converge in $L^2([0, T], L^2(\cA\overline{\otimes}\cA))$. Hence, the noise terms converge in $L^2(\cA)$ by the It\^o isometry. The drift converges in $L^1([0, T], L^1(\cA))$ as well. Since $\tau(\un_{\cA})=1$, \eqref{eq:noiseG} gives
    \[
        \Big(i\sigma^0+\tfrac12\mathsf{G}^{\bsigma}\Big)U=i\sigma^0U+\frac12\sum_{k\in I}\Big(\sigma^k(\sigma^kU)+2\tau(\sigma^k)\,\sigma^kU+\|\sigma^k\|_2^2\,U\Big).
    \]
    For the truncations, the first term converges as above. The next two are a product of, and a trace times, the processes $\varphi_n(\sigma^k)$ and $\varphi_n(\sigma^k)U^{(n)}$, which both converge in $L^2([0, T], L^2(\cA))$. Therefore, they converge by the Cauchy--Schwarz inequality, $\|xy\|_1\leq\|x\|_2\|y\|_2$ and $|\tau(x)|\leq\|x\|_2$. For the last term, we have that $\|\varphi_n(\sigma^k)\|_2^2\to\|\sigma^k\|_2^2$ in $L^1([0, T])$, while $\|U^{(n)}_t\|_1\leq 1$ and $U^{(n)}\to U$ in $L^2(\cA)$ uniformly in $t\in[0,T]$. Altogether, we conclude that $U^{\bsigma}:=U$ is a unitary solution of \eqref{eq:thmnoisunitwellpose}.

    The remaining claims follow from Theorems~\ref{thm:unitaryuniqueness} and~\ref{thm:unitarystability} and Corollary~\ref{cor:controlledstability}, since convergence in $L^2(\cA)$ of uniformly bounded operators implies convergence in the strong operator topology.
\end{proof}

We close this subsection with a stability result under convergence in law: limits of solutions with bounded and equicontinuous coefficients are again solutions.

\begin{lem}\label{lem:lawstability}
    Let $K>0$, and let $\omega:[0, \infty)\to[0, \infty)$ be non-decreasing with $\omega(r)\to0$ as $r\to0$. For $n\in\nnn$, let $\bsigma^{(n)}=(\sigma^{(n), k})_{k\in\hat{I}}$ be families of adapted maps $[0, T]\to\cA_{sa}$ such that
    \[
    	\|\sigma^{(n), k}_t\|_\infty\leq K\qquad\text{and}\qquad\|\sigma^{(n), k}_t-\sigma^{(n), k}_s\|_2\leq\omega(|t-s|)\qquad\text{for all $k\in\hat{I}$, $s, t\in[0, T]$,}
    \]
    and let $U^{(n)}:=U^{\bsigma^{(n)}}$. Then the following hold:
    \begin{enumerate}
        \item The $U^{(n)}$ are $\frac12$-H\"older in $L^2(\cA)$ with a constant $C_1>0$ depending only on $K$, $|I|$ and $T$.
        \item Let $(\cB, \imath, (\cB_t))$ be a filtered extension of $\cA$ (Definition~\ref{defn:filteredext}). Let $\bsigma$ and $U$ be adapted paths in $\cB$ such that, for all $a_1, \dots, a_l\in\cA$, times $t_1, \dots, t_m$ and $*$-polynomials $p$,
        \[
        	\lim_{n\to\infty}\tau_\cA\big(p(a_1, \dots, a_l, \bsigma^{(n)}_{t_1}, U^{(n)}_{t_1}, \dots, \bsigma^{(n)}_{t_m}, U^{(n)}_{t_m})\big)=\tau_\cB\big(p(\imath(a_1), \dots, \imath(a_l), \bsigma_{t_1}, U_{t_1}, \dots, \bsigma_{t_m}, U_{t_m})\big).
        \]
        Then $\bsigma$ satisfies the same bounds as the $\bsigma^{(n)}$, and $U=U^{\bsigma}$ in $\cB$.
    \end{enumerate}
\end{lem}

\begin{proof}
    \textit{(1)} By \eqref{eq:thmnoisunitwellpose}, we have that
    \[
    	U^{(n)}_t-U^{(n)}_s = - \,i\sum_{k\in I}\int_s^t\psi^{(n),k}_r\#\dd B^k_r-\int_s^t\Big(i\sigma^{(n), 0}_r+\tfrac12\mathsf{G}^{\bsigma^{(n)}}_r\Big)U^{(n)}_r\,\dd r\qquad\text{for $s\leq t$,}
    \]
    where $\psi^{(n),k}:=\sigma^{(n), k}\otimes U^{(n)}+\un\otimes\sigma^{(n), k}U^{(n)}$, $k\in I$. Since $\|\mathsf{G}^{\bsigma}\|_\infty\leq4\sum_k\|\sigma^k\|_\infty^2$, we have that $\|i\sigma^{(n), 0} +\tfrac12\mathsf{G}^{\bsigma^{(n)}}\|_\infty\leq K+2|I|K^2$. Hence, the drift part is bounded by $(K+2|I|K^2)T^{1/2}(t-s)^{1/2}$. For the noise, we have, by the It\^o isometry (cf.\ Proposition~\ref{prop:itoisometry}), that the norm of the noise part is bounded by $2K|I|^{1/2}(t-s)^{1/2}$, since $\|\psi^{(n),k}_r\|\le 2K$. Together, this yields $\|U^{(n)}_t-U^{(n)}_s\|_2\leq C_1|t-s|^{1/2}$ with the constant $C_1:=2K|I|^{1/2}+(K+2|I|K^2)T^{1/2}$.
	
	\smallskip
    \textit{(2)} By the assumed convergence of moments, we find that each $\sigma^k_t$ is self-adjoint and $\|\sigma^k_t\|_\infty\leq K$ by Remark~\ref{rem:normlsc}, and $\|\sigma^k_t-\sigma^k_s\|_2=\lim_{n\to\infty}\|\sigma^{(n), k}_t-\sigma^{(n), k}_s\|_2\leq\omega(|t-s|)$. Likewise, the moments show that $U$ is unitary, and by (1) it is $\frac12$-H\"older with constant $C_1$. For coefficients $\bsigma$ and a path $V$, let
    \[
    	F(t,\bsigma, V):=\un-i\sum_{k\in I}\int_0^t\big(\sigma^k_r\otimes V_r+\un\otimes\sigma^k_rV_r\big)\#\dd B^k_r-\int_0^t\Big(i\sigma^0_r+\tfrac12\mathsf{G}^{\bsigma}_r\Big)V_r\,\dd r
    \]
    be the right-hand side of \eqref{eq:thmnoisunitwellpose} with $V$ in place of $U$. For a partition $\pi=\{0=t_0<\dots<t_N=t\}$ of mesh size $h$, write $\Delta B^k_j:=B^k_{t_{j+1}}-B^k_{t_j}$ and $\Delta t_j:=t_{j+1}-t_j$, and let
    \[
    	F_\pi(t,\bsigma, V):=\un-\sum_{j=0}^{N-1}\biggl(i\sum_{k\in I}\big(\sigma^k_{t_j}\Delta B^k_jV_{t_j}+\Delta B^k_j\sigma^k_{t_j}V_{t_j}\big)+\Big(i\sigma^0_{t_j}+\tfrac12\mathsf{G}^{\bsigma}_{t_j}\Big)V_{t_j}\Delta t_j\biggr)
    \]
    be the sum obtained by evaluating each integrand at the left endpoints. In $\cB$, the $B^k$ are replaced by the $\imath(B^k)$. For $(\bsigma^{(n)}, U^{(n)})$ and for $(\bsigma, U)$, the integrands are of the form $a\otimes b$ or $ab$ with $(a, b)$ either $(\sigma^k, V)$, $(\un, \sigma^kV)$ or $(i\sigma^0+\frac12\mathsf{G}^{\bsigma}, V)$. So Lemma~\ref{lem:leftpoint}, applied to each term, gives
    \[
    	\|F(t,\bsigma^{(n)}, U^{(n)}) - F_\pi(t,\bsigma^{(n)}, U^{(n)})\|_2\leq C_2\big(\omega(h)+h^{1/2}\big)\qquad\text{for all $n\in\nnn$},
    \]
    and the same bound for $(\bsigma, U)$ in $\cB$, where $C_2$ depends only on $K$, $|I|$ and $T$.

    We now pass to the limit in $n\in\nnn$. By definition, $F_\pi(t,\bsigma, V)$ is a $*$-polynomial in the $\sigma^k_{t_j}$, $V_{t_j}$ and $B^k_{t_j}$, whose coefficients are the moments $\tau(\sigma^k_{t_j})$ and $\|\sigma^k_{t_j}\|_2^2$ appearing in $\mathsf{G}^{\bsigma}_{t_j}$. Therefore, we have that $\|U^{(n)}_t-F_\pi(t,\bsigma^{(n)}, U^{(n)})\|_2^2$ is a polynomial in joint moments, which converges to $\|U_t-F_\pi(t,\bsigma, U)\|_2^2$. Since $U^{(n)}_t=F(t,\bsigma^{(n)}, U^{(n)})$, we then obtain
    \[
    	\|U_t-F(t,\bsigma, U)\|_2\leq\|U_t-F_\pi(t,\bsigma, U)\|_2+\|F_\pi(t,\bsigma, U)-F(t,\bsigma, U)\|_2\leq 2C_2\big(\omega(h)+h^{1/2}\big).
    \]
    Hence, letting $h\to0$ shows that $U$ is a bounded solution of \eqref{eq:thmnoisunitwellpose} in $\cB$ for the family $\bsigma$, and by uniqueness (cf.\ Theorem~\ref{thm:unitaryuniqueness}) we conclude that $U=U^{\bsigma}$.
\end{proof}

\subsection{Well-posedness of the von Neumann equation}\label{sec:wellposedvN}

The solution of the von Neumann equation \eqref{eq:thmnoisvNeumanwellpose} is obtained from the propagator $U^{\bsigma}$ by the change of variables \eqref{eq:neumannchangeovari}, namely, for an initial value $X_0\in L^2(\cA_0)_{sa}$, we write
\[
    X^{\bsigma, X_0}_t:=U^{\bsigma}_tX_0(U^{\bsigma}_t)^*,\qquad t\in[0,T].
\]
We show that $X^{\bsigma, X_0}$ solves \eqref{eq:thmnoisvNeumanwellpose}, and that it is the only bounded solution if $X_0\in L^\infty(\cA_0)_{sa}$ (Theorems~\ref{thm:vNuniqueness} and~\ref{thm:wellposnoisvNmaneq}). As in Section~\ref{sec:wellposedunitary}, we first prove uniqueness and stability. Throughout this subsection, we assume the standing assumptions of Section~\ref{sec:noisesetting}.

\begin{thm}[Uniqueness]\label{thm:vNuniqueness}
    Let $\bsigma\in L^2([0, T], L^2(\cA)^{\hat{I}}_{sa})^{pm}$ and $X_0\in L^\infty(\cA_0)_{sa}$. Then \eqref{eq:thmnoisvNeumanwellpose} has at most one bounded solution.
\end{thm}

\begin{proof}
    Let $X$ and $\tilde{X}$ be bounded solutions. Then $Y:=\tilde{X}-X$ is a bounded solution of \eqref{eq:thmnoisvNeumanwellpose} with $Y_0=0$. The equation is linear and invariant under taking adjoints since $\sigma^k$ and $B^k$ are self-adjoint, so the real and imaginary parts of $Y$ are again bounded solutions with initial value $0$. In particular, we may assume that $Y$ is self-adjoint. The drift $-i[\sigma^0, Y]+\mathsf{L}_{\bsigma}(Y)$ lies in $L^1([0, T], L^1(\cA))$ and $Y$ is bounded, so Lemma~\ref{lem:traceint2term}(2) applies. The squared norms of the noise biprocesses sum to $\Gamma_{\bsigma_r}(Y_r)$ by \eqref{eq:quadvar}, and $\tau(Y[\sigma^0, Y])=\tau(Y\sigma^0 Y)-\tau(Y^2\sigma^0)=0$. Hence,
    \[
        \|Y_t\|_2^2\leq\int_0^t \Big(2\tau\big(Y_r\mathsf{L}_{\bsigma_r}(Y_r)\big)+\Gamma_{\bsigma_r}(Y_r)\Big)\dd r=0,
    \]
    where the integrand vanishes by Lemma~\ref{lem:energyidentity}(2). So $Y\equiv 0$.
\end{proof}

\begin{thm}[Stability]\label{thm:vNstability}
    Let $\bsigma, \tilde{\bsigma}\in L^2([0, T], L^2(\cA)^{\hat{I}}_{sa})^{pm}$, $X_0\in L^\infty(\cA_0)_{sa}$ with $\|X_0\|_\infty\leq R$, and $Y_0\in L^2(\cA_0)_{sa}$. Then, for all $t\in [0, T]$,
    \[
    	\|X^{\bsigma, X_0}_t-X^{\tilde{\bsigma}, Y_0}_t\|_2\leq 2R\|U^{\bsigma}_t-U^{\tilde{\bsigma}}_t\|_2+\|X_0-Y_0\|_2.
    \]
    
    In particular, with Theorem~\ref{thm:unitarystability}, the map 
    \[
    	L^2([0, T], L^2(\cA)^{\hat{I}}_{sa})^{pm}\times \bigl\{X_0\in L^2(\cA_0)_{sa}: \|X_0\|_\infty\leq R\bigr\}\ni (\bsigma, X_0)\mapsto X^{\bsigma, X_0}\in C([0, T], L^2(\cA))
    \]
    is continuous.
\end{thm}

\begin{proof}
    Write $U=U^{\bsigma}$ and $V=U^{\tilde{\bsigma}}$. Then the desired estimate follows from
    \[
    	X^{\bsigma, X_0}-X^{\tilde{\bsigma}, Y_0} = (U-V)X_0U^*+V X_0(U-V)^*+V(X_0-Y_0)V^*,
    \]
    since $U_t$ and $V_t$ are unitary and $\|X_0\|_\infty\leq R$.
\end{proof}

\begin{thm}[Existence]\label{thm:wellposnoisvNmaneq}
    Let $\bsigma\in L^2([0, T], L^2(\cA)^{\hat{I}}_{sa})^{pm}$, and
    \begin{enumerate}[label=(\roman*)]
    	\item either $X_0\in L^\infty(\cA_0)_{sa}$,
    	\item or $X_0\in L^2(\cA_0)_{sa}$ if $\sigma^k\in L^\infty_2([0, T], \cA_{sa})^{pm}$ for all $k\in I$.
    \end{enumerate}
    Then $X:=X^{\bsigma, X_0}$ is a solution of \eqref{eq:thmnoisvNeumanwellpose}, and $\|X_t\|_p=\|X_0\|_p$ for all $p\in [1, \infty]$ and $t\in [0, T]$. 
    
    If $X_0\in L^\infty(\cA_0)_{sa}$, then $X$ is the only bounded solution by Theorem~\ref{thm:vNuniqueness}.
\end{thm}

\begin{proof}
    We write $U=U^{\bsigma}$.
	
	\smallskip
    \textit{Step 1: Properties of $X$.} Since $U_t\in\cA_t$ is unitary and $X_0\in L^2(\cA_0)$, $X_t$ is adapted and $\|X_t\|_p=\|X_0\|_p$. For bounded $X_0\in L^\infty(\cA_0)$, $\|X_t-X_s\|_2\leq 2\|X_0\|_\infty\|U_t-U_s\|_2$, so $X\in C([0, T], L^2(\cA))$. For general $X_0\in L^2(\cA_0)$, we can take $Y_0\in L^\infty(\cA_0)$ with $\|X_0-Y_0\|_2\leq\epsilon$. Then, $\|X_t-U_tY_0U_t^*\|_2=\|X_0-Y_0\|_2\leq\epsilon$ for every $t\in[0,T]$, i.e., $X$ is a uniform limit of processes in $C([0, T], L^2(\cA))$, and hence lies in $C([0, T], L^2(\cA))$ as well.
	
	\smallskip
    \textit{Step 2: Bounded $\bsigma$ and $X_0$.} By Step 1 of the proof of Theorem~\ref{thm:wellposenoisyunitary}, the coefficients of $U$ and $U^*$ are bounded, so we may apply the mixed It\^o formula (cf.\ Lemma~\ref{lem:mixitoformula}) to $X=UX_0U^*$ with $\dd U$ as in \eqref{eq:thmnoisunitwellpose}. This gives
    \begin{align*}
        \dd X_t&=\dd U_t\,X_0U_t^*+U_tX_0\,\dd U_t^*+\dd U_t\,X_0\,\dd U_t^*\\
        &=-i[\dd M^{\bsigma}_t, X_t]-i[\sigma^0_t, X_t]\,\dd t-\frac12\{\mathsf{G}^{\bsigma}_t, X_t\}\,\dd t + \sum\nolimits_k\mathsf{J}_{\sigma^k_t}(X_t)\,\dd t,
    \end{align*}
    where we applied the It\^o rules. Together with $-\frac12\{\mathsf{G}^{\bsigma}_t, X_t\}=-\frac12\sum_k\{\mathsf{J}_{\sigma^k_t}(\un_{\cA}), X_t\}$, the drift is then equal to $-i[\sigma^0_t, X_t]+\mathsf{L}_{\bsigma_t}(X_t)$, thereby implying that $X$ solves \eqref{eq:thmnoisvNeumanwellpose}.

	\smallskip
    \textit{Step 3(i): General $\bsigma$ and bounded $X_0$.} Let $\bsigma^{(n)}$ be the truncations from Step 2 of the proof of Theorem~\ref{thm:wellposenoisyunitary}. By Step 2, $X^{(n)}:=X^{\bsigma^{(n)}, X_0}$ solves \eqref{eq:thmnoisvNeumanwellpose} for the family $\bsigma^{(n)}$. By Theorem~\ref{thm:vNstability}, $X^{(n)}\to X$ in $L^2(\cA)$ uniformly in $t\in[0,T]$, and $\|X^{(n)}_t\|_\infty\leq \|X_0\|_\infty$. 
    
    We pass to the limit as in Step 3 of the proof of Theorem~\ref{thm:wellposenoisyunitary}. Lemma~\ref{lem:boundedproduct}(3) with $h^{(n)}=X^{(n)}$ gives $\varphi_n(\sigma^k)X^{(n)}\to\sigma^kX$ and $X^{(n)}\varphi_n(\sigma^k)\to X\sigma^k$ in $L^2([0, T], L^2(\cA))$ for each $k\in\hat{I}$. Hence, the noise biprocesses converge to $\sigma^k\otimes X+\un\otimes \sigma^k X-X\sigma^k\otimes\un-X\otimes \sigma^k$ in $L^2([0, T], L^2(\cA\overline{\otimes}\cA))$, and $[\varphi_n(\sigma^0), X^{(n)}]\to[\sigma^0, X]$ in $L^2([0, T], L^2(\cA))$. For the Lindbladian, write $a:=\sigma^k$. Since $\tau(\un_{\cA})=1$, the $k$-th term of the Lindbladian \eqref{eq:lindbladian} is given by
    \[
        \tau(X)\,a\,a+2\tau(aX)\,a+\tau\big(a(Xa)\big)\un_{\cA}-\frac12\big(a(aX)+(Xa)a\big)-\tau(a)(aX+Xa)-\|a\|_2^2\,X.
    \]
    Apart from the term $\|a\|_2^2X$ and the scalar factor $\tau(X)$, each term takes the form $xy$, $\tau(x)y$, or $\tau(xy)\un_{\cA}$ with $x, y\in\{a, aX, Xa\}$. For the truncations, the corresponding $x$ and $y$ converge in $L^2([0, T], L^2(\cA))$, so these terms converge in $L^1([0, T], L^1(\cA))$. Moreover, $\tau(X^{(n)}_t)\to\tau(X_t)$ uniformly in $t\in[0,T]$ with $|\tau(X^{(n)}_t)|\leq\|X_0\|_\infty$, and $\|\varphi_n(\sigma^k)\|_2^2\to\|\sigma^k\|_2^2$ in $L^1([0, T])$ with $\|X^{(n)}_t\|_1\leq\|X_0\|_\infty$. Thus, the drift converges in $L^1([0, T], L^1(\cA))$, and $X$ solves \eqref{eq:thmnoisvNeumanwellpose}.

	\smallskip
    \textit{Step 3(ii): $X_0\in L^2(\cA_0)_{sa}$ and bounded noise coefficients.} Let $X^{(n)}_0:=\varphi_n(X_0)$ and $X^{(n)}:=UX^{(n)}_0U^*$, which solves \eqref{eq:thmnoisvNeumanwellpose} by Step 3(i), since $X^{(n)}_0$ is bounded. Then $\|X^{(n)}_t-X_t\|_2=\|X^{(n)}_0-X_0\|_2\to 0$ uniformly in $t\in[0,T]$. Moreover, for $x\in L^2(\cA)$ and almost every $s\in[0,T]$,
    \begin{gather*}
        \|\sigma^k_s\otimes x+\un\otimes \sigma^k_s x-x\sigma^k_s\otimes\un-x\otimes \sigma^k_s\|\leq 4\|\sigma^k_s\|_\infty\|x\|_2,\\
        \|[\sigma^0_s, x]\|_1\leq 2\|\sigma^0_s\|_2\|x\|_2,\qquad \|\mathsf{L}_{\bsigma_s}(x)\|_2\leq 8\sum\nolimits_{k\in I}\|\sigma^k_s\|_\infty^2\|x\|_2,
    \end{gather*}
    where the last bound follows from $\|\mathsf{J}_a(x)\|_2\leq 4\|a\|_\infty^2\|x\|_2$ and $\|\mathsf{J}_a(\un_{\cA})\|_\infty\leq 4\|a\|_\infty^2$. Since $\|\sigma^k_s\|_\infty$ is bounded for $k\in I$ and $\|\sigma^0_s\|_2$ is integrable in $s\in[0,T]$, the noise biprocesses of $X^{(n)}$ converge in $L^2([0, T], L^2(\cA\overline{\otimes}\cA))$, and its drift converges in $L^1([0, T], L^1(\cA))$. Hence, $X$ solves \eqref{eq:thmnoisvNeumanwellpose}.
\end{proof}

For bounded noise coefficients, the solution is also H\"older continuous in time. We write
\[
	\|\bsigma\|_{L^\infty L^\infty}^2 :=\operatorname*{ess\,sup}_{t\in[0,T]}\sum_{k\in I}\|\sigma^k_t\|_\infty^2.
\]

\begin{prop}\label{prop:Holderbdneumevonoise}
    Suppose, in addition to the assumptions of Theorem~\ref{thm:wellposnoisvNmaneq}, that $X_0\in L^\infty(\cA_0)_{sa}$ and that $\sigma^k\in L^\infty_2([0, T], \cA_{sa})^{pm}$ for all $k\in I$. Then, for all $s, t\in [0, T]$,
    \[
        \|X_t-X_s\|_2\leq C\|X_0\|_\infty \Big(\|\bsigma\|_{L^\infty L^\infty} + T^{1/2}\|\bsigma\|_{L^\infty L^\infty}^2 + \|\sigma^0\|_{L^2L^2}\Big)|t-s|^{1/2},
    \]
    for some universal constant $C>0$.
\end{prop}

\begin{proof}
    Let $s\leq t$. Since $X$ is bounded, the drift in \eqref{eq:thmnoisvNeumanwellpose} lies in $L^1([0, T], L^2(\cA))$ by Lemma~\ref{lem:boundedproduct}(2). Therefore,
    \[
        X_t-X_s=-\int_s^ti[\dd M^{\bsigma}_r, X_r]  -\int_s^ti[\sigma^0_r, X_r]\,\dd r+ \int_s^t\mathsf{L}_{\bsigma_r}(X_r)\,\dd r\qquad\text{in $L^2(\cA)$}.
    \]
    We estimate the three terms, using $\|X_r\|_2\leq\|X_r\|_\infty=\|X_0\|_\infty$. By the It\^o isometry, Proposition~\ref{prop:itoisometry}, the first term has norm at most $4\|\bsigma\|_{L^\infty L^\infty}\|X_0\|_\infty|t-s|^{1/2}$. By the H\"older and Cauchy--Schwarz inequalities, the second has norm at most $2\|X_0\|_\infty\|\sigma^0\|_{L^2L^2}|t-s|^{1/2}$, and by the bound in \textit{Step 3(ii)} of the proof of Theorem~\ref{thm:wellposnoisvNmaneq}, the third has norm at most $8T^{1/2}\|\bsigma\|_{L^\infty L^\infty}^2\|X_0\|_\infty|t-s|^{1/2}$. Altogether, we obtain the asserted estimate.
\end{proof}

\subsection{The noiseless case}\label{sec:noiselesscase}

We now take $I=\emptyset$, so the family $\bsigma=(\sigma^0)$ consists only of the drift, which we write as $\alpha:=\sigma^0$ and regard as a control. We consider an arbitrary tracial von Neumann algebra $\cA$ with the constant filtration $\cA_t=\cA$, as in Remark~\ref{rem:noiselessalgebra}. Then \eqref{eq:thmnoisunitwellpose} and \eqref{eq:thmnoisvNeumanwellpose} are the integral forms of \eqref{eq:neumanunitary} and \eqref{eq:neumannctrl}, respectively, and we write $U^{\alpha}:=U^{\bsigma}$ and $X^{\alpha, X_0}:=X^{\bsigma, X_0}$, or simply $X^\alpha$ when $X_0$ is fixed. Sections~\ref{sec:wellposedunitary} and~\ref{sec:wellposedvN} give existence, uniqueness among bounded solutions, and stability. 

Without noise, more is true: the solutions are absolutely continuous in $L^2(\cA)$, the stability estimate is Lipschitz instead of H\"older continuous, and uniqueness holds among all solutions in $C([0, T], L^2(\cA))$. This last point, which relies on the following product rule, will be needed in Section~\ref{sec:Geodproblem}, where the equation has an unbounded solution.

\begin{lem}[Product rule]\label{lem:traceprodrule}
    Let $Z, Y\in C([0, T], L^2(\cA))$ with $\sup_t\|Y_t\|_\infty<\infty$, and suppose that
    \[
        Z_t=Z_0+\int_0^tf_r\,\dd r,\qquad Y_t=Y_0+\int_0^tg_r\,\dd r\qquad\text{for all $t\in [0, T]$},
    \]
    with $f\in L^1([0, T], L^1(\cA))$ and $g\in L^1([0, T], L^2(\cA))$. Then,
    \[
        \tau(Y_tZ_t)=\tau(Y_0Z_0)+\int_0^t\big(\tau(g_rZ_r)+\tau(Y_rf_r)\big)\,\dd r\qquad\text{for all $t\in [0, T]$.}
    \]
\end{lem}

\begin{proof}
    Fix $t\in[0,T]$ and a partition $0=t_0<t_1<\cdots<t_J=t$ with mesh $h:=\max_j(t_{j+1}-t_j)$. Since $x\mapsto\tau(xZ_{t_{j+1}})$ is continuous on $L^2(\cA)$ and $x\mapsto\tau(Y_{t_j}x)$ is continuous on $L^1(\cA)$, they commute with the Bochner integrals, and
    \begin{align*}
        \tau(Y_{t_{j+1}}Z_{t_{j+1}})-\tau(Y_{t_j}Z_{t_j})&=\tau\big((Y_{t_{j+1}}-Y_{t_j})Z_{t_{j+1}}\big)+\tau\big(Y_{t_j}(Z_{t_{j+1}}-Z_{t_j})\big)\\
        &=\int_{t_j}^{t_{j+1}}\big(\tau(g_rZ_{t_{j+1}})+\tau(Y_{t_j}f_r)\big)\,\dd r.
    \end{align*}
    Summing over $j$ gives $\tau(Y_tZ_t)-\tau(Y_0Z_0)=\int_0^t\big(\tau(g_rZ_{r^+})+\tau(Y_{r^-}f_r)\big)\,\dd r$, where $r^-$ and $r^+$ are the left and right endpoints of the partition interval containing $r$. Now let $h\to 0$. Then $|\tau(g_r(Z_{r^+}-Z_r))|\leq \|g_r\|_2\sup_{|s-s'|\leq h}\|Z_s-Z_{s'}\|_2\to 0$ by uniform continuity of $Z$. Moreover, $\tau((Y_{r^-}-Y_r)f_r)\to 0$ for every $r\in[0,T]$ by Lemma~\ref{lem:boundedproduct}(1), and this term is dominated by $2\sup_s\|Y_s\|_\infty\|f_r\|_1$. We then conclude the proof by dominated convergence.
\end{proof}

\begin{cor}\label{cor:noiselessunitary}
    Let $\cA$ be a tracial von Neumann algebra and $\alpha\in L^2([0, T], L^2(\cA)_{sa})$.
    \begin{enumerate}
        \item $U:=U^{\alpha}$ is the unique solution of \eqref{eq:thmnoisunitwellpose} in $C([0, T], L^2(\cA))$, i.e., 
        \[
        	U_t=\un_{\cA}-\int_0^ti\alpha_sU_s\,\dd s\qquad\text{in $L^1(\cA)$ for all $t\in [0, T]$.}
        \]
        Moreover, $U_t$ is unitary for all $t\in[0,T]$.
        \item $U$ is $\|\cdot\|_2$-$AC_2$ with $U'=-i\alpha U\in L^2([0, T], L^2(\cA))$, and the metric derivative of $U$ is $\|\alpha_t\|_2$ for almost every $t\in[0,T]$.
        \item For $\alpha, \beta\in L^2([0, T], L^2(\cA)_{sa})$ and $t\in [0, T]$, \[\|U^{\alpha}_t-U^{\beta}_t\|_2\leq\int_0^t\|\alpha_s-\beta_s\|_2\,\dd s.\]
        \item If $\alpha\in L^\infty_2([0, T], \cA_{sa})$, then $U$ is $\|\alpha\|_{L^\infty L^\infty}$-Lipschitz in $L^\infty(\cA)$.
    \end{enumerate}
\end{cor}

\begin{proof}
    That $U^{\alpha}$ is a unitary solution is Theorem~\ref{thm:wellposenoisyunitary} with $I=\emptyset$ (Remark~\ref{rem:noiselessalgebra}).

    For (2), $\alpha U\in L^2([0, T], L^2(\cA))$ with $\|\alpha_tU_t\|_2=\|\alpha_t\|_2$ by Lemma~\ref{lem:boundedproduct}(2). So the integral in (1) is also a Bochner integral in $L^2(\cA)$, and (2) follows from Proposition~\ref{prop:fundthmBoch} with $p=q=2$. The metric derivative at a point of differentiability is $\|U'_t\|_2=\|\alpha_t\|_2$.

    The uniqueness claim in (1) and the estimate (3) both follow from one identity. Let $V\in C([0, T], L^2(\cA))$ solve \eqref{eq:thmnoisunitwellpose}, and let $\beta\in L^2([0, T], L^2(\cA)_{sa})$. Fix $\eta\in\cA$. By (2) applied to $\beta$, $Y_t:=\eta (U^{\beta}_t)^*$ is bounded, continuous in $L^2(\cA)$, and satisfies
    \[
    	Y_t=\eta+\int_0^ti\eta (U^{\beta}_r)^*\beta_r\,\dd r,
    \]
    	with integrand in $L^2([0, T], L^2(\cA))$. Using our product rule, Lemma~\ref{lem:traceprodrule}, with $Z=V$ and $f=-i\alpha V\in L^1([0, T], L^1(\cA))$, we deduce
    \[
    	\tau\big(\eta((U^{\beta}_t)^*V_t-\un_{\cA})\big)=-\int_0^t\tau\big(\eta (U^{\beta}_r)^*i(\alpha_r-\beta_r)V_r\big)\,\dd r.
    \]
    As $\eta\in\cA$ is arbitrary,
    \begin{equation}\label{eq:noiselessconjugation}
        (U^{\beta}_t)^*V_t=\un_{\cA}-\int_0^ti(U^{\beta}_r)^*(\alpha_r-\beta_r)V_r\,\dd r\qquad\text{in $L^1(\cA)$.}
    \end{equation}
    Taking $\beta=\alpha$ gives $(U^{\alpha}_t)^*V_t=\un_{\cA}$, so $V=U^{\alpha}$, which gives uniqueness. On the other hand, taking $V=U^{\alpha}$, the integrand in \eqref{eq:noiselessconjugation} lies in $L^2([0, T], L^2(\cA))$ with norm $\|\alpha_r-\beta_r\|_2$ by Lemma~\ref{lem:boundedproduct}(2). Since $U^{\beta}_t$ is unitary, we then conclude that
    \[
    	\|U^{\alpha}_t-U^{\beta}_t\|_2=\|(U^{\beta}_t)^*U^{\alpha}_t-\un_{\cA}\|_2\leq\int_0^t\|\alpha_r-\beta_r\|_2\,\dd r.
    \]

    For (4), let $K:=\|\alpha\|_{L^\infty L^\infty}$ and $s\leq t$. By \eqref{eq:thmnoisunitwellpose}, $U_t-U_s=-\int_s^ti\alpha_rU_r\,\dd r$, and $\|\alpha_rU_r\|_\infty\leq K$ for almost every $r$ since $U_r$ is unitary. As the ball $\{x\in\cA:\|x\|_\infty\leq K\}$ is convex and closed in $L^2(\cA)$, the Hahn--Banach theorem gives $\|U_t-U_s\|_\infty\leq K(t-s)$.
\end{proof}

\begin{cor}\label{cor:noiselessvN}
    Let $\cA$ be a tracial von Neumann algebra, $\alpha\in L^2([0, T], L^2(\cA)_{sa})$, $X_0\in L^2(\cA)_{sa}$, and write $U:=U^{\alpha}$.
    \begin{enumerate}
        \item $X:=X^{\alpha, X_0}=UX_0U^*$ is the unique solution of \eqref{eq:thmnoisvNeumanwellpose} in $C([0, T], L^2(\cA))$, i.e., 
        \[
        	X_t=X_0-\int_0^ti[\alpha_s, X_s]\,\dd s\qquad\text{in $L^1(\cA)$ for all $t\in [0, T]$.}
        \]
        In particular, $\|X_t\|_p=\|X_0\|_p$ for all $p\in [1, \infty]$.
        \item If $X_0\in L^\infty(\cA)$, then $X$ is $\|\cdot\|_2$-$AC_2$ with $\|X_t-X_s\|_2\leq 2\|X_0\|_\infty\int_s^t\|\alpha_r\|_2\,\dd r$.
        \item For $\beta\in L^2([0, T], L^2(\cA)_{sa})$, $Y_0\in L^2(\cA)_{sa}$ and $\|X_0\|_\infty\leq R$, \[\|X^{\alpha, X_0}_t-X^{\beta, Y_0}_t\|_2\leq 2R\int_0^t\|\alpha_s-\beta_s\|_2\,\dd s+\|X_0-Y_0\|_2.\]
    \end{enumerate}
\end{cor}

\begin{proof}
    By Theorem~\ref{thm:wellposnoisvNmaneq} with $I=\emptyset$, $X$ is a solution. 
    
    (2) follows from $\|X_t-X_s\|_2\leq 2\|X_0\|_\infty\|U_t-U_s\|_2$ and Corollary~\ref{cor:noiselessunitary}(2). 
    
    (3) follows from Theorem~\ref{thm:vNstability} and Corollary~\ref{cor:noiselessunitary}(3).

    It remains to prove uniqueness. Let $\tilde{X}\in C([0, T], L^2(\cA))$ be a solution. Consider an arbitrary $\eta\in\cA_{sa}$ and set $Y_t:=U_t\eta U_t^*$. By Theorem~\ref{thm:wellposnoisvNmaneq} with initial value $\eta$, we find that $Y$ is bounded, continuous in $L^2(\cA)$, and $Y_t=\eta-\int_0^ti[\alpha_r, Y_r]\,\dd r$, where $[\alpha, Y]\in L^2([0, T], L^2(\cA))$ by Lemma~\ref{lem:boundedproduct}(2). Also, $[\alpha, \tilde{X}]\in L^1([0, T], L^1(\cA))$. Hence, our product rule, Lemma~\ref{lem:traceprodrule}, gives
    \[
    	\tau(Y_t\tilde{X}_t)-\tau(\eta X_0)=-i\int_0^t\tau\big(\alpha_rY_r\tilde{X}_r-Y_r\alpha_r\tilde{X}_r+Y_r\alpha_r\tilde{X}_r-Y_r\tilde{X}_r\alpha_r\big)\,\dd r=0,
    \]
    since $\tau(ab)=\tau(ba)$ for $a=\alpha_r\in L^2(\cA)$ and $b=Y_r\tilde{X}_r\in L^2(\cA)$. Consequently,
    \[
    	\tau(\eta U_t^*\tilde{X}_tU_t)=\tau(Y_t\tilde{X}_t)=\tau(\eta X_0)\qquad\text{for every $\eta\in\cA_{sa}$},
    \]
    and thus also for every $\eta\in\cA$. This then implies that $U_t^*\tilde{X}_tU_t=X_0$, i.e., $\tilde{X}=X$.
\end{proof}

\begin{rem}\label{rem:criticalLp}
    The integrability of $\alpha$ and $X_0$ is critical. For the equations to hold in $L^1(\cA)$, the drift $[\alpha_t, X_t]$ must lie in $L^1(\cA)$, and the uniqueness arguments above evaluate the trace of a time integral as the time integral of the trace (cf.\ Lemma~\ref{lem:traceprodrule}). With $\alpha_t\in L^2(\cA)$, H\"older's inequality requires at least $X_t\in L^2(\cA)$. Similarly, the It\^o correction $\mathsf{G}^{\bsigma}$ contains products of two noise coefficients, so it lies in $L^1(\cA)$ precisely because $\bsigma_t\in L^2(\cA)^I$. If $\alpha$ were in a higher $L^p$ space, similar arguments would allow $X_0$ to be in a larger space. For our purposes, $L^2(\cA)$ is the natural space for $\alpha$, given the cost functionals we consider.
\end{rem}

\subsection{From unitary curves to controls}\label{sec:unitarytoctrl}

By Corollary~\ref{cor:noiselessunitary}(2), the solution of the noiseless Schr\"odinger equation is an $AC_2$ curve of unitaries whose metric derivative is $\|\alpha_t\|_2$. Conversely, every $AC_2$ curve of unitaries starting at $\un_{\cA}$ is driven by a unique control as shown next.

\begin{prop} \label{prop:unitaryACtoctrl}
    Let $\cA$ be a tracial von Neumann algebra, and $U:[0, T]\to L^\infty(\cA)$ be $\|\cdot\|_2$-$AC_2$ with $U_0=\un_{\cA}$ and $U_t^*U_t =\un_{\cA}$ for all $t\in [0, T]$. Then,
    \begin{enumerate}
    	\item there exists a unique $\alpha\in L^2([0, T], L^2(\cA)_{sa})$ such that $U_t = \un_{\cA}-\int_0^t i\alpha_sU_s\,\dd s$ for all $t\in [0, T]$, i.e., $U=U^\alpha$ is the solution in Corollary~\ref{cor:noiselessunitary},
    	\item $\|\alpha_t\|_2$ is the metric derivative of $U$ for almost every $t\in[0,T]$,
    	\item if $\cA$ has a filtration $\{\cA_t\}_{t\in [0, T]}$ and $U$ is progressively measurable (cf.\ Section~\ref{sec:noisepreliminaries}), then $\alpha$ is also progressively measurable.
    \end{enumerate}
\end{prop}

\begin{proof}
    Since $\cA$ is tracial, every isometry in $\cA$ is a unitary by Remark~\ref{rem:finite}, so $U_t$ is unitary.

    (1) By Proposition~\ref{prop:fundthmBoch}, $U'\in L^2([0, T], L^2(\cA))$ exists and $U_t=\un_{\cA}+\int_0^tU'_s\,\dd s$. Define
    \[\alpha_t:=iU'_tU_t^*.\]
    By Lemma~\ref{lem:boundedproduct}(2), $\alpha\in L^2([0, T], L^2(\cA))$, and by construction $-i\alpha U=U'$, so $U_t=\un_{\cA}-\int_0^ti\alpha_sU_s\,\dd s$. At every point where $U$ is differentiable in $L^2(\cA)$, differentiating $UU^*=\un_{\cA}$ gives $U'U^*+U(U')^*=0$, since $U$ is bounded. Hence, $\alpha^*=-iU(U')^*=iU'U^*=\alpha$ almost everywhere. 
    
    For uniqueness, if $\alpha, \beta$ are two such controls, then $\int_0^ti(\alpha_r-\beta_r)U_r\,\dd r=0$ for all $t\in[0,T]$. So $(\alpha-\beta)U=0$ almost everywhere, and multiplying by $U^*$ on the right gives $\alpha=\beta$ almost everywhere. By Corollary~\ref{cor:noiselessunitary}(1), we deduce $U=U^{\alpha}$.

    (2) This follows from (1) and Corollary~\ref{cor:noiselessunitary}(2).

    (3) Suppose $U$ is progressively measurable with respect to $(\cA_t)$. Then for almost every $r\leq t$, $U'_r$ is the $L^2$-limit of the left difference quotients $\frac{U_s-U_r}{s-r}$ for $s\uparrow r$, which lie in $L^2(\cA_t)$. Hence, $U'$ is progressively measurable, and so is $\alpha=iU'U^*$.
\end{proof}

\section{The fixed-endpoint problem and geodesics}\label{sec:Geodproblem}

In this section, we solve a classical problem in the calculus of variations on unitaries, and deduce the following result from the introduction.

\Unitgeo*

At the end of the section, we use our results to solve the problem \eqref{eq:introfixedpoint} for short times (Proposition~\ref{prop:contractmin}).

Throughout, we are in the noiseless setting of Section~\ref{sec:noiselesscase} with a single state ($d=1$), with the notation $U^{\alpha}$ and $X^{\alpha, X_0}$ from there, and write $X^\alpha:=X^{\alpha, X_0}$ when $X_0$ is fixed. We consider a more general problem that reads: Given $T>0$, $\gamma\in L^2(\cA)_{sa}$, and a unitary $V\in \mathscr{U}(\cA)$, we want to solve the minimization problem
\begin{equation}\label{eq:valfunfixedentpoint}
        \Val_\cA(T, V):=\inf\left\{ \frac12\int_0^T\|\alpha_t-\gamma\|^2_2\,\dd t : \alpha\in L^2([0, T], L^2(\cA)_{sa}),\ U^{\alpha}_T = V\right\},
\end{equation}
where $U^{\alpha}$ satisfies the Schr\"odinger equation
\[
	U_t=\un_{\cA}-\int_0^ti\alpha_sU_s\,\dd s\qquad\text{in $L^1(\cA)$ for all $t\in [0, T]$.}
\]

More precisely, this section proves the following theorem.

\begin{thm}\label{thm:unitarygeo}
    Let $\cA\in \www$, $T>0$, $\gamma\in L^2(\cA)_{sa}$, and $V\in \mathscr{U}(\cA)$. Let $A\in\cA_{sa}$ with $\|A\|_\infty\leq\pi$ satisfying $e^{-iA}=e^{i\gamma T}V$. Then
    \begin{equation}\label{eq:mindriftfixedend}
        \alpha_t = \gamma+e^{-i\gamma t}\frac{A}{T}e^{i\gamma t}
    \end{equation}
    attains the infimum in \eqref{eq:valfunfixedentpoint}, with $U^{\alpha}_t=e^{-i\gamma t}e^{-iAt/T}$ and $\Val_\cA(T, V)=\|A\|_2^2/(2T)$.
\end{thm}

\begin{rem}\label{rem:endpointcost}
    With the terminal cost $\Fin_{\cA}(X, U):=0$ if $U=V$ and $\Fin_{\cA}(X, U):=+\infty$ otherwise, $\Val_\cA(T, V)$ is the infimum of $\frac12\int_0^T\|\alpha_t-\gamma\|_2^2\,\dd t+\Fin_{\cA}(X^{\alpha, X_0}_T, U^{\alpha}_T)$, for any $X_0$. This has the form of the problem in Theorem~\ref{thm:genrelax}, but $\Fin_{\cA}$ is not continuous under convergence in law, so that theorem does not apply.
\end{rem}

\textit{Strategy of the proof.} Unfortunately, a naive application of the direct method fails, as minimizing sequences of controls need not have a strongly convergent subsequence, and weak limits need not satisfy the endpoint constraint (Example~\ref{ex:minimizersnotcompact}). For this reason, we proceed in four steps:
\begin{enumerate}
    \item \emph{Rotating frame.} In the frame $R_t:=e^{i\gamma t}U^{\alpha}_t$, the path $R$ is driven by $\rho_t:=e^{i\gamma t}(\alpha_t-\gamma)e^{-i\gamma t}$, and the cost becomes the `kinetic energy' $\frac12\int_0^T\|\rho_t\|_2^2\,\dd t$ of $R$ (Lemma~\ref{lem:rotframe}). In this picture, we look for a path of unitaries from $\un_{\cA}$ to $e^{i\gamma T}V$ with minimal energy.
    \item \emph{Coercivity in law.} The controls of a minimizing sequence have no useful limit, but the paths $R^{(n)}$ are bounded and have bounded energy. They converge in law in a larger algebra $\cB$, and the energy can only decrease in the limit (Lemma~\ref{lem:pathlimit}). This gives a minimizer in $\cB$, and the value in $\cB$ equals the value in $\cA$ (Proposition~\ref{prop:geodrelax}).
    \item \emph{Euler--Lagrange equation.} In $\cB$, we show that the minimizer is constant in the rotating frame, i.e., $\rho_t\equiv\rho_0$ for some $\rho_0\in L^2(\cB)_{sa}$ (Lemma~\ref{lem:EulerLag}).
    \item \emph{Returning to $\cA$.} While $\rho_0$ need not lie in $\imath(\cA)$, $e^{-iT\rho_0}=\imath(e^{i\gamma T}V)$ does. Replacing $T\rho_0$ by $-\arg(e^{i\gamma T}V)$ (cf.\ Notation~\ref{notn:branch}) gives a control in $\cA$ with the same cost (Lemma~\ref{lem:periodunitary}).
\end{enumerate}
The same strategy, with the noise removed by a change of variables, proves Theorem~\ref{thm:genrelax} in Section~\ref{sec:genresult}.

\begin{notn}\label{notn:branch}
    Throughout, $\arg$ denotes the principal branch of the argument. On $\rrr_{<0}$, we extend it by continuity from the upper half-plane, so that $\arg$ takes values in $(-\pi, \pi]$.
\end{notn}

\subsection{Preliminaries}\label{sec:geodprelim}

We now prove the four lemmas used above, in the order of the steps. We also use the second and third in Section~\ref{sec:genresult}. The first lemma is the change to the rotating frame of Step~1.

\begin{lem}\label{lem:rotframe}
    Let $\cA$ be a tracial von Neumann algebra and $\gamma\in L^2(\cA)_{sa}$. Let
    \[
    	\alpha_t:=\gamma+e^{-i\gamma t}\rho_te^{i\gamma t},\qquad \text{for some $\rho\in L^2([0, T], L^2(\cA)_{sa})$}.
    \]
    Then, $\alpha\in L^2([0, T], L^2(\cA)_{sa})$, $\|\alpha_t-\gamma\|_2=\|\rho_t\|_2$, and $U^{\alpha}_t=e^{-i\gamma t}U^{\rho}_t$ for all $t\in [0, T]$. 
    
    Moreover, every $\alpha\in L^2([0, T], L^2(\cA)_{sa})$ is of this form, with $\rho_t:=e^{i\gamma t}(\alpha_t-\gamma)e^{-i\gamma t}$. In particular, if $\rho_t\equiv\rho_0$ is constant, then $U^{\alpha}_t=e^{-i\gamma t}e^{-i\rho_0t}$.
\end{lem}

\begin{proof}
    The map $t\mapsto e^{i\gamma t}$ is continuous in $L^2(\cA)$ and unitary-valued, so $\alpha\in L^2([0, T], L^2(\cA)_{sa})$ by Lemma~\ref{lem:boundedproduct}(2), and the two formulas for $\alpha$ and $\rho$ are inverse to each other. For a constant control $\rho_0\in L^2(\cA)_{sa}$, $t\mapsto e^{-i\rho_0t}$ is a unitary solution of \eqref{eq:thmnoisunitwellpose}, so $U^{\rho_0}_t=e^{-i\rho_0t}$. In particular $U^{\gamma}_t=e^{-i\gamma t}$, and \eqref{eq:noiselessconjugation} with $\beta\equiv\gamma$, applied to $U^{\alpha}$ in place of $V$, reads
    \[e^{i\gamma t}U^{\alpha}_t=\un_{\cA}-\int_0^ti\rho_r\,e^{i\gamma r}U^{\alpha}_r\,\dd r.\]
    So $t\mapsto e^{i\gamma t}U^{\alpha}_t$ is a solution of \eqref{eq:thmnoisunitwellpose} with drift $\rho$, and it equals $U^{\rho}$ by Corollary~\ref{cor:noiselessunitary}(1).
\end{proof}

The second lemma is the compactness statement of Step~2. It specializes Lemma~\ref{lem:curvelimit} to unitary paths with bounded energy, and shows that the energy can only decrease in the limit.

\begin{lem}\label{lem:pathlimit}
    Let $\cA\in\www$ and $\rho^{(n)}\in L^2([0, T], L^2(\cA)_{sa})$ with $M:=\sup_n\int_0^T\|\rho^{(n)}_t\|_2^2\,\dd t<\infty$, and let $R^{(n)}:=U^{\rho^{(n)}}$. Then, after passing to a subsequence, there are $\cB\in\www$, a trace-preserving inclusion $\imath:\cA\hookrightarrow\cB$, and a path of unitaries $(R_t)_{t\in [0, T]}$ in $\cB$ such that:
    \begin{enumerate}
        \item $\cB=W^*\big(\imath(\cA)\cup\{R_t: t\in [0, T]\}\big)$,
        \item for all $a_1, \dots, a_l\in\cA$, $t_1, \dots, t_m\in [0, T]$ and every $*$-polynomial $p$,
        \[
        	\lim_{n\to\infty}\tau_{\cA}\big(p(a_1, \dots, a_l, R^{(n)}_{t_1}, \dots, R^{(n)}_{t_m})\big)=\tau_{\cB}\big(p(\imath(a_1), \dots, \imath(a_l), R_{t_1}, \dots, R_{t_m})\big),
        \]
        \item $R=U^{\rho}$ for a unique $\rho\in L^2([0, T], L^2(\cB)_{sa})$, and
        \[\int_0^T\|\rho_t\|_2^2\,\dd t\leq\liminf_{n\to\infty}\int_0^T\|\rho^{(n)}_t\|^2_2\,\dd t,\]
        \item if $\cA$ has a filtration $(\cA_t)$ and each $\rho^{(n)}$ is progressively measurable, then the $R^{(n)}$ are adapted. Moreover, the accumulation point $R$ is adapted and its drift $\rho$ is progressively measurable with respect to the filtration $\cB_t:=W^*\big(\imath(\cA_t)\cup\{R_r: r\in[0, t]\}\big)$.
    \end{enumerate}
\end{lem}

\begin{proof}
    By Corollary~\ref{cor:noiselessunitary}(2), we have that 
    \[
    	\|R^{(n)}_t-R^{(n)}_s\|_2\leq\int_s^t\|\rho^{(n)}_r\|_2\,\dd r\leq(M|t-s|)^{1/2}\qquad\text{for every $n\in\nnn$ and $s,t\in[0,T]$},
    \] and each $R^{(n)}_t$ is unitary. So Lemma~\ref{lem:curvelimit}, applied to the single path $R^{(n)}$ with modulus $\omega(r):=(Mr)^{1/2}$, gives $\cB\in\www$, $\imath$ and a path of unitaries $R:[0,T]\to\cB$ satisfying (1) and (2) for a subsequence.

    By (2), we obtain $\|R_t-R_s\|_2 = \lim_{n\to\infty}\|R^{(n)}_t-R^{(n)}_s\|_2$, and so Lemma~\ref{lem:limofAC} with $h(x)=x^2$ shows that $R$ is $AC_2$, with metric derivative $m$ satisfying 
    \[
    	\int_0^T m^2\,\dd t\leq\liminf_n\int_0^T\|\rho^{(n)}_t\|_2^2\,\dd t.
    \]
    Since $R^{(n)}_0=\un_\cA$ for all $n$, also $R_0=\un_\cB$, and Proposition~\ref{prop:unitaryACtoctrl} then gives a unique $\rho$ with $R=U^{\rho}$ and $\|\rho_t\|_2=m(t)$, thereby proving (3).

    For (4), if $\rho^{(n)}$ is progressively measurable, then $R^{(n)}_t\in\cA_t$, by solving the equation in $\cA_t$ and using uniqueness. So Lemma~\ref{lem:pathlimitadapted}(1) applies to the single path $R^{(n)}$, and shows that $(\cB_t)$ is a filtration of $\cB$ to which $R$ is adapted. Since $R$ is also continuous, Proposition~\ref{prop:unitaryACtoctrl}(3) implies that its drift $\rho$ is progressively measurable with respect to $(\cB_t)$.
\end{proof}

\begin{rem}\label{rem:pathlimittuples}
    We note that Lemma~\ref{lem:pathlimit} holds for finitely many sequences $\rho^{(n),\, (\ind)}$, $1\leq\ind\leq d$, at once. Indeed, applying Lemma~\ref{lem:curvelimit} to the whole family of paths gives a single $\cB$ and paths $R^{(\ind)}=U^{\rho^{(\ind)}}$, such that (1), (2), and (4) hold for the joint family $(R^{(\ind)})_{1\leq\ind\leq d}$ and (3) holds for each $\ind$.
\end{rem}

The third lemma is the Euler--Lagrange equation of Step~3. Its perturbations conjugate the path by unitaries that equal $\un_{\cA}$ at $t=0$ and $t=T$, so they keep both endpoints fixed, and the final cost may be arbitrary. The case $\Run\equiv0$ then reduces to $\gamma=0$ in the rotating frame of Lemma~\ref{lem:rotframe}.

\begin{lem}\label{lem:EulerLag}
    Let $\cA$ be a tracial von Neumann algebra, $\gamma\in L^2(\cA)_{sa}$ and $X_0\in L^2(\cA)_{sa}$. Further, let $\Run:L^2(\cA)_{sa}\to\rrr$ be continuously Fr\'echet differentiable, with gradient $\nabla\Run$ that is bounded on bounded sets, and let $\Fin: L^2(\cA)_{sa}\times\mathscr{U}(\cA)\to\rrr\cup\{+\infty\}$ be arbitrary. 
    
    Suppose that $\hat{\alpha}\in L^2([0, T], L^2(\cA)_{sa})$ minimizes
    \[
        \Act(\alpha):=\int_0^T\biggl(\Run(X^{\alpha, X_0}_t)+\frac12\|\alpha_t-\gamma\|^2_2\biggr)\,\dd t+\Fin\big(X^{\alpha, X_0}_T, U^{\alpha}_T\big)
    \]
    over $L^2([0, T], L^2(\cA)_{sa})$, and that $\Act(\hat{\alpha})<\infty$. Write $X:=X^{\hat{\alpha}, X_0}$. Then the following hold:
    \begin{enumerate}
        \item $\hat{\alpha}$ has a representative in $C([0, T], L^1(\cA))$, denoted again by $\hat{\alpha}$, such that 
        \begin{equation}\label{eq:GenEulLangnonoise}
            \hat{\alpha}_t-\hat{\alpha}_s=-\int_s^t\Big(i[\gamma, \hat{\alpha}_r]+i[X_r, \nabla\Run(X_r)]\Big)\,\dd r\qquad \text{for all $0\leq s<t\leq T$}.
        \end{equation}
        \item If $\Run\equiv 0$, then $\hat{\alpha}$ is constant in the rotating frame, i.e., there is some $\rho_0\in L^2(\cA)_{sa}$ such that $\hat{\alpha}_t=\gamma+e^{-i\gamma t}\rho_0e^{i\gamma t}$ for almost every $t\in [0, T]$, and hence $U^{\hat{\alpha}}_t=e^{-i\gamma t}e^{-i\rho_0t}$.
    \end{enumerate}
\end{lem}

\begin{proof}
    \textit{The perturbations.} Write $U:=U^{\hat{\alpha}}$ and fix $\eta\in\cA_{sa}$ and $\varphi\in C^\infty_c((0, T))$. For $s\in\rrr$, let $W^s_t:=e^{-is\varphi(t)\eta}$ and set
    \[
    	\alpha^s_t:=s\varphi'(t)\eta+W^s_t\hat{\alpha}_t(W^s_t)^*\;\in L^2([0, T], L^2(\cA)_{sa}).
    \]
    The path $t\mapsto W^s_t$ is smooth in $L^\infty(\cA)$ and unitary-valued, so $W^sU$ is $AC_2$ in $L^2(\cA)$, and the product rule, Lemma~\ref{lem:traceprodrule}, gives $(W^sU)'=-i\alpha^sW^sU$ almost everywhere. Since $W^s_0=\un_{\cA}$, Proposition~\ref{prop:unitaryACtoctrl}(1) gives $U^{\alpha^s}=W^sU$, and therefore $X^s:=X^{\alpha^s, X_0}=W^sX(W^s)^*$ by Corollary~\ref{cor:noiselessvN}(1). Since $W^s_T=\un_{\cA}$, the final cost does not depend on $s$, so $s\mapsto\Act(\alpha^s)-\Act(\hat{\alpha})$ is finite and minimal at $s=0$.
	
	\smallskip
    \textit{The first variation.} As $\eta\in\cA_{sa}$ is bounded, $s\mapsto W^s_t$ is differentiable in $L^\infty(\cA)$, so the conjugation orbits $s\mapsto\alpha^s_t$ and $s\mapsto X^s_t$ are $C^1$ in $L^2(\cA)$, with
    \[
    	\partial_s\alpha^s_t=\varphi'(t)\eta-i\varphi(t)\big[\eta, W^s_t\hat{\alpha}_t(W^s_t)^*\big],\qquad \partial_sX^s_t=-i\varphi(t)[\eta, X^s_t].
    \]
    For $|s|\leq 1$, both $\|\alpha^s_t-\gamma\|_2$ and $\|\partial_s\alpha^s_t\|_2$ are bounded from above by $C(1+\|\hat{\alpha}_t\|_2)$ for some constant $C>0$, while $\|X^s_t\|_2=\|X_0\|_2$ and $\|\partial_sX^s_t\|_2\leq 2\|\varphi\|_\infty\|\eta\|_\infty\|X_0\|_2$. By the mean value theorem, the difference quotients of $s\mapsto\frac12\|\alpha^s_t-\gamma\|_2^2+\Run(X^s_t)$ at $s=0$ are dominated, since $\nabla\Run$ is bounded on the sphere of radius $\|X_0\|_2$, by $C'(1+\|\hat{\alpha}_t\|_2)^2$ for some constant $C'>0$, which is integrable since $\hat{\alpha}\in L^2([0, T], L^2(\cA))$. By dominated convergence, we obtain
    \[0=\frac{\dd}{\dd s}\Big|_{s=0}\Act(\alpha^s)=\int_0^T\Big(\big\langle\hat{\alpha}_t-\gamma, \varphi'(t)\eta-i\varphi(t)[\eta, \hat{\alpha}_t]\big\rangle+\big\langle\nabla\Run(X_t), -i\varphi(t)[\eta, X_t]\big\rangle\Big)\,\dd t.\]
    All inner products are those of $L^2(\cA)_{sa}$, so $\langle x, y\rangle=\tau(xy)$, and the trace property gives 
    \[
    	\tau(\hat{\alpha}_t[\eta, \hat{\alpha}_t])=0,\qquad \tau(\gamma[\eta, \hat{\alpha}_t])=\tau(\eta[\hat{\alpha}_t, \gamma]),\qquad \tau(\nabla\Run(X_t)[\eta, X_t])=\tau(\eta[X_t, \nabla\Run(X_t)]).
    \]
    Moreover, $\int_0^T\varphi'(t)\,\dd t=0$. Therefore, setting $f_t:=-i[\gamma, \hat{\alpha}_t]-i[X_t, \nabla\Run(X_t)]\in L^1([0, T], L^1(\cA))$, we obtain
    \begin{equation}\label{eq:ELweak}
        \int_0^T\varphi'(t)\,\tau(\eta\,\hat{\alpha}_t)\,\dd t=-\int_0^T\varphi(t)\,\tau(\eta f_t)\,\dd t\qquad\text{for all $\eta\in\cA_{sa}$ and $\varphi\in C^\infty_c((0, T))$}.
    \end{equation}

	\smallskip
    \textit{Proof of (1).} Since the functional $\tau(\eta\,\cdot\,)$ commutes with Bochner integrals in $L^1(\cA)$, \eqref{eq:ELweak} implies that $\int_0^T\varphi'(t)\,\hat{\alpha}_t\,\dd t+\int_0^T\varphi(t)f_t\,\dd t\in L^1(\cA)_{sa}$ vanishes against every $\eta\in\cA_{sa}$, and hence against every $\eta\in\cA=L^1(\cA)^*$. Consequently,
    \[
    	\int_0^T\varphi'(t)\,\hat{\alpha}_t\,\dd t=-\int_0^T\varphi(t)f_t\,\dd t\qquad\text{in $L^1(\cA)$\;\; for all $\varphi\in C^\infty_c((0, T))$},
    \]
    i.e., $\hat{\alpha}\in L^1([0, T], L^1(\cA))$ has the weak derivative $f\in L^1([0, T], L^1(\cA))$. By the fundamental theorem of calculus for vector-valued Sobolev functions \cite[\S5.9.2, Theorem~2]{evansPDE}, $\hat{\alpha}$ agrees almost everywhere with a continuous curve $[0, T]\to L^1(\cA)$ satisfying \eqref{eq:GenEulLangnonoise}, which we denote again by $\hat{\alpha}$.

	\smallskip
    \textit{Proof of (2).} By Lemma~\ref{lem:rotframe}, $\alpha\mapsto\rho_t:=e^{i\gamma t}(\alpha_t-\gamma)e^{-i\gamma t}$ is a bijection of $L^2([0, T], L^2(\cA)_{sa})$ with $\|\alpha_t-\gamma\|_2=\|\rho_t\|_2$ and $U^{\alpha}_t=e^{-i\gamma t}U^{\rho}_t$, so $X^{\alpha, X_0}_t=e^{-i\gamma t}X^{\rho, X_0}_te^{i\gamma t}$ by the uniqueness of our noiseless equation (cf.\ Corollary~\ref{cor:noiselessvN}(1)). If $\Run\equiv 0$, we then have that $\hat{\rho}$, the image of $\hat{\alpha}$, minimizes
    \[
    	\frac12\int_0^T\|\rho_t\|_2^2\,\dd t+\Fin\big(e^{-i\gamma T}X^{\rho, X_0}_Te^{i\gamma T}, e^{-i\gamma T}U^{\rho}_T\big).
    \]
    This is the problem of the lemma with $\gamma=0$, $\Run\equiv0$ and a different final cost: $\tilde{\Fin}(X, U) := \Fin\big(e^{-i\gamma T}Xe^{i\gamma T}, e^{-i\gamma T}U\big)$. Thus, by (1), the continuous representative of $\hat{\rho}$ is constant, and hence $\hat{\rho}_t=\rho_0$ for almost every $t\in[0,T]$, where $\rho_0\in L^2(\cA)_{sa}$ since $\hat{\rho}_t\in L^2(\cA)_{sa}$ for almost every $t$. Lemma~\ref{lem:rotframe} then provides the formulas for $\hat{\alpha}$ and $U^{\hat{\alpha}}$.
\end{proof}

\begin{rem}\label{rem:EulLag}
    If $\Fin$ depends only on $X_T$ and is differentiable in $L^2(\cA)_{sa}$, one can also allow $\varphi(T)\neq 0$. Formally, this gives the terminal condition $\hat{\alpha}_T-\gamma=i[X_T, \nabla\Fin(X_T)]$. This is rigorous when the integration by parts in the proof of Lemma~\ref{lem:EulerLag} is valid, for example when $\hat{\alpha}\in C^1([0, T], L^2(\cA)_{sa})$.
\end{rem}

We use the fourth lemma in Step~4. It compares the $L^2$-norms of self-adjoint logarithms of the same unitary.

\begin{lem}\label{lem:periodunitary}
    Let $\cA$ be a tracial von Neumann algebra, and let $\alpha, \beta\in L^2(\cA)_{sa}$ with $e^{i\alpha}=e^{i\beta}$.
    \begin{enumerate}
        \item If $\|\alpha\|_\infty\leq\pi$, then $\|\alpha\|_2\leq\|\beta\|_2$.
        \item If $\|\alpha\|_\infty\leq\pi$ and $\|\beta\|_\infty\leq\pi$, then $\|\alpha\|_2=\|\beta\|_2$.
        \item If $\|\alpha\|_\infty\leq\pi$ and $\|\alpha\|_2=\|\beta\|_2$, then $\|\beta\|_\infty\leq\pi$.
    \end{enumerate}
\end{lem}
\begin{proof}
    Part (2) follows from (1) by symmetry. 
    
    For (1), the idea is to reduce the spectrum of $\beta$ modulo $2\pi$ into $(-\pi, \pi]$. This can only decrease the $L^2$-norm, since it moves each spectral value $\lambda\in\rrr$ to a value with absolute value at most $|\lambda|$. Precisely, let $\mathrm{sgn}_+(\lambda):=1$ for $\lambda\geq 0$ and $\mathrm{sgn}_+(\lambda):=-1$ for $\lambda<0$, and define the Borel function
    \[
        s(\lambda):=\mathrm{sgn}_+(\sin\lambda)\arccos(\cos\lambda),\qquad\lambda\in\rrr.
    \]
    It is $2\pi$-periodic, and for $\lambda\in(-\pi, \pi]$, we have $\arccos(\cos\lambda)=|\lambda|$ and $\mathrm{sgn}_+(\sin\lambda)=\mathrm{sgn}_+(\lambda)$, so $s(\lambda)=\lambda$. Hence, $s$ takes values in $(-\pi, \pi]$, and $|s(\lambda)|\leq|\lambda|$ for all $\lambda\in\rrr$, with equality on $[-\pi, \pi]$. Since the spectral measure $\mu_\alpha$ of $\alpha$ is supported in $[-\pi, \pi]$, Proposition~\ref{prop:funccalcLp} gives
    \[
    	\|s(\alpha)\|_2=\|\alpha\|_2,\qquad \|s(\beta)\|_2\leq\|\beta\|_2.
    \]
    By assumption, we have that $\cos\alpha=\frac12(e^{i\alpha}+(e^{i\alpha})^*)=\cos\beta$ and $\sin\alpha=\frac{1}{2i}(e^{i\alpha}-(e^{i\alpha})^*)=\sin\beta$. Therefore, the Borel functional calculus gives $s(\alpha)=s(\beta)$ as required.

    For (3), the above gives $\|s(\beta)\|_2=\|\alpha\|_2=\|\beta\|_2$, i.e.
    \[
    	\int_\rrr\bigl(\lambda^2-s(\lambda)^2\bigr)\,\mu_\beta(\dd\lambda)=0,
    \]
    for the spectral measure $\mu_\beta$ of $\beta$. Since $|s(\lambda)|\leq\min\{\pi, |\lambda|\}$, the integrand is nonnegative, and positive for $|\lambda|>\pi$. We then conclude that $\mu_\beta$ is supported in $[-\pi, \pi]$, i.e., $\|\beta\|_\infty\leq\pi$.
\end{proof}

\subsection{Existence of minimizers and geodesics}\label{sec:geodexist}

We now carry out the strategy. Steps~1 and~2 give the following proposition.

\begin{prop}\label{prop:geodrelax}
    In the setting of Theorem~\ref{thm:unitarygeo}, there are $\cB\in\www$ and a trace-preserving inclusion $\imath:\cA\hookrightarrow\cB$ such that $\Val_\cB(T, \imath(V))=\Val_\cA(T, V)$, where $\Val_\cB$ is defined with $\imath(\gamma)$ in place of $\gamma$, and $\Val_\cB(T, \imath(V))$ is attained by some $\alpha\in L^2([0, T], L^2(\cB)_{sa})$.
\end{prop}

\begin{proof}
    By the spectral theorem, there is $A\in\cA_{sa}$ with $e^{-iA}=e^{i\gamma T}V$, and by Lemma~\ref{lem:rotframe}, the control $\gamma+e^{-i\gamma t}\frac{A}{T}e^{i\gamma t}$ steers $\un_{\cA}$ to $V$, so $\Val_\cA(T, V)\leq\|A\|_2^2/(2T)<\infty$. Let $\alpha^{(n)}$ be a minimizing sequence in $\cA$, whose energies are then bounded. Applying Lemma~\ref{lem:pathlimit} to $\rho^{(n)}_t:=e^{i\gamma t}(\alpha^{(n)}_t-\gamma)e^{-i\gamma t}$, we obtain $\cB\in\www$, $\imath$, $R$ and $\rho$. Let $\alpha_t:=\imath(\gamma)+e^{-i\imath(\gamma)t}\rho_te^{i\imath(\gamma)t}$. We then show that
    \begin{enumerate}[label= \textit{(\roman*)}]
        \item $U^{\alpha}_T=\imath(V)$ and $\frac12\int_0^T\|\alpha_t-\imath(\gamma)\|^2_2\,\dd t\leq\Val_\cA(T, V)$,
        \item $\Val_\cB(T, \imath(V))\geq\Val_\cA(T, V)$.
    \end{enumerate}
    Together, they give
    \[
    	\Val_\cB(T, \imath(V))\leq\frac12\int_0^T\|\alpha_t-\imath(\gamma)\|^2_2\,\dd t\leq\Val_\cA(T, V)\leq\Val_\cB(T, \imath(V)),
    \]
    which proves the proposition. This is a relaxation argument in the sense of $\Gamma$-convergence \cite{braidesGamma}, with convergence in law as the underlying notion of convergence. Lemma~\ref{lem:pathlimit} provides compactness of minimizing sequences, \textit{(i)} is the $\liminf$ inequality, while \textit{(ii)} provides recovery sequences, i.e., every admissible control in $\cB$ is approximated, in cost and endpoint, by admissible controls in $\cA$.

	\smallskip
    \textit{(i)} By Lemma~\ref{lem:rotframe}, $R^{(n)}_t=e^{i\gamma t}U^{\alpha^{(n)}}_t$, and so $\|R^{(n)}_T-e^{i\gamma T}V\|_2=0$ for all $n\in\nnn$. Since $e^{i\gamma T}V\in\cA$, Lemma~\ref{lem:pathlimit}(2) gives $\|R_T-\imath(e^{i\gamma T}V)\|_2=0$. Lemma~\ref{lem:rotframe} in $\cB$, with $\imath(\gamma)$ in place of $\gamma$, also gives $U^{\alpha}_t=e^{-i\imath(\gamma)t}U^{\rho}_t=e^{-i\imath(\gamma)t}R_t$, and so $U^{\alpha}_T=e^{-i\imath(\gamma)T}\imath(e^{i\gamma T}V)=\imath(V)$. Finally, $\|\alpha_t-\imath(\gamma)\|_2=\|\rho_t\|_2$, and Lemma~\ref{lem:pathlimit}(3) gives 
    \[
    	\frac12\int_0^T\|\rho_t\|_2^2\,\dd t\leq\liminf_n\frac12\int_0^T\|\alpha^{(n)}_t-\gamma\|_2^2\,\dd t=\Val_\cA(T, V).
    \]

	\smallskip
    \textit{(ii)} Let $\beta\in L^2([0, T], L^2(\cB)_{sa})$ be arbitrary with $U^{\beta}_T=\imath(V)$ and let $\epsilon\in(0, T)$. We will construct $\beta'\in L^2([0, T], L^2(\cA)_{sa})$ with $U^{\beta'}_T=V$ and $\|\beta'-\gamma\|_{L^2L^2}\leq\|\beta-\imath(\gamma)\|_{L^2L^2}+\delta(\epsilon)$, where $\delta(\epsilon)\to 0$ as $\epsilon\to 0$. Then, $\Val_\cA(T, V)\leq\frac12\|\beta-\imath(\gamma)\|_{L^2L^2}^2$, and taking the infimum over $\beta$ gives \textit{(ii)}.

	\smallskip
    \textit{Approximation in $\cB$.} Step functions with values in $\cB_{sa}$ are dense in $L^2([0, T], L^2(\cB)_{sa})$. Moreover, by Lemma~\ref{lem:pathlimit}(1) and the continuity of $R$, the $*$-algebra $\mathcal{P}$ generated by $\imath(\cA)$ and $\{R_q: q\in[0, T]\cap\mathbb{Q}\}\cup\{R_T\}$ is weakly dense in $\cB$, so by the Kaplansky density theorem, every element of $\cB_{sa}$ is an $L^2$-limit of self-adjoint elements of $\mathcal{P}$. In particular, there is a step function $s=\sum_{j=1}^Nx_j\id_{[t_{j-1}, t_j)}$ with $x_j\in\mathcal{P}_{sa}$ such that $\|s-\beta\|_{L^2L^2}\leq\epsilon$. By Corollary~\ref{cor:noiselessunitary}(3), this implies
    \[
    	\|U^s_T-\imath(V)\|_2=\|U^s_T-U^{\beta}_T\|_2\leq\sqrt{T}\epsilon.
    \]
    Here, $x_j=p_j(\imath(a_1), \dots, \imath(a_l), R_{q_1}, \dots, R_{q_m})$ for some $a_k\in\cA$, $q_k\in[0, T]$ and a formally self-adjoint $*$-polynomial $p_j$ (see Section~\ref{sec:laws}).

	\smallskip	
    \textit{Approximation in $\cA$.} Let $x^{(n)}_j:=p_j(a_1, \dots, a_l, R^{(n)}_{q_1}, \dots, R^{(n)}_{q_m})$, which lies in $\cA_{sa}$ since $p_j$ is formally self-adjoint, and set $s^{(n)}:=\sum_jx^{(n)}_j\id_{[t_{j-1}, t_j)}$. As the $R^{(n)}_q$ are unitaries, $K:=\sup_{n, j}\|x^{(n)}_j\|_\infty<\infty$. By the uniqueness in Corollary~\ref{cor:noiselessunitary}(1), $U^{s^{(n)}}_T=e^{-i(t_N-t_{N-1})x^{(n)}_N}\cdots e^{-i(t_1-t_0)x^{(n)}_1}$, and similarly for $U^s_T$. By Lemma~\ref{lem:pathlimit}(2), the $x^{(n)}_j$ converge in law to the $x_j$ jointly with $\cA$. Moreover, $U^{s^{(n)}}_T=F(x^{(n)}_1, \dots, x^{(n)}_N)$ and $U^s_T=F(x_1, \dots, x_N)$ for the product of exponentials $F\in\mathcal{F}_K$, using $\|x_j\|_\infty\leq K$ by Remark~\ref{rem:normlsc}. So Corollary~\ref{cor:lawfunc} shows that $(U^{s^{(n)}}_T, V)$ converges in law to $(U^s_T, \imath(V))$, and since $\|y\|_2^2=\tau(y^*y)$ is a moment, this gives the first limit below. For the second, we approximate $\gamma$ in $L^2$ by elements $\gamma'\in\cA_{sa}$, using $|\tau(x^{(n)}_j(\gamma-\gamma'))|\leq K\|\gamma-\gamma'\|_2$ uniformly in $n$:
    \[
    	\lim_{n\to\infty}\|U^{s^{(n)}}_T-V\|_2=\|U^s_T-\imath(V)\|_2\leq\sqrt{T}\epsilon,\qquad \lim_{n\to\infty}\|s^{(n)}-\gamma\|_{L^2L^2}=\|s-\imath(\gamma)\|_{L^2L^2}.
    \]
    Fix $n$ large enough that
    \[
    	\|U^{s^{(n)}}_T-V\|_2\leq 2\sqrt{T}\epsilon\qquad\text{and}\qquad\|s^{(n)}-\gamma\|_{L^2L^2}\leq\|\beta-\imath(\gamma)\|_{L^2L^2}+2\epsilon.
    \]

	\smallskip
    \textit{Correction of the endpoint.} The control $s^{(n)}$ misses $V$ slightly at $t=T$, so we run it at speed $c:=T/(T-\epsilon)$ and use the remaining time $\epsilon$ to correct the endpoint. By the spectral theorem, there is some $A\in\cA_{sa}$ with $\|A\|_\infty\leq\pi$ and $e^{-iA}=V(U^{s^{(n)}}_T)^*$. Since $|\theta|\leq\frac{\pi}{2}|e^{-i\theta}-1|$ for $|\theta|\leq\pi$, the spectral theorem for $A$ and Proposition~\ref{prop:funccalcLp} give $\|A\|_2\leq\frac{\pi}{2}\|V-U^{s^{(n)}}_T\|_2\leq\pi\sqrt{T}\epsilon$. Now define
    \[
    	\beta'_t :=\begin{cases}
        c s^{(n)}_{c t}, & t\leq T-\epsilon,\\
        \frac{1}{\epsilon}A, & t>T-\epsilon.
    	\end{cases}
    \]
    By uniqueness in Corollary~\ref{cor:noiselessunitary}(1), $U^{\beta'}_{T-\epsilon}=U^{s^{(n)}}_T$, and so $U^{\beta'}_T=e^{-iA}U^{s^{(n)}}_T=V$. 
    
    On $[0, T-\epsilon]$, we write $\beta'_t-\gamma=c(s^{(n)}_{c t}-\gamma)+(c-1)\gamma$ and substitute $u=c t$. On $(T-\epsilon, T]$, we have $\|\beta'_t-\gamma\|_2\leq\pi\sqrt{T}+\|\gamma\|_2$. Together, this yields
    \[
    	\|\beta'-\gamma\|_{L^2L^2}\leq\sqrt{c}\,\|s^{(n)}-\gamma\|_{L^2L^2} + (c-1)\sqrt{T}\|\gamma\|_2+\sqrt{\epsilon}\big(\pi\sqrt{T}+\|\gamma\|_2\big).
    \]
    Since $c\to 1$ as $\epsilon\to 0$, this is the required bound.
\end{proof}

With Proposition~\ref{prop:geodrelax} at hand, we can complete the proof of Theorem~\ref{thm:unitarygeo} using Steps~3 and~4.

\begin{proof}[Proof of Theorem~\ref{thm:unitarygeo}]
    By the spectral theorem for the unitary $e^{i\gamma T}V$, an $A$ as in the statement exists, for instance $A:=-\arg(e^{i\gamma T}V)$ (cf.\ Notation~\ref{notn:branch}). Fix any such $A$, and let $\hat{\alpha}_t:=\gamma+e^{-i\gamma t}\frac{A}{T}e^{i\gamma t}$. By Lemma~\ref{lem:rotframe}, $U^{\hat{\alpha}}_t=e^{-i\gamma t}e^{-iAt/T}$, so that $U^{\hat{\alpha}}_T=V$, and
    \[
    	\Val_\cA(T, V)\leq\frac12\int_0^T\|\hat{\alpha}_t-\gamma\|_2^2\,\dd t=\frac{\|A\|_2^2}{2T}<\infty.
    \]
    
    We show that $\hat{\alpha}$ attains $\Val_\cA(T, V)$. Let $\cB$ and $\alpha$ be as in Proposition~\ref{prop:geodrelax}. Then $\alpha$ minimizes the fixed-endpoint problem in $\cB$, with value $\Val_\cA(T, V)$. This is the problem of Lemma~\ref{lem:EulerLag} in $\cB$ with $X_0=0$, $\Run\equiv 0$ and the final cost $\Fin_\cB$ of Remark~\ref{rem:endpointcost}, with $\imath(V)$ in place of $V$. By Lemma~\ref{lem:EulerLag}(2), $\alpha_t=\imath(\gamma)+e^{-i\imath(\gamma) t}\rho_0e^{i\imath(\gamma) t}$ for some $\rho_0\in L^2(\cB)_{sa}$ and almost every $t\in[0,T]$, and $U^{\alpha}_T=e^{-i\imath(\gamma) T}e^{-iT\rho_0}$. Since $U^{\alpha}_T=\imath(V)$, we get $e^{-iT\rho_0}=\imath(e^{i\gamma T}V)=e^{-i\imath(A)}$ in $\cB$. Lemma~\ref{lem:periodunitary}(1) applied to $-\imath(A)$ and $-T\rho_0$ in $\cB$ then gives $\|A\|_2\leq T\|\rho_0\|_2$. Consequently, we obtain
    \[
    	\frac12\int_0^T\|\hat{\alpha}_t-\gamma\|_2^2\,\dd t=\frac{\|A\|_2^2}{2T}\leq \frac T2\|\rho_0\|_2^2=\frac12\int_0^T\|\alpha_t-\imath(\gamma)\|_2^2\,\dd t=\Val_\cA(T, V),
    \]
    i.e., $\hat{\alpha}$ is a minimizer and $\Val_\cA(T, V)=\|A\|_2^2/(2T)$.
\end{proof}

We now deduce Theorem~\ref{prop:Unitgeo}.

\begin{proof}[Proof of Theorem~\ref{prop:Unitgeo}]
    Let $U\in AC_2([0, 1], L^2(\cA))$ be a path of unitaries, with $U_0=V_0$ and $U_1=V_1$. Then $W_t:=U_tV_0^*$ is an $AC_2$ path of unitaries from $\un_{\cA}$ to $V_1V_0^*$, and $\|\dot{W}_t\|_2=\|\dot{U}_t\|_2$, since right multiplication by $V_0^*$ is an isometry of $L^2(\cA)$. By Proposition~\ref{prop:unitaryACtoctrl}, $W=U^{\alpha}$ for some drift $\alpha\in L^2([0, 1], L^2(\cA)_{sa})$ with $\|\alpha_t\|_2=\|\dot{W}_t\|_2$ for almost every $t\in[0,1]$. Conversely, $U^{\alpha}V_0$ is such a path for every $\alpha$ with $U^{\alpha}_1=V_1V_0^*$ due to Corollary~\ref{cor:noiselessunitary}(2). 
    
    Hence, the infimum in Theorem~\ref{prop:Unitgeo} equals $\Val_\cA(1, V_1V_0^*)$ with $\gamma=0$. By Theorem~\ref{thm:unitarygeo} with $T=1$, it is attained by the constant control $A\in\cA_{sa}$, where $\|A\|_\infty\leq\pi$ and $e^{-iA}=V_1V_0^*$, and $U^{A}_t=e^{-iAt}$. Therefore, $U_t=e^{-iAt}V_0$ attains the infimum.
\end{proof}

As a consequence, Theorem~\ref{thm:unitarygeo} identifies the geodesic distance on $\mathscr{U}(\cA)$ as one expects. Here, $\arg$ is the principal argument of Notation~\ref{notn:branch}.

\begin{cor}\label{cor:geoddist}
	Let $\cA\in\www$, and for $U, W\in\mathscr{U}(\cA)$ let $\mathrm{dist}(U, W):=\|\arg(WU^*)\|_2$.
	\begin{enumerate}
		\item For every $\alpha\in L^2([0, 1], L^2(\cA)_{sa})$, we have $\int_0^1\|\alpha_t\|_2^2\,\dd t\geq \mathrm{dist}(\un, U^\alpha_1)^2$.
		\item $\mathrm{dist}$ is a metric on $\mathscr{U}(\cA)$ with $\mathrm{dist}(UV, WV)=\mathrm{dist}(U, W)$ for all $U, V, W\in\mathscr{U}(\cA)$.
		\item $\mathrm{dist}(U, W)\leq\frac{\pi}{2}\|U-W\|_2$ for all $U, W\in\mathscr{U}(\cA)$.
	\end{enumerate}
\end{cor}

\begin{proof}
	\textit{(1)} The element $A:=-\arg(U^\alpha_1)$ satisfies $e^{-iA}=U^\alpha_1$ and $\|A\|_\infty\leq\pi$. So Theorem~\ref{thm:unitarygeo}, with $\gamma=0$ and $T=1$, gives $\frac12\int_0^1\|\alpha_t\|_2^2\,\dd t\geq\Val_\cA(1, U^\alpha_1)=\frac12\|A\|_2^2$.

	\smallskip
	\textit{(2)} Invariance holds since $(WV)(UV)^*=WU^*$. Moreover, since $|\arg(\bar{z})|=|\arg(z)|$ for $z\in S^1$, $\mathrm{dist}(W, U)=\mathrm{dist}(U, W)$ holds. If $\mathrm{dist}(U, W)=0$, then $\arg(WU^*)=0$, so $WU^*=e^{i\arg(WU^*)}=\un$. 
	
	For the triangle inequality, it suffices to show that $\mathrm{dist}(\un, W)\leq a+b$, where $a:=\mathrm{dist}(\un, U)$ and $b:=\mathrm{dist}(U, W)$, and we may assume $a, b>0$. Let $A:=-\arg(U)$ and $B:=-\arg(WU^*)$, so that $e^{-iA}=U$ and $e^{-iB}=WU^*$. For $\theta:= \frac{a}{a+b}$, the piecewise constant control $\alpha:=\frac{1}{\theta}A$ on $[0, \theta]$ and $\alpha:=\frac{1}{1-\theta}B$ on $(\theta, 1]$ satisfies $U^\alpha_1=e^{-iB}e^{-iA}=W$ by uniqueness in Corollary~\ref{cor:noiselessunitary}. Hence, \textit{(1)} gives
	\[
		\mathrm{dist}(\un, W)^2\leq\int_0^1\|\alpha_t\|_2^2\,\dd t=\frac{a^2}{\theta}+\frac{b^2}{1-\theta}=(a+b)^2.
	\]

	\smallskip
	\textit{(3)} Since $|\lambda|\leq\frac{\pi}{2}|e^{i\lambda}-1|$ for $|\lambda|\leq\pi$, the spectral theorem for $WU^*$ gives 
	\[
		\mathrm{dist}(U, W)\leq\frac{\pi}{2}\|WU^*-\un\|_2=\frac{\pi}{2}\|W-U\|_2.	\qedhere
	\]
\end{proof}

Another consequence of Theorem~\ref{thm:unitarygeo} concerns the problem \eqref{eq:introfixedpoint} from the introduction, with the final cost $\langle X_T, H\rangle$ for a fixed $H\in\cA_{sa}$. The equations of motion are not linear in the control, so convexity of the cost in the state does not give convexity in the control. For short times, however, the strong convexity of the running cost dominates, and the minimizer is unique and lies in $\cA$.

\begin{prop}\label{prop:contractmin}
    Let $\cA\in\www$, $\gamma\in L^2(\cA)_{sa}$, $X_0, H\in\cA_{sa}$, and $T<1/(4\|X_0\|_\infty\|H\|_\infty)$. Then
    \[
    	\Val^H_\cA(T, X_0):=\inf\biggl\{\frac12\int_0^T\|\alpha_t-\gamma\|_2^2\,\dd t+\langle X^{\alpha, X_0}_T, H\rangle: \alpha\in L^2([0, T], L^2(\cA)_{sa})\biggr\}
    \]
    is attained by a unique control given by $\alpha_t=\gamma+e^{-i\gamma t}\frac{A}{T}e^{i\gamma t}$, where $A$ is the unique minimizer of
    \[
    	F(A):=\frac{\|A\|_2^2}{2T}+\tau\big(e^{-i\gamma T}e^{-iA}X_0\,e^{iA}e^{i\gamma T}H\big),
    \]
    over $\cC_\pi:=\{a\in\cA_{sa}: \|a\|_\infty\leq\pi\}$.
\end{prop}
\begin{proof}
    \textit{Reduction to geodesics.} For $A\in L^2(\cA)_{sa}$, let $\alpha^A_t:=\gamma+e^{-i\gamma t}\frac{A}{T}e^{i\gamma t}$. By Lemma~\ref{lem:rotframe}, $U^{\alpha^A}_T=e^{-i\gamma T}e^{-iA}$. Thus, the cost of $\alpha^A$ is $F(A)$, where $F$ is defined on all of $L^2(\cA)_{sa}$ by the same formula. Conversely, let $\alpha$ be any control. Then, Theorem~\ref{thm:unitarygeo} applied to $V:=U^\alpha_T$ gives $A\in \cC_\pi$ with $U^{\alpha^A}_T=V$ and $\frac12\int_0^T\|\alpha_t-\gamma\|_2^2\,\dd t\geq \|A\|_2^2/(2T)$. Both controls give $X_T=VX_0V^*$, so the cost of $\alpha$ is at least $F(A)$. Hence $\Val^H_\cA(T, X_0)=\inf \{F(A):A\in \cC_\pi\}$.
	
	\smallskip
    \textit{Strong convexity.} Let $A, A+h\in \cC_\pi$, let $B_s:=A+sh$ for $s\in[0, 1]$, and $E_s:=e^{-iB_s}$. By Duhamel's formula, $s\mapsto E_s$ is smooth in norm, with
    \[
    	E_s'=\frac{\dd}{\dd s}E_s=-i\int_0^1e^{-iuB_s}h\,e^{-i(1-u)B_s}\,\dd u.
    \]
    Since all exponentials are unitary, we have $\|E_s'\|_2\leq\|h\|_2$. Differentiating once more and estimating in a similar way gives $\|E''_s\|_1\leq \|h\|_2^2$.
    Set $\tilde H := e^{i\gamma T}He^{-i\gamma T}$ and $g_s:=\tau(E_sX_0E_s^*\tilde{H})$, so that $F(B_s)=\frac{\|B_s\|_2^2}{2T}+g_s$. Then 
    \[
    	g_s''=\tau(E_s''X_0E_s^*\tilde{H})+2\tau(E_s'X_0(E_s')^*\tilde{H})+\tau(E_sX_0(E_s'')^*\tilde{H}),
    \]
    and by H\"older's inequality, we deduce the estimate
    \[
    	|g_s''|\leq 4\|X_0\|_\infty\|H\|_\infty\|h\|_2^2.
    \]
    Hence,
    \[
    	\frac{\dd^2}{\dd s^2}F(B_s)\geq c\|h\|_2^2,\qquad c:=\frac1T-4\|X_0\|_\infty\|H\|_\infty>0,
    \]
    i.e., $F$ is $c$-strongly convex on $\cC_\pi$.

	\smallskip
    \textit{Existence and uniqueness of $A$.} For $A, A'\in\cC_\pi$, the $c$-strong convexity gives
    \[
    	F\biggl(\frac{A+A'}{2}\biggr)\leq\frac12\big(F(A)+F(A')\big)-\frac{c}{8}\|A-A'\|_2^2.
    \]
    Let $(A_n)_{n\in\nnn}$ be a minimizing sequence in $\cC_\pi$ and set $m:=\inf\{F(A): A\in\cC_\pi\}$. Since $\cC_\pi$ is convex, $(A_n+A_k)/2\in\cC_\pi$ for every $n,k\in\nnn$. Thus, $\frac{c}{8}\|A_n-A_k\|_2^2\leq\frac12(F(A_n)+F(A_k))-m\to 0$. In particular, $(A_n)_{n\in\nnn}$ is a Cauchy sequence in $L^2(\cA)$. Since $\cC_\pi$ is closed in $L^2(\cA)$, its limit $A$ lies in $\cC_\pi$, and since $F$ is continuous for $\|\cdot\|_2$ by $\|e^{-iA}-e^{-iA'}\|_2\leq\|A-A'\|_2$ and Proposition~\ref{prop:connesmod}(3), we conclude that $F(A)=m$. The uniqueness of $A$ follows directly from the $c$-strong convexity of $F$. By the reduction, $\alpha^A$ then attains $\Val^H_\cA(T, X_0)$.

	\smallskip
    \textit{Uniqueness of the control.} Let $\alpha$ be a minimizer. By Lemma~\ref{lem:EulerLag}(2), with $\Run\equiv0$ and $\Fin(X, U):=\langle X, H\rangle$, there is a $D\in L^2(\cA)_{sa}$ with $\alpha=\alpha^D$ almost everywhere, so $F(D)=\Val^H_\cA(T, X_0)$. It remains to show that $D\in\cC_\pi$, since then $D=A$ by the uniqueness of $A$. By the spectral theorem, there is $D'\in\cC_\pi$ with $e^{-iD'}=e^{-iD}$. Then $\alpha^{D'}$ and $\alpha^D$ give the same final state, so the minimality of $\alpha^D$ gives $\|D\|_2\leq\|D'\|_2$. Lemma~\ref{lem:periodunitary}(1), applied to $-D'$ and $-D$, gives the reverse inequality. Hence $\|D'\|_2=\|D\|_2$, and Lemma~\ref{lem:periodunitary}(3) gives $D\in\cC_\pi$.
\end{proof}

\begin{rem}
    The argument only works for short times. For longer times, $F$ need not be convex, and short-time minimizers cannot simply be concatenated, since the final cost only acts at time $T$.
\end{rem}

We end this section with an example in which everything can be computed by hand. It shows how the direct method fails for the problem of Theorem~\ref{thm:unitarygeo}, and how limits in law help.

\begin{exmp}\label{ex:minimizersnotcompact}
    Let $\cA:=L^\infty([0, 1], \mmm_2(\ccc))$, with $\|f\|_\infty:=\operatorname{ess\,sup}_x\|f(x)\|_{op}$ and the trace $\tau(f):=\int_0^1\frac12\mathrm{Tr}(f(x))\,\dd x$. We write $x\in[0, 1]$ for the space variable and $t$ for time. Take $T=1$, $\gamma=0$ and $V:=-\un_{\cA}$, and let $h:=\pi\,\mathrm{diag}(1, -1)$, viewed as a constant function of $x$.

    By Theorem~\ref{thm:unitarygeo}, $\Val_\cA(1, V)=\frac12\|A\|_2^2$ for any $A\in\cA_{sa}$ with $\|A\|_\infty\leq\pi$ and $e^{-iA}=V$. Taking $A=h$ gives $\Val_\cA(1, V)=\pi^2/2$. Now let
    \[
    	r_n(x) := \begin{cases}
    		1 & \text{for $x\in \bigcup_{k=0}^{n-1}\bigl[\frac{2k}{2n}, \frac{2k+1}{2n}\bigr)$},\\
    		-1 & \text{otherwise},
    	\end{cases}
    \]
    and let $\alpha^{(n)}:=r_nh$, constant in time. Since $e^{-ir_nh}=-\un_{\cA}$ and $\|r_nh\|_2=\pi$, each $\alpha^{(n)}$ is a minimizer.

    The direct method fails. Since $r_n\to 0$ weakly-$*$ in $L^\infty([0, 1])$, $\alpha^{(n)}\to 0$ weakly in $L^2([0, 1], L^2(\cA))$. But $U^0_1=\un_{\cA}\neq V$, so the weak limit is not admissible, and the cost with the endpoint constraint is not weakly lower semicontinuous. No subsequence converges strongly either, since a strong limit would be the weak limit $0$, while $\|\alpha^{(n)}\|_{L^2L^2}=\pi$.

    However, the sequence converges in law. With $S_n:=r_n\,\mathrm{diag}(1, -1)$, a self-adjoint unitary, we have $U^{\alpha^{(n)}}_t=\cos(\pi t)\un_{\cA}-i\sin(\pi t)S_n$. Along a subsequence, $S_n$ converges in law jointly with $\cA$ to a self-adjoint unitary $S$ in an algebra $\cB$ as in Lemma~\ref{lem:pathlimit}, and the limit path is $R_t=\cos(\pi t)\un_{\cB}-i\sin(\pi t)S=e^{-i\pi tS}$. It is driven by the constant control $\pi S$, with $R_1=-\un_{\cB}$ and cost $\pi^2/2$, so it is a minimizer in $\cB$. This limit control is not in $\imath(\cA)$. Indeed, $\tau_\cB(\imath(f)S)=\lim_{n\to\infty}\tau_\cA(fS_n)=0$ for all $f\in\cA$, so the conditional expectation of $S$ onto $\imath(\cA)$ vanishes. If $S$ were in $\imath(\cA)$, it would equal its conditional expectation, contradicting $S^2=\un_{\cB}$. In this example, Theorem~\ref{thm:unitarygeo} guarantees a minimizer in $\cA$. Section~\ref{sec:relaxnecissary} gives an example where it does not.
\end{exmp}

\section{General relaxation results}\label{sec:genresult}

In the previous section, passing to a limit in law of a minimizing sequence solved the fixed-endpoint problem on unitaries. In this section, we apply the same idea to prove Theorem~\ref{thm:genrelax}. Unlike Theorem~\ref{thm:unitarygeo}, however, Theorem~\ref{thm:genrelax} yields minimizers only for the relaxed problem. The proof does not extend to regulator noise, and Section~\ref{sec:regulatorrelax} explains why and proves Theorem~\ref{thm:genrelaxreg}, a version for regulator noise with bounded, time-regularized controls. We then show in Section~\ref{sec:unrelaxedmin} that, without noise, relaxed minimizers lie in the original algebra either at all times or at no time.

\subsection{Ambient noise}\label{sec:ambient}

We first state Theorem~\ref{thm:genrelax} precisely. Fix $\cA_0\in \www$, a tracial von Neumann algebra with separable pre-dual, and let $(B^k)_{k\in I_A}$ be freely independent free Brownian motions, indexed by a finite set $I_A$ and free from $\cA_0$ (cf.\ Definition~\ref{defn:freeness} and Section~\ref{sec:noisepreliminaries}). Further, let $\cA := \cA_0*W^*(\{B^k_r: r\in [0, T],\ k\in I_A\})$ be the free product (cf.\ Definition~\ref{defn:freeness}(3)) equipped with the filtration $\cA_t := \cA_0*W^*(\{B^k_r: r\in [0, t],\ k\in I_A\})$. 

Fix $d\in \nnn$ and an uncontrolled family $\bsigma=(\sigma^k)_{k\in\hat{I}_A}\in L^\infty_2([0, T], \cA^{\hat{I}_Ad}_{sa})^{pm}$, indexed by $\hat{I}_A:=\{0\}\sqcup I_A$, of $d$-tuples $\sigma^k=(\sigma^{k, \ind})_{1\leq\ind\leq d}$. State $\ind$ has the uncontrolled drift $\sigma^{0, \ind}$ and the ambient noise coefficients $\sigma^{k, \ind}$, $k\in I_A$. We use the convention for $d$-tuples of Section~\ref{sec:laws}. For a control $\alpha\in L^2([0, T], L^2(\cA)_{sa}^d)^{pm}$, let $U^\alpha$ and $X^\alpha$ be the $d$-tuples of solutions of \eqref{eq:introcontrolled} and \eqref{eq:introcontrolledX} without regulator noise, where state $\ind$ has drift $\sigma^{0, \ind}+\alpha^{(\ind)}$, noise coefficients $\sigma^{k, \ind}$ and initial value $X_0^{(\ind)}$, for a given $X_0\in L^\infty(\cA_0)_{sa}^d$. Section~\ref{sec:wellpossed} shows that they are well-posed, with $X^\alpha_t=U^\alpha_tX_0(U^\alpha_t)^*$.

The relaxed problems are posed on filtered extensions $(\cB, \imath, (\cB_t))$ of $\cA$ (Definition~\ref{defn:filteredext}), in which the $\imath(B^k)$, $k\in I_A$, remain freely independent free Brownian motions. Fix $\gamma\in L^2(\cA_0)_{sa}^d$, $X_0\in L^\infty(\cA_0)_{sa}^d$, and costs $\Run$ and $\Fin$ relative to $\cA_0$ (cf.\ Definition~\ref{defn:relativecost}). For a filtered extension $(\cB, \imath, (\cB_t))$ of $\cA$ and a control $\alpha\in L^2([0, T], L^2(\cB)_{sa}^d)^{pm}$, we set
\[
	\Act_\cB(\alpha):=\int_0^T\Lag_\cB(\alpha_t, X^\alpha_t, U^\alpha_t)\,\dd t+\Fin_\cB(X^\alpha_T, U^\alpha_T),
\]
with running cost
\[
	\Lag_{\cB}(\alpha, X, U) := \Run_{\cB}(X, U)+\frac12\|\alpha-\imath(\gamma)\|^2_{L^2(\cB)^ d},
\]
and $\Val_{\cB}(\imath(X_0)) :=\inf\{\Act_\cB(\alpha) : \alpha\in L^2([0, T], L^2(\cB)_{sa}^d)^{pm}\}$. Here, the solutions are taken in $\cB$ with data $\imath(\gamma)$, $\imath(X_0)$, the family $\imath(\bsigma)$ and the $\imath(B^k)$, and progressive measurability refers to the filtration $(\cB_t)$. For $\cB=\cA$, this is the original problem.

\begin{thm}[Relaxed minimizers with ambient noise]\label{thm:genrelax}
    Let $\gamma\in L^2(\cA_0)_{sa}^d$ and $X_0\in L^\infty(\cA_0)_{sa}^d$, and let $\Run$ and $\Fin$ be continuous costs relative to $\cA_0$ that are bounded below. Then there is a filtered extension $(\cB, \imath, (\cB_t))$ of $\cA$ such that
    \[\Val_{\cA}(X_0) = \Val_{\cB}(\imath(X_0)),\]
    and the infimum defining $\Val_{\cB}(\imath(X_0))$ is attained.
\end{thm}

In the proof, the filtration $(\cB_t)$ is generated by $\imath(\cA_t)$ and the optimal path up to time $t\in[0,T]$. It does not need to be of the form $\cB_0*W^*(\{B^k_r: r\leq t,\ k\in I_A\})$, but the results of Section~\ref{sec:wellpossed} apply to $\cB$ with this filtration.

\begin{rem}\label{rem:genrelaxcosts}
  The dependence on more than the individual laws of the states is essential here. Since $X_t^{(\ind)}=U_t^{(\ind)}X_0^{(\ind)}(U_t^{(\ind)})^*$ has the same law as $X_0^{(\ind)}$, a cost depending only on the law of a single $X_T^{(\ind)}$ would be constant. Typical examples are $\Fin(X)=\|X-\imath(H)\|_{L^2(\cB)^d}$ and $\Fin(X)=\sum_{\ind}\langle X^{(\ind)}, \imath(H^{(\ind)})\rangle$ for a target or an observable $H\in(\cA_0)_{sa}^d$, as well as Coulomb-type interactions between the states, such as $\Fin(X)=\sum_{\ind\neq\mathfrak{j}}\big(\varepsilon+\|X^{(\ind)}-X^{(\mathfrak{j})}\|_2^2\big)^{-1/2}$ for some $\varepsilon>0$. 
  
  Costs that depend only on the joint law of $(X, U)$, such as the costs on laws of self-adjoint tuples in \cite{Jekelcoupleings} and \cite{FeeVisc} applied to $(X,\mathrm{Re}\,U,\mathrm{Im}\,U)$, are the special case $l=0$ in \eqref{eq:jointmoments}.
\end{rem}

Throughout the rest of this subsection, we use the setting and notation above. We first remove the noise and the uncontrolled drift by a change of variables, the analog of the interaction picture in quantum mechanics, where we conjugate by the uncontrolled evolution so that only the control remains. Since $\bsigma$ does not depend on the control, it can be absorbed into a fixed unitary path, which we now define.

Let $W:=U^{\bsigma}$ be the $d$-tuple of solutions of \eqref{eq:thmnoisunitwellpose} for the uncontrolled family, i.e., of 
\[
	\dd W_t=-i\sum_{k\in I_A}\{\sigma^k_t, \dd B^k_t\}W_t-\big(i\sigma^0_t+\tfrac12\mathsf{G}^{\bsigma}_t\big)W_t\,\dd t,\qquad W_0=\un.
\]
By Theorem~\ref{thm:wellposenoisyunitary}, it is an adapted path of unitaries in $\cA^d$ that is continuous in $L^2(\cA)^d$. In the interaction picture, a control $\alpha\in L^2([0, T], L^2(\cA)_{sa}^ d)^{pm}$ acts through $W^*\alpha W$, and we let $V^\alpha$ be the solution of the noiseless equation
\[
	\dot{V}^\alpha_t=-iW_t^*\alpha_tW_tV^\alpha_t,\qquad V^\alpha_0=\un.
\]
In particular, $V^\gamma$ is the evolution under the reference control $\gamma$.

\begin{lem}\label{lem:noiseremoval}
    Let $d\in \nnn$ and $\cB$ be a tracial von Neumann algebra with a filtration $(\cB_t)$, freely independent free Brownian motions $(B^k)_{k\in I_A}$ adapted to it, $\bsigma\in L^\infty_2([0, T], \cB^{\hat{I}_Ad}_{sa})^{pm}$ and $\gamma\in L^2(\cB)^d_{sa}$, and define $W$ and $V^\alpha$ in $\cB$ as above. For $\alpha\in L^2([0, T], L^2(\cB)_{sa}^ d)^{pm}$, let
    \[
    	\rho^\alpha_t:=(V^\gamma_t)^*W_t^*(\alpha_t-\gamma)W_tV^\gamma_t,
    \]
    and let $R^\alpha$ be the solution of the noiseless equation $\dot{R}^\alpha_t=-i\rho^\alpha_tR^\alpha_t$, $R^\alpha_0=\un$. Then,
    \begin{enumerate}
        \item $U^\alpha_t=W_tV^\alpha_t=W_tV^\gamma_tR^\alpha_t$ for every $t\in[0, T]$,
        \item $\|\rho^{\alpha, (\ind)}_t\|_2=\|\alpha_t^{(\ind)}-\gamma^{(\ind)}\|_2$ for every $\ind=1,\ldots,d$, and hence $\|\rho^\alpha_t\|_{L^2(\cB)^d}=\|\alpha_t-\gamma\|_{L^2(\cB)^d}$, for almost every $t\in [0, T]$,
        \item the map $\alpha\mapsto\rho^\alpha$ is a bijection of $L^2([0, T], L^2(\cB)_{sa}^d)^{pm}$ onto itself with its inverse given by $\rho\mapsto\gamma+WV^\gamma\rho(V^\gamma)^*W^*$.
    \end{enumerate}
\end{lem}

\begin{proof}
    Since all statements hold componentwise in $\ind$, it suffices to treat $d=1$.\\
    (1) For bounded $\alpha\in L^\infty_2([0, T], \cB_{sa})^{pm}$, the mixed It\^o formula, Lemma~\ref{lem:mixitoformula}, applies since $\bsigma$ is bounded, and since $V^\alpha$ carries no noise, there is no It\^o cross term. It gives
    \[
    	\dd(WV^\alpha)_t = -i\sum_{k\in I_A}\{\sigma^k_t, \dd B^k_t\}\,W_tV^\alpha_t-\Big(i(\sigma^0_t+\alpha_t)+\tfrac12\mathsf{G}^{\bsigma}_t\Big)W_tV^\alpha_t\,\dd t.
    \]
    So $WV^\alpha$ solves the equation of $U^\alpha$, and uniqueness gives $U^\alpha=WV^\alpha$. For general $\alpha\in L^2([0, T], L^2(\cB)_{sa})^{pm}$, let $\alpha^{(m)}_t:=f_m(\alpha_t)$ with $f_m(x):=\max\{-m, \min\{x, m\}\}$. Then $\alpha^{(m)}$ is bounded and progressively measurable, and $\alpha^{(m)}\to\alpha$ in $L^2([0, T], L^2(\cB))$ by dominated convergence. By Theorem~\ref{thm:unitarystability}, we deduce $U^{\alpha^{(m)}}_t\to U^\alpha_t$, and by Corollary~\ref{cor:noiselessunitary}(3), we obtain $V^{\alpha^{(m)}}_t\to V^\alpha_t$ in $L^2(\cB)$, and so $U^\alpha=WV^\alpha$. Identity \eqref{eq:noiselessconjugation}, applied to $V=V^\alpha$ and to the control $W^*\gamma W$ of $V^\gamma$, then shows that $(V^\gamma)^*V^\alpha=R^\alpha$.

    (2) holds because $W_tV^\gamma_t$ is unitary.

    As for (3), since $W$ and $V^\gamma$ are adapted, continuous, and unitary, both maps preserve progressive measurability and, by (2), square integrability. They are inverses of each other by definition.
\end{proof}

The recovery step transfers step controls from $\cB$ back to $\cA$. The next lemma shows that this is possible whenever the values of the step controls converge in law.

\begin{lem}\label{lem:steptransfer}
    Let $d\in \nnn$ and $(\cB, \imath, (\cB_t))$ be a filtered extension of $\cA$, $N\in\nnn$, $t_j:=jT/N$, and $K>0$. Consider the adapted step controls
    \[
    	s^{(n)}:=\sum_{j=0}^{N-1}x^{(n)}_j\id_{[t_j, t_{j+1})}\quad \text{in $\cA$},\qquad s:=\sum_{j=0}^{N-1}x_j\id_{[t_j, t_{j+1})}\quad \text{in $\cB$},
    \]
    where $x^{(n)}_j\in(\cA_{t_j})^d_{sa}$ with $\|x^{(n)}_j\|_\infty\leq K$, and $x_j\in(\cB_{t_j})^d_{sa}$. Suppose that, for all $a_1, \dots, a_l\in\cA$, the families $(a_1, \dots, a_l, x^{(n)}_0, \dots, x^{(n)}_{N-1})$ converge in law to $(\imath(a_1), \dots, \imath(a_l), x_0, \dots, x_{N-1})$. Then the following hold:
    \begin{enumerate}
        \item $\|s^{(n)}_t-\gamma\|_{L^2(\cA)^d}\to\|s_t-\imath(\gamma)\|_{L^2(\cB)^d}$ for every $t\in[0, T)$,
        \item for every $t\in[0, T]$ and all $a_1, \dots, a_l\in\cA_0$, the families $(a_1, \dots, a_l, X^{s^{(n)}}_t, U^{s^{(n)}}_t)$ converge in law to $(\imath(a_1), \dots, \imath(a_l), X^s_t, U^s_t)$.
    \end{enumerate}
\end{lem}

\begin{proof}
    \textit{(1)} Let $t\in[t_j, t_{j+1})$, so that $s^{(n)}_t=x^{(n)}_j$ and $s_t=x_j$. For $\gamma'\in(\cA_0)^d_{sa}$, the norm $\|x^{(n)}_j-\gamma'\|_2$ is given by moments, so it converges to $\|x_j-\imath(\gamma')\|_2$ by assumption. By the triangle inequality, replacing $\gamma'$ by $\gamma$ changes both sides by at most $\|\gamma-\gamma'\|_2$, uniformly in $n\in\nnn$. Since $\gamma'$ can be chosen arbitrarily close to $\gamma$ in $L^2(\cA_0)^d$, the convergence follows.

	\smallskip
    \textit{(2)} By Remark~\ref{rem:inclusionIto} and uniqueness, the path $W$ of Lemma~\ref{lem:noiseremoval} in $\cB$, with data $\imath(\bsigma)$ and $\imath(B^k)$, is $\imath(W)$. So Lemma~\ref{lem:noiseremoval}(1) gives $U^{s^{(n)}}=WV^{s^{(n)}}$ and $U^s=\imath(W)V^s$, where $V^{s^{(n)}}$ and $V^s$ are the noiseless solutions with controls $W^*s^{(n)}W$ and $\imath(W)^*s\,\imath(W)$. Now we discretize $W$ in time. For $L\in\nnn$, let $u_\ell:=\ell T/(LN)$ and set $W^L:=\sum_\ell W_{u_\ell}\id_{[u_\ell, u_{\ell+1})}$. Let $V^{(n), L}$ and $V^L$ be the noiseless solutions with $W^L$ and $\imath(W^L)$ in place of $W$ and $\imath(W)$ in these controls, and set $U^{(n), L}:=WV^{(n), L}$ and $U^L:=\imath(W)V^L$. Since $\|s^{(n)}_t\|_\infty\leq K$, and $\|s_t\|_\infty\leq K$ by Remark~\ref{rem:normlsc} applied to each component, the controls change by at most $\delta_L:=2K\sqrt{T}\|W-W^L\|_{L^2L^2}$ in $L^1([0, T], L^2)$. So Corollary~\ref{cor:noiselessunitary}(3), applied to each component, gives
    \[
    	\sup\nolimits_{n\in\nnn}\|U^{(n), L}_t-U^{s^{(n)}}_t\|_2\leq\delta_L\qquad\text{and}\qquad\|U^L_t-U^s_t\|_2\leq\delta_L,
    \]
    with $\delta_L\to0$ as $L\to\infty$, since $W$ is continuous in $L^2(\cA)^d$.

    Let $j(\ell)$ be the index with $[u_\ell, u_{\ell+1})\subseteq[t_{j(\ell)}, t_{j(\ell)+1})$. Since the discretized controls are constant on each interval $[u_\ell, u_{\ell+1})$, we find the explicit form
    \[
    	V^{(n), L}_t=\prod_{\ell=LN-1}^{0}\exp\Big(\!-i\bigl(\min\{t,u_{\ell+1}\}-u_\ell\bigr)^+\,W_{u_\ell}^*\,x^{(n)}_{j(\ell)}\,W_{u_\ell}\Big),
    \]
    and $V^L_t$ is the same product with $\imath(W_{u_\ell})$ and $x_{j(\ell)}$ instead. Here, the product is ordered from $\ell=LN-1$ down to $\ell=0$, with each subsequent factor multiplied on the right. With $K':=\max\{1, K\}$, the same product of exponentials, with the exponential series in place of each factor, defines an $F\in\mathcal{F}_{K'}$, applied componentwise, such that $U^{(n), L}_t=W_tF\big((W_{u_\ell})_\ell, (x^{(n)}_j)_j\big)$ and $U^L_t=\imath(W_t)F\big((\imath(W_{u_\ell}))_\ell, (x_j)_j\big)$, using $\|x_j\|_\infty\leq K$. By assumption, the family
    \[
    	(W_t, (W_{u_\ell})_\ell, (x^{(n)}_j)_j, X_0, a_1, \dots, a_l)\quad\text{converges in law}
    \]
    to its counterpart in $\cB$ for all $a_1, \dots, a_l\in\cA_0$. So Corollary~\ref{cor:lawfunc} shows that $(U^{(n), L}_t, X_0, a_1, \dots, a_l)$ converges in law to $(U^L_t, \imath(X_0), \imath(a_1), \dots, \imath(a_l))$.
    
    Lemma~\ref{lem:lawapprox} and the estimate above let us remove the discretization in $L\in\nnn$, giving convergence in law of $(U^{s^{(n)}}_t, X_0, a_1, \dots, a_l)$ to $(U^s_t, \imath(X_0), \imath(a_1), \dots, \imath(a_l))$. Since $X^{s^{(n)}}_t=U^{s^{(n)}}_tX_0(U^{s^{(n)}}_t)^*$, every $*$-polynomial in $a_1, \dots, a_l$ and the components of $X^{s^{(n)}}_t$ and $U^{s^{(n)}}_t$ is also one in $a_1, \dots, a_l$ and the components of $X_0$ and $U^{s^{(n)}}_t$. The same holds in $\cB$, where $X^s_t=U^s_t\imath(X_0)(U^s_t)^*$. This proves \textit{(2)}.
\end{proof}

\begin{proof}[Proof of Theorem~\ref{thm:genrelax}]
    The proof follows that of Proposition~\ref{prop:geodrelax}.

	\smallskip
    \textit{Liminf inequality.} Let $\alpha^{(n)}\in L^2([0, T], L^2(\cA)_{sa}^d)^{pm}$ be a minimizing sequence. Since $\Run$ and $\Fin$ are bounded below and $\Act_\cA(\alpha^{(n)})$ is bounded, the energies $\|\alpha^{(n)}-\gamma\|_{L^2 L^2}$ are bounded. We then apply Lemma~\ref{lem:pathlimit}, in the form of Remark~\ref{rem:pathlimittuples}, and Lemma~\ref{lem:pathlimitadapted} to the $d$ components of $\rho^{(n)}:=\rho^{\alpha^{(n)}}$ from Lemma~\ref{lem:noiseremoval}. This gives a filtered extension $(\cB, \imath, (\cB_t))$ of $\cA$, an adapted $d$-tuple of paths $R$, and a progressively measurable $\rho$. By Remark~\ref{rem:inclusionIto}, the paths $\imath(W)$ and $\imath(V^\gamma)$ solve the equations defining $W$ and $V^\gamma$ in $\cB$, with the data $\imath(\bsigma)$, $\imath(\gamma)$ and $\imath(B^k)$. By uniqueness, they are the paths $W$ and $V^\gamma$ of Lemma~\ref{lem:noiseremoval} in $\cB$. Now define the progressively measurable control $\alpha:=\imath(\gamma)+\imath(WV^\gamma)\rho\,\imath(WV^\gamma)^*$. By Lemma~\ref{lem:noiseremoval}, $U^\alpha=\imath(WV^\gamma)R$ in $\cB$, and by Lemma~\ref{lem:pathlimit}(3), we obtain
    \[
    	\int_0^T\|\alpha_t-\imath(\gamma)\|_2^2\,\dd t=\int_0^T\|\rho_t\|_2^2\,\dd t\leq\liminf_{n\to\infty}\int_0^T\|\alpha^{(n)}_t-\gamma\|_2^2\,\dd t.
    \]
    Moreover, since $U^{\alpha^{(n)}}_t=W_tV^\gamma_tR^{(n)}_t$ and $X^{\alpha^{(n)}}_t=U^{\alpha^{(n)}}_tX_0(U^{\alpha^{(n)}}_t)^*$, we have that $U^\alpha_t=\imath(W_tV^\gamma_t)R_t$ and $X^\alpha_t=U^\alpha_t\imath(X_0)(U^\alpha_t)^*$. So Lemma~\ref{lem:pathlimit}(2) shows that, for every $t\in[0,T]$, the joint moments of $(X^{\alpha^{(n)}}_t, U^{\alpha^{(n)}}_t)$ with elements $a_1,\ldots,a_l\in\cA_0$ converge to those of $(X^{\alpha}_t, U^{\alpha}_t)$ with the corresponding $\imath(a_1),\ldots,\imath(a_l)$. Since $\Run$ and $\Fin$ are continuous costs relative to $\cA_0$, $\Run(X^{\alpha^{(n)}}_t, U^{\alpha^{(n)}}_t)\to\Run(X^{\alpha}_t, U^{\alpha}_t)$ for almost every $t\in[0,T]$, and likewise for $\Fin$ at $t=T$. By Fatou's lemma, we conclude that
    \[
    	\Act_\cB(\alpha)\leq\liminf_{n\to\infty}\Act_\cA(\alpha^{(n)})=\Val_\cA(X_0).
    \]

    \textit{Recovery sequences.} Let $\beta\in L^2([0, T], L^2(\cB)_{sa}^d)^{pm}$ and $\epsilon>0$. We will construct an adapted step function control $s$ in $\cB$ with $\Act_\cB(s)\leq\Act_\cB(\beta)+\delta(\epsilon)$, where $\delta(\epsilon)\to0$ as $\epsilon\to0$, and adapted controls $s^{(n)}$ in $\cA$ with $\Act_\cA(s^{(n)})\to\Act_\cB(s)$. Then $\Val_\cA(X_0)\leq\Act_\cB(\beta)+\delta(\epsilon)$, and letting $\epsilon\to0$ and taking the infimum over $\beta$ gives $\Val_\cA(X_0)\leq\Val_\cB(\imath(X_0))$.

	By Lemma~\ref{lem:simpleapprox} in $\cB$, there is some $N\in\nnn$ such that, with $t_j:=jT/N$, the control $\beta$ lies within $\epsilon/2$ in $L^2([0, T], L^2(\cB)^d)$ of an adapted step function $\sum_j\bar{\beta}_j\id_{[t_j, t_{j+1})}$ with $\bar{\beta}_j\in L^2(\cB_{t_j})^d_{sa}$. Since $\cB_{t_j}$ is generated by $\imath(\cA_{t_j})$ and the components of $R_r$, $r\leq t_j$, the Kaplansky density theorem lets us replace each $\bar{\beta}_j$ by
    \[
    	x_j=p_j\big(\imath(a_1), \dots, \imath(a_l), R_{r_1}, \dots, R_{r_m}\big),\qquad a_k\in\cA_{t_j},\ r_k\leq t_j,
    \]
    with $p_j$ a $d$-tuple of formally self-adjoint $*$-polynomials in the $a_k$ and the components of the $R_{r_k}$ (see Section~\ref{sec:laws}), such that $\|x_j-\bar{\beta}_j\|_{L^2(\cB)^d}\leq\epsilon/(2T^{1/2})$. The step function control $s:=\sum_jx_j\id_{[t_j, t_{j+1})}$ then satisfies $\|s-\beta\|_{L^2([0, T], L^2(\cB)^d)}\leq\epsilon$. Consequently, $\|s-\imath(\gamma)\|_{L^2 L^2}\to \|\beta-\imath(\gamma)\|_{L^2 L^2}$ as $\epsilon\to 0$, and $U^s_t\to U^\beta_t$ in $L^2(\cB)^d$, uniformly in $t\in[0,T]$, by Theorem~\ref{thm:unitarystability}. Moreover, the states $X^s_t=U^s_t\imath(X_0)(U^s_t)^*$ are bounded by $\|X_0\|_\infty$, and $\Run$ and $\Fin$ are continuous and bounded on bounded sets by Lemma~\ref{lem:costbounded}, so dominated convergence gives $\Act_\cB(s)\to\Act_\cB(\beta)$.

	We now transfer these approximations to $\cA$. To do so, we set
    \[
    	x^{(n)}_j:=p_j\big(a_1, \dots, a_l, R^{(n)}_{r_1}, \dots, R^{(n)}_{r_m}\big).
    \]
    Since the $R^{(n)}$ are adapted due to Lemma~\ref{lem:pathlimit}(4) and $p_j$ is formally self-adjoint, we have that $x^{(n)}_j\in(\cA_{t_j})_{sa}^d$ for all $n\in\nnn$ and $j$. Moreover, since the $R^{(n)}_r$ are unitary, $\sup_{n, j}\|x^{(n)}_j\|_\infty<\infty$. By Lemma~\ref{lem:pathlimit}(2), the joint moments of the $x^{(n)}_j$ with elements $a\in\cA$ converge to those of the $x_j$ with the corresponding $\imath(a)$. So Lemma~\ref{lem:steptransfer} applies to the adapted step controls $s^{(n)}:=\sum_jx^{(n)}_j\id_{[t_j, t_{j+1})}$ in $\cA$. It shows that the control terms converge, and that the joint moments of $(X^{s^{(n)}}_t, U^{s^{(n)}}_t)$ with elements of $\cA_0$ converge for every $t$. Since $\Run$ and $\Fin$ are continuous costs relative to $\cA_0$ and bounded on bounded sets, dominated convergence gives the convergence of the $\Run$ and $\Fin$ terms. Hence, $\Act_\cA(s^{(n)})\to\Act_\cB(s)$. 
    
    \smallskip
    Together with the \textit{liminf inequality}, we deduce the chain
    \[
    	\Val_\cB(\imath(X_0))\leq\Act_\cB(\alpha)\leq\Val_\cA(X_0)\leq\Val_\cB(\imath(X_0)),
    \]
    which implies equality and shows that $\alpha$ attains $\Val_\cB(\imath(X_0))$. Finally $\cB\in\www$ by Lemma~\ref{lem:lawcompact}.
\end{proof}

\begin{rem}\label{rem:genrelaxext}
    Theorem~\ref{thm:genrelax} may be extended in several ways:
    \begin{enumerate}
        \item \textit{(Time-dependent data)} The reference may be time-dependent, $\gamma\in L^2([0, T], L^2(\cA_0)_{sa}^d)$. The running cost may depend measurably on $t\in[0,T]$, provided each $\Run(t, \cdot)$ is a continuous cost relative to $\cA_0$, with lower bounds and bounds on bounded sets that are uniform in $t\in[0,T]$. Costs depending on $(X_{t_k}, U_{t_k})$ at finitely many times $t_1, \dots, t_m\in[0,T]$ are also allowed, since Lemma~\ref{lem:pathlimit}(2) gives joint convergence of moments at several times.
        \item \textit{(Convex control costs)} The term $\frac12\|\alpha-\gamma\|_2^2$ may be replaced by $h(\|\alpha-\gamma\|_2)$ for a non-decreasing convex $h$ with $h(x)\geq cx^2-C$ for some constants $c,C>0$. Lower semicontinuity then follows from Lemma~\ref{lem:limofAC} with this $h$, and the lower bound keeps the controls in $L^2$.
        \item \textit{(Norm constraints)} One may impose constraints of the form $\|\alpha_t-\gamma\|_\infty\leq K$ for all $t\in[0,T]$. The conjugation in Lemma~\ref{lem:noiseremoval} preserves this bound, and so do limits in law. Moreover, Lemma~\ref{lem:simpleapprox} and the Kaplansky density theorem provide approximations in $\cB$ that also satisfy the constraint. For bounded $\gamma\in(\cA_0)^d_{sa}$, the transferred approximations in $\cA$ satisfy it after the truncation $\gamma+\varphi_K(x^{(n)}_j-\gamma)$ with $\varphi_K(\lambda):=\max\{-K, \min\{\lambda, K\}\}$, as in the proof of Theorem~\ref{thm:genrelaxreg}, which preserves convergence in law by Corollary~\ref{cor:lawfunc}.
        \item \textit{(Connection to the ultrapower)} One notes that the relaxation $\cB$ is a subalgebra of the free product $\cC =(\cA_0)^\omega*W^*(\{B^k_r: r\in [0, T], k\in I_A\})$, and, in fact, $\Val_{\cC}(\imath(X_0)) = \Val_{\cA}(X_0)$, meaning that minimizing over an even larger algebra does not change the value function or the relaxation. Furthermore, $\cC$ is independent of the minimization problem, unlike $\cB$, which depends on the minimizing sequence. This construction can be found in the Ph.D. dissertation of the first author.
        \item \textit{(Semicontinuous costs)} If $\Run$ and $\Fin$ are only lower semicontinuous with respect to convergence in law, the $\liminf$ inequality still yields $\cB$ and a control $\alpha$ in $\cB$ with $\Act_\cB(\alpha)\leq\Val_\cA(X_0)$. However, continuity is essential to establish $\Val_\cA(X_0)\le \Val_\cB(\imath(X_0))$ in the recovery step.
    \end{enumerate}
\end{rem}

\subsection{Regulator noise}\label{sec:regulatorrelax}

The proof of Theorem~\ref{thm:genrelax} does not extend to regulator noise for two reasons. First, the noise $\kappa_\ell\{\alpha^\ell, \dd B^\ell\}$ depends on the control, so it cannot be removed by a change of variables as in Lemma~\ref{lem:noiseremoval}. Second, the control enters the equation quadratically through the It\^o correction $\mathsf{G}^{\kappa\balpha}$, and quadratic quantities are not preserved under weak limits (see Example~\ref{ex:regulatoroscillation} below). Bounding the controls and penalizing their time derivatives rules out such oscillation issues.

\begin{exmp}\label{ex:regulatoroscillation}
    Let $d=1$, $I_A=\emptyset$, $\sigma^0=0$, and let $I_R=\{\ell\}$ consist of a single regulator with $\kappa_\ell=1$ and $c_{\ell, 1}=1$. Fix $a\in\cA_{sa}$ with $a\neq0$ and $\tau(a)=0$, and let
    \[
    	\alpha^{(n)}_t:=r_n(t)\,a,\qquad r_n(t):=(-1)^{\lfloor nt/T\rfloor},\qquad t\in[0, T].
    \]
    Then $r_n\to0$ weakly in $L^2([0, T])$, so the drift $-i\alpha^{(n)}$ averages out in the limit. The It\^o correction, however, does not. Indeed, since $r_n^2=1$ and $\tau(a)=0$, we have that $\mathsf{J}_{\alpha^{(n)}_t}(\un)=a^2+\tau(a^2)\un$ for all $n$ and $t$. The noise also does not vanish in the limit since $\int_0^tr_n\,\dd B^\ell$ is again a free Brownian motion. A limit of the corresponding solutions therefore carries regulator noise and an It\^o correction but no control drift, i.e., it is not of the controlled form \eqref{eq:introcontrolled}.
\end{exmp}

In this subsection, we consider the controlled setting of Section~\ref{sec:noisesetting} and index sets $I_A$ and $I_R$, with $I_R\neq\emptyset$. Fix $\cA_0\in\www$ and freely independent free Brownian motions $(B^k)_{k\in I_A\sqcup I_R}$, free from $\cA_0$, and let $\cA:=\cA_0*W^*(\{B^k_r: k\in I_A\sqcup I_R, r\in [0, T]\})$, with the filtration $\cA_t$ generated by $\cA_0$ and $B^k_r$, $r\leq t$. Fix a constant uncontrolled family $\bsigma\in L^\infty(\cA_0)^{\hat{I}_Ad}_{sa}$, noise intensities $\kappa_\ell\in\rrr$, coupling weights $c_{\ell, \ind}\geq 0$ for $\ell\in I_R$ and $1\leq\ind\leq d$, a bound $K>0$ and a regularization parameter $\nu>0$.

\begin{defn}\label{defn:regcontrols}
    Let $\cB$ be a tracial von Neumann algebra with a filtration $(\cB_t)$. We write $\cC_K(\cB)$ for the set of families $\balpha=(\alpha^\ell)_{\ell\in I_R}$ of adapted maps $\alpha^\ell:[0, T]\to\cB_{sa}$ such that $\|\alpha^\ell_t\|_\infty\leq K$ for every $t\in[0,T]$, and $\balpha\in AC_2([0, T], L^2(\cB)^{I_R})$. Such $\balpha$ are continuous in $L^2(\cB)^{I_R}$, hence progressively measurable. By Proposition~\ref{prop:fundthmBoch}, they are differentiable almost everywhere in $L^2(\cB)^{I_R}$ with $\dot{\balpha}\in L^2([0, T], L^2(\cB)^{I_R})$, and $\|\dot{\balpha}_t\|_2$ is their metric derivative.
\end{defn}

Let $(\cB, \imath, (\cB_t))$ be a filtered extension of $\cA$, now with respect to all $B^k$, $k\in I_A\sqcup I_R$. Given $\bgamma=(\gamma^\ell)_{\ell\in I_R}\in L^2(\cA_0)^{I_R}_{sa}$, $X_0\in L^\infty(\cA_0)_{sa}^d$, and costs $\Run$ and $\Fin$ relative to $\cA_0$, for $\balpha\in\cC_K(\cB)$ let $U^{\balpha}$ and $X^{\balpha}$ be the $d$-tuples of solutions of \eqref{eq:thmnoisunitwellpose} and \eqref{eq:thmnoisvNeumanwellpose} in $\cB$ driven by the $\imath(B^k)$, in which state $\ind$ has drift $\imath(\sigma^{0, \ind})+\sum_{\ell}c_{\ell, \ind}\alpha^\ell$, ambient coefficients $\imath(\sigma^{k, \ind})$, regulator coefficients $\kappa_\ell c_{\ell, \ind}\alpha^\ell$ and initial value $\imath(X_0^{(\ind)})$, and set
\[
	\Act_\cB(\balpha):=\int_0^T\Lag_\cB(\balpha_t, \dot{\balpha}_t, X^{\balpha}_t, U^{\balpha}_t)\,\dd t+\Fin_\cB(X^{\balpha}_T, U^{\balpha}_T),
\]
with the running cost
\[
	\Lag_\cB(\balpha, \dot{\balpha}, X, U):=\Run_\cB(X, U)+\frac12\|\balpha-\imath(\bgamma)\|_2^2+\frac\nu2\|\dot{\balpha}\|_2^2,
\]
where $\|\cdot\|_2$ is the norm of the Hilbert direct sum $L^2(\cB)^{I_R}$. So the derivative term of $\Act_\cB(\balpha)$ is $\frac\nu2\|\dot{\balpha}\|_{L^2L^2}^2$. Define $\Val_\cB(\imath(X_0)):=\inf\{\Act_\cB(\balpha): \balpha\in\cC_K(\cB)\}$.

\medskip
Our main result for this section is the following.

\begin{thm}[Relaxed minimizers with regulator noise]\label{thm:genrelaxreg}
    Let $\bgamma\in L^2(\cA_0)^{I_R}_{sa}$ and $X_0\in L^\infty(\cA_0)_{sa}^d$, and let $\Run$ and $\Fin$ be continuous costs relative to $\cA_0$ that are bounded below. Then there is a filtered extension $(\cB, \imath, (\cB_t))$ of $\cA$ such that
    \[\Val_\cA(X_0)=\Val_\cB(\imath(X_0)),\]
    and the infimum defining $\Val_\cB(\imath(X_0))$ is attained.
\end{thm}

The proof follows the same strategy as that of Theorem~\ref{thm:genrelax}. The difference is that the controls now pass to the limit together with the solutions. The main new step is therefore to show that a limit of controlled solutions is again a controlled solution. In the proofs, we write $c_{\ind}\balpha:=(c_{\ell, \ind}\alpha^{\ell})_{\ell\in I_R}$ for the controls acting on state $\ind$, and $\bsigma^{(\ind)}$ for the uncontrolled family of state $\ind$.

\begin{lem}\label{lem:regclosed}
    Let $d\in \nnn$, $\balpha^{(n)}\in\cC_K(\cA)$ with $L:=\sup_{n\in\nnn}\|\dot{\balpha}^{(n)}\|_{L^2L^2}<\infty$, and let $U^{(n)}:=U^{\balpha^{(n)}}$. Then the following hold:
    \begin{enumerate}
        \item $K^{-1}\balpha^{(n)}$ and $U^{(n)}$ are adapted paths of contractions that are $\frac12$-H\"older in $L^2(\cA)^{I_R}$ and $L^2(\cA)^d$, respectively, with a H\"older constant $C$ depending only on $K$, $L$, $\bsigma$, $\kappa$, $(c_{\ell, \ind})_{\ell, \ind}$, $|I_R|$ and $T$. 
        
        In particular, after passing to a subsequence, $(\balpha^{(n)}, U^{(n)})$ converges in law, in the sense of \eqref{eq:regclosedlaw}, to adapted paths $(\balpha^\infty, U^\infty)$ in a filtered extension of $\cA$.
        \item Let $(\cB, \imath, (\cB_t))$ be a filtered extension of $\cA$, and let $\balpha^{\infty}$ and $U^\infty$ be adapted paths in $\cB^{I_R}$ and $\cB^d$ such that, for all $a_1, \dots, a_l\in\cA$ and $t_1, \dots, t_m\in[0, T]$,
        \begin{equation}\label{eq:regclosedlaw}
        	\big(a, \balpha^{(n)}_{t_1}, U^{(n)}_{t_1}, \dots, \balpha^{(n)}_{t_m}, U^{(n)}_{t_m}\big)\to\big(\imath(a), \balpha_{t_1}^\infty, U_{t_1}^\infty, \dots, \balpha_{t_m}^\infty, U_{t_m}^\infty\big)\quad\text{in law},
        \end{equation}
        where $a:=(a_1, \dots, a_l)$ and $\imath(a):=(\imath(a_1), \dots, \imath(a_l))$. Then $K^{-1}\balpha^\infty$ and $U^\infty$ are $\frac12$-H\"older in $L^2(\cB)^{I_R}$ and $L^2(\cB)^d$, respectively, with the same constant $C$, $\balpha^\infty\in\cC_K(\cB)$,
        \[
        	\|\dot{\balpha}^\infty\|_{L^2L^2}\leq\liminf_{n\to\infty}\|\dot{\balpha}^{(n)}\|_{L^2L^2}\qquad\text{and}\qquad\text{$U^\infty=U^{\balpha^\infty}$ in $\cB$}. 
        \]
    \end{enumerate}
\end{lem}

\begin{proof}
    By Proposition~\ref{prop:fundthmBoch} and the Cauchy--Schwarz inequality, we have that
    \[
    	\|\balpha^{(n)}_t-\balpha^{(n)}_s\|_2\leq\int_s^t\|\dot{\balpha}^{(n)}_r\|_2\,\dd r\leq L|t-s|^{1/2}\qquad\text{for every $s\leq t$.}
    \]
    Since $\bsigma^{(\ind)}$ is constant, this shows that the families $\bsigma^{(\ind)}+\kappa c_{\ind}\balpha^{(n)}$ consist of adapted maps, bounded in operator norm by $K':=\max_{1\leq \ind\leq d}\max\{\|\sigma^{0, \ind}\|_\infty+K\sum_{\ell}c_{\ell, \ind}, \max_k\|\sigma^{k, \ind}\|_\infty, \max_\ell|\kappa_\ell|c_{\ell, \ind}K\}$, and having the modulus of continuity
    \[
    	\omega_0(r):=\max_{1\leq\ind\leq d}\Big(\sum\nolimits_\ell c_{\ell, \ind}+\max_{\ell}|\kappa_\ell|c_{\ell, \ind}\Big)Lr^{1/2},
    \]
    since the drift of state $\ind$ is $\sigma^{0, \ind}+\sum_\ell c_{\ell, \ind}\alpha^{(n), \ell}$ and $\|\alpha^{(n), \ell}_t-\alpha^{(n), \ell}_s\|_2\leq\|\balpha^{(n)}_t-\balpha^{(n)}_s\|_2$. So Lemma~\ref{lem:lawstability}(1), applied to each state with the modulus $\omega_0$, shows that the $U^{(n)}$ are $\frac12$-H\"older in $L^2(\cA)^d$ with a constant $C_1$ depending only on $K$, $\bsigma$, $\kappa$, $(c_{\ell, \ind})_{\ell, \ind}$, $|I_R|$ and $T$. Since the $K^{-1}\alpha^{(n), \ell}$ and $U^{(n)}$ are contractions, this proves the first part of \textit{(1)} with constant $C:=\max\{L/K, C_1\}$. The second part of \textit{(1)} follows from Lemmas~\ref{lem:curvelimit} and~\ref{lem:pathlimitadapted}, applied to $(K^{-1}\balpha^{(n)}, U^{(n)})$ with the modulus $\omega(r):=Cr^{1/2}$. They also give a filtered extension $(\cB, \imath, (\cB_t))$ of $\cA$ with $\cB_t=W^*\big(\imath(\cA_t)\cup\{\balpha_r, U_r: r\in[0, t]\}\big)$ for every $t\in[0, T]$.

	\smallskip
    For \textit{(2)}, we write $\balpha:=\balpha^\infty$ and $U:=U^\infty$ for simplicity. We first notice that $L^2$-distances between the values at finitely many times are given by moments. Hence, $\|\balpha_t-\balpha_s\|_2=\lim_{n\to\infty}\|\balpha^{(n)}_t-\balpha^{(n)}_s\|_2$, and similarly for $U$, which gives the H\"older bounds. In the same way, $\|\alpha^\ell_t-(\alpha^\ell_t)^*\|_2=0$, so each $\alpha^\ell$ is self-adjoint, and $\|\alpha^\ell_t\|_\infty\leq K$ by Remark~\ref{rem:normlsc}. Lemma~\ref{lem:limofAC} with $h(x)=x^2$, applied to $t\mapsto\balpha_t$ in $L^2(\cB)^{I_R}$, shows that $\balpha$ is $AC_2$ with the stated bound on $\|\dot{\balpha}\|_{L^2L^2}$. So $\balpha\in\cC_K(\cB)$.

    Finally, the components of $\bsigma^{(\ind)}+\kappa c_{\ind}\balpha^{(n)}$ are linear combinations of the $\alpha^{(n), \ell}$ and of elements of $\cA_0$. So the joint moments of their values and of $U^{(n)}$ at finitely many times, with elements $a\in\cA$, converge to those of $\imath(\bsigma^{(\ind)})+\kappa c_{\ind}\balpha$ and $U$ with the corresponding $\imath(a)$. Lemma~\ref{lem:lawstability}(2) therefore gives that the $\ind$th component of $U$ is the solution for the family $\imath(\bsigma^{(\ind)})+\kappa c_{\ind}\balpha$, i.e., $U=U^{\balpha}$ in $\cB$, which concludes the proof.
\end{proof}

As in Section~\ref{sec:ambient}, the recovery sequence step transfers controls built from finitely many values from $\cB$ back to $\cA$. Since the controls must now be absolutely continuous, we use piecewise linear controls instead of step controls. For $N\in\nnn$, $t_j:=jT/N$, $h:=T/N$ and $x_0, \dots, x_{N-1}$ in a von Neumann algebra, the \emph{delayed interpolation} is
\begin{equation}\label{eq:delayedinterp}
	s_t:=x_0\quad\text{for $t\in[0, t_1]$},\qquad s_t:=x_{j-1}+\frac{t-t_j}{h}(x_j-x_{j-1})\quad\text{for $t\in[t_j, t_{j+1}]$,\, $j\geq 1$}.
\end{equation}

\begin{lem}\label{lem:interptransfer}
    Let $(\cB, \imath, (\cB_t))$ be a filtered extension of $\cA$, and $N\in\nnn$. Let 
    \[
    	\text{$x^{(n)}_j\in(\cA_{t_j})^{I_R}_{sa}$\quad with\quad $\|x^{(n), \ell}_j\|_\infty\leq K$,\quad and\quad $x_j\in(\cB_{t_j})^{I_R}_{sa}$,\quad for $j=0, \dots, N-1$,}
    \]
    and let $s^{(n)}$ and $s$ be their respective delayed interpolations. Suppose that, for every $a_1, \dots, a_l\in\cA$ and every $*$-polynomial $p$,
    \[
    	\lim_{n\to\infty}\tau_\cA\big(p(a_1, \dots, a_l, x^{(n)}_0, \dots, x^{(n)}_{N-1})\big)=\tau_\cB\big(p(\imath(a_1), \dots, \imath(a_l), x_0, \dots, x_{N-1})\big).
    \]
    Then $s^{(n)}\in\cC_K(\cA)$, $s\in\cC_K(\cB)$, and the following hold:
    \begin{enumerate}
        \item $\|s^{(n)}_t-\bgamma\|_2\to\|s_t-\imath(\bgamma)\|_2$ for every $t\in[0, T]$, and $\|\dot{s}^{(n)}\|_{L^2L^2}\to\|\dot{s}\|_{L^2L^2}$,
        \item for every $t\in[0, T]$ and all $a_1, \dots, a_l\in\cA_0$, the families $(a_1, \dots, a_l, X^{s^{(n)}}_t, U^{s^{(n)}}_t)$ converge in law to $(\imath(a_1), \dots, \imath(a_l), X^s_t, U^s_t)$.
    \end{enumerate}
\end{lem}

\begin{proof}
    By Remark~\ref{rem:normlsc}, we have $\|x^\ell_j\|_\infty\leq K$. On $[t_j, t_{j+1}]$, the values of $s$ are convex combinations of $x_{j-1}$ and $x_j$, and are thus in $\cB_{t_j}$. Hence, $s$ is adapted and Lipschitz in $L^2(\cB)^{I_R}$ with $\|s^\ell_t\|_\infty\leq K$. This gives $s\in\cC_K(\cB)$, and in the same way $s^{(n)}\in\cC_K(\cA)$.

	\smallskip
    \textit{(1)} Since the quantity $\|\dot{s}^{(n)}\|_{L^2L^2}^2=\sum_{j\geq1}\|x^{(n)}_j-x^{(n)}_{j-1}\|_2^2/h$ is given by moments, it converges to $\|\dot{s}\|_{L^2L^2}^2$ by assumption. The convergence of $\|s^{(n)}_t-\bgamma\|_2\to\|s_t-\imath(\bgamma)\|_2$ then follows as in Lemma~\ref{lem:steptransfer}(1), since each $s^{(n)}_t$ is a fixed linear combination of the $x^{(n)}_j$.

	\smallskip
    \textit{(2)} By assumption, $(a_1, \dots, a_l, s^{(n)}_{r_1}, \dots, s^{(n)}_{r_m})$ converges to $(\imath(a_1), \dots, \imath(a_l), s_{r_1}, \dots, s_{r_m})$ in law for all $a_1, \dots, a_l\in\cA$ and $r_1, \dots, r_m\in[0, T]$. Define $\cD:=W^*(\imath(\cA)\cup\{s_t: t\in[0, T]\})$, with filtration $\cD_t:=W^*(\imath(\cA_t)\cup\{s_r: r\in[0, t]\})\subseteq\cB_t$. Since the increments of $\imath(B^k)$ after time $t$ are free from $\cB_t\supseteq\cD_t$, we have that $(\cD, \imath, (\cD_t))$ is a filtered extension of $\cA$. By Remark~\ref{rem:inclusionIto} and uniqueness, $U^s$ is the same in $\cD$ and $\cB$.

    By \textit{(1)}, $\sup_{n\in\nnn}\|\dot{s}^{(n)}\|_{L^2L^2}<\infty$. Take any subsequence of $(s^{(n)}, U^{s^{(n)}})$. Then by Lemma~\ref{lem:regclosed}(1), a further subsequence converges in law, in the sense of \eqref{eq:regclosedlaw}, to adapted paths $(s', V')$ in a filtered extension $(\cB', \imath', (\cB'_t))$ of $\cA$, and Lemma~\ref{lem:regclosed}(2) gives $V'=U^{s'}$. Since the families $(\imath(a))_{a\in\cA}\cup(s_t)_{t\in[0, T]}$ and $(\imath'(a))_{a\in\cA}\cup(s'_t)_{t\in[0, T]}$ are both limits in law of $(a)_{a\in\cA}\cup(s^{(n)}_t)_{t\in[0, T]}$, they have the same law. Lemma~\ref{lem:lawcompact}(2) thus gives a trace-preserving inclusion $\jmath:\cD\hookrightarrow\cB'$ with $\jmath\circ\imath=\imath'$ and $\jmath(s)=s'$. It maps the generators of $\cD_t$ into $\cB'_t$, so $(\cB', \jmath, (\cB'_t))$ is a filtered extension of $\cD$. By Remark~\ref{rem:inclusionIto} and uniqueness, we have that $\jmath(U^s)=U^{s'}=V'$. Hence, the joint moments of $(X^{s^{(n)}}_t, U^{s^{(n)}}_t)$ with elements of $\cA_0$ converge to those of $(X^s_t, U^s_t)$ with the corresponding elements of $\imath(\cA_0)$ along the further subsequence. Since every subsequence of $(s^{(n)}, U^{s^{(n)}})$ has such a further subsequence, and the limit moments do not depend on it, they converge along the whole sequence.
\end{proof}

We are now ready to prove Theorem~\ref{thm:genrelaxreg}.

\begin{proof}[Proof of Theorem~\ref{thm:genrelaxreg}]
    \textit{Liminf inequality.} Let $\balpha^{(n)}\in\cC_K(\cA)$ be a minimizing sequence with uniform action bound $\Act_\cA(\balpha^{(n)})\leq M$, and let $c_0\geq 0$ with $\Run, \Fin\geq -c_0$. Then, 
    \[
    	\nu\|\dot{\balpha}^{(n)}\|_{L^2L^2}^2\leq 2(M+c_0(T+1))\quad\Longrightarrow\quad \sup\nolimits_{n\in\nnn}\|\dot{\balpha}^{(n)}\|_{L^2L^2}<\infty.
    \]
    With $U^{(n)}:=U^{\balpha^{(n)}}$, Lemma~\ref{lem:regclosed}(1) then gives, after passing to a subsequence, a filtered extension $(\cB, \imath, (\cB_t))$ of $\cA$ and limits $\balpha$ and $U$ in $\cB$ with $\cB_t=W^*\big(\imath(\cA_t)\cup\{\balpha_r, U_r: r\in[0, t]\}\big)$ for every $t\in[0,T]$. Lemma~\ref{lem:regclosed}(2) then gives $\balpha\in\cC_K(\cB)$ and $U=U^{\balpha}$ in $\cB$. As in the proof of Theorem~\ref{thm:genrelax}, the joint moments of $(X^{\balpha^{(n)}}_t, U^{\balpha^{(n)}}_t)$ with elements $a\in\cA_0$ converge to those of $(X^{\balpha}_t, U^{\balpha}_t)$ with the corresponding $\imath(a)$, for every $t\in[0,T]$, so the $\Run$ and $\Fin$ terms are lower semicontinuous by Fatou's lemma. The terms $\|\balpha^{(n)}_t-\bgamma\|_2^2$ converge to $\|\balpha_t-\imath(\bgamma)\|_2^2$ for every $t\in[0,T]$, by approximating $\bgamma$ in $L^2$ as in the previous proofs. Finally, since the derivative term is lower semicontinuous by Lemma~\ref{lem:regclosed}(2), we conclude that $\Act_\cB(\balpha)\leq\liminf_{n\to\infty}\Act_\cA(\balpha^{(n)})=\Val_\cA(X_0)$.

	\smallskip
    \textit{Recovery sequences.} We show $\Val_\cA(X_0)\leq\Val_\cB(\imath(X_0))$. Let $\bbeta\in\cC_K(\cB)$. Take the uniform partition $t_j:=jT/N$ with mesh $h:=T/N$, and let $\delta:=h^2$. Since $\cB_{t_j}$ is generated by $\imath(\cA_{t_j})$ and the components of $\balpha_r$ and $U_r$, $r\leq t_j$, Kaplansky's density theorem for self-adjoint parts gives
    \[
    	x_j=p_j\big(\imath(a_1), \dots, \imath(a_l), \balpha_{r_1}, U_{r_1}, \dots, \balpha_{r_m}, U_{r_m}\big)
    \]
    with $a_k\in\cA_{t_j}$, $r_k\in[0, t_j]$, and $p_j$ a family of formally self-adjoint $*$-polynomials (cf.\ Section~\ref{sec:laws}), such that $\|x_j^\ell\|_\infty\leq K$ for every $\ell\in I_R$ and $\|x_j-\bbeta_{t_j}\|_2\leq\delta$ in the norm of $L^2(\cB)^{I_R}$. 
    
    Now let $s$ be the delayed interpolation \eqref{eq:delayedinterp} of the $x_j$. Then $s\in\cC_K(\cB)$, since its values are in $\cB_{t_j}$ on each $[t_j, t_{j+1}]$. Moreover, $\sup_{t\in[0,T]}\|s_t-\bbeta_t\|_2\leq C(h^{1/2}+\delta)$, with $C$ depending on $\|\dot{\bbeta}\|_{L^2L^2}$. Setting $b_j^2:=\int_{t_{j-1}}^{t_j}\|\dot{\bbeta}_r\|_2^2\,\dd r$, we have that $\|\bbeta_{t_j}-\bbeta_{t_{j-1}}\|_2\leq h^{1/2}b_j$ by the Cauchy--Schwarz inequality, and $\sum_jb_j^2\leq\|\dot{\bbeta}\|_{L^2L^2}^2$. Hence,
    \[
    	\|\dot{s}\|_{L^2L^2}^2=\sum_{j\geq1}\frac{\|x_j-x_{j-1}\|_2^2}{h}\leq\sum_{j\geq 1}\frac{\big(h^{1/2}b_j+2\delta\big)^2}{h}\leq\|\dot{\bbeta}\|_{L^2L^2}^2+4T^{1/2}h\,\|\dot{\bbeta}\|_{L^2L^2}+4Th^2,
    \]
    where we used the fact that $\sum_jb_j\leq N^{1/2}\|\dot{\bbeta}\|_{L^2L^2}$, $N=T/h$ and $\delta=h^2$. Consequently,
    \[
    	\|\dot{s}\|_{L^2L^2}^2\leq\|\dot{\bbeta}\|_{L^2L^2}^2+o(1)\qquad\text{as $h\to0$.}
    \]
    By the stability estimate of Corollary~\ref{cor:controlledstability} and the continuity and boundedness of $\Run$ and $\Fin$ on bounded sets, we deduce $\Act_\cB(s)\leq\Act_\cB(\bbeta)+ o(1)$ for $h\to 0$.

    Next, we lift $s$ to $\cA$ and make use of Lemma~\ref{lem:interptransfer}. Let 
    \[
    	q^{(n)}_j:=p_j\big(a_1, \dots, a_l, \balpha^{(n)}_{r_1}, U^{(n)}_{r_1}, \dots, \balpha^{(n)}_{r_m}, U^{(n)}_{r_m}\big)\in(\cA_{t_j})^{I_R}_{sa}.
    \]
    By \eqref{eq:regclosedlaw} for the minimizing sequence, the $q^{(n)}_j$ converge in law to the $x_j$, jointly in $j$ and with elements of $\cA$. They are bounded in operator norm by some $K'\geq K$ uniformly in $n\in\nnn$, but not necessarily by $K$, since operator norms are only lower semicontinuous under convergence in law (cf.\ Remark~\ref{rem:normlsc}). We therefore consider the truncation $x^{(n)}_j:=\varphi_K(q^{(n)}_j)$ componentwise, with the cutoff $\varphi_K(\lambda):=\max\{-K, \min\{\lambda, K\}\}$. By construction, $x^{(n)}_j\in(\cA_{t_j})^{I_R}_{sa}$ with $\|x^{(n), \ell}_j\|_\infty\leq K$. Since the function $y\mapsto\varphi_K(\frac12(y+y^*))$ of one variable lies in $\mathcal{F}_{K'}$ by Remark~\ref{rem:nccont}, and $\varphi_K(x_j)=x_j$, Corollary~\ref{cor:lawfunc} then shows that the $x^{(n)}_j$ still converge in law to the $x_j$, jointly with elements of $\cA$. Hence, Lemma~\ref{lem:interptransfer} applies to the delayed interpolations $s^{(n)}$ of the $x^{(n)}_j$, thereby giving $s^{(n)}\in\cC_K(\cA)$, the convergence of the control terms, and the convergence of the joint moments of $(X^{s^{(n)}}_t, U^{s^{(n)}}_t)$ with elements of $\cA_0$ for every $t\in[0,T]$. Since $\Run$ and $\Fin$ are continuous costs relative to $\cA_0$ and bounded on bounded sets, dominated convergence gives $\Act_\cA(s^{(n)})\to\Act_\cB(s)$. Consequently, we find
    \[
    	\Val_\cA(X_0)\leq\Act_\cB(s)\leq\Act_\cB(\bbeta)+o(1)\quad\text{as $h\to0$,}
    \]
    and so $\Val_\cA(X_0)\leq\Val_\cB(\imath(X_0))$.
    
    \smallskip
    Together with the \textit{liminf inequality}, we obtain $\Val_\cB(\imath(X_0))\leq\Act_\cB(\balpha)\leq\Val_\cA(X_0)\leq\Val_\cB(\imath(X_0))$. Hence, $\Val_\cA(X_0)=\Val_\cB(\imath(X_0))$, and $\balpha$ attains $\Val_\cB(\imath(X_0))$.
\end{proof}

\begin{rem}
    The regularization $\nu\|\dot{\balpha}\|_{L^2L^2}^2$ prevents oscillations in time, and the bound $K$ prevents concentration in the spectrum. Without the bound, the quadratic terms in $\mathsf{G}^{\kappa\balpha}$ need not pass to the limit even for controls that are constant in time. With both, the controls themselves converge in law, and no change of variables is needed. For ambient noise alone, neither of these assumptions is needed (cf.\ Theorem~\ref{thm:genrelax}).
\end{rem}

\subsection{A dichotomy for relaxed minimizers}\label{sec:unrelaxedmin}

Theorem~\ref{thm:genrelax} only gives minimizers in a relaxed von Neumann algebra $\cB$. We now show that, without noise and for smooth state-dependent costs $\Run$, such a minimizer either lies in $\cA$ at all times or at no time. Throughout this subsection, $I_A=\emptyset$ and $\sigma^0=0$, so that $\cA_0=\cA$, the drift is the control alone, and all controls $\alpha\in L^2([0, T], L^2(\cB)_{sa}^d)$ are admissible, without measurability constraints. This fits Theorem~\ref{thm:genrelax}: without noise, its proof also works with the constant filtrations $\cA_t=\cA$ and $\cB_t=\cB$. Indeed, the liminf inequality is unchanged, and in the recovery step the polynomials $p_j$ may involve $R_r$ at all times $r\in[0, T]$, as in Proposition~\ref{prop:geodrelax}. So the relaxed minimizers of Theorem~\ref{thm:genrelax} are minimizers in the sense of Proposition~\ref{prop:iffstayrelax} below. 

\medskip
As in Section~\ref{sec:noiselesscase}, we write $X^\alpha:=X^{\alpha, X_0}$ for the given initial value $X_0$.

\begin{prop}\label{prop:iffstayrelax}
    Let $\gamma\in\cA_{sa}^d$, $X_0\in\cA_{sa}^d$, and let $\Run=\Run(X)$ and $\Fin$ be costs relative to $\cA$. Let $(\cB, \imath)$ be an extension of $\cA$, and assume that $\Run_\cA$ and $\Run_\cB$ extend to continuously Fr\'echet differentiable functions on $L^2(\cA)_{sa}^d$ and $L^2(\cB)_{sa}^d$ such that
    \begin{enumerate}
        \item $\nabla\Run_\cB$ is $L$-Lipschitz on $L^2(\cB)_{sa}^d$ and $\|\nabla\Run_\cB(x)\|_\infty\leq C$ for $x\in\cB_{sa}^d$ with $\|x\|_\infty=\|X_0\|_\infty$,
        \item $\nabla\Run_\cB(\imath(x))=\imath(\nabla\Run_\cA(x))$ for all $x\in\cA_{sa}^d$.
    \end{enumerate}
    Let $\hat{\alpha}\in L^2([0, T], L^2(\cB)_{sa}^d)$ minimize
    \[
    	\Act_\cB(\alpha) := \int_0^T\biggl(\Run_\cB(X^\alpha_t)+\frac12\|\alpha_t-\imath(\gamma)\|_{L^2(\cB)^d}^2\biggr)\dd t + \Fin_\cB(X^\alpha_T, U^\alpha_T),
    \]
    where $U^\alpha$ and $X^\alpha$ are the solutions in $\cB$ with $X^\alpha_0=\imath(X_0)$. Assume that $\Act_\cB(\hat{\alpha})<\infty$, and write $X:=X^{\hat{\alpha}}$. Then $\hat{\alpha}$ has a representative in $C([0, T], L^2(\cB)_{sa}^d)$, and for this representative, the set of times 
    \[
    	\Big\{t\in[0, T]: X_t\in\imath(\cA^d)\;\;\text{and}\;\;\hat{\alpha}_t\in\imath(L^2(\cA)^d)\Big\}\quad\text{is either all of $[0, T]$ or empty.}
    \]
\end{prop}

\begin{rem}
Condition (2) is a compatibility condition of the gradients with the inclusion $\imath$. By invariance, $\Run_\cB\circ\imath=\Run_\cA$, so $\imath(\nabla\Run_\cA(x))$ is the conditional expectation of $\nabla\Run_\cB(\imath(x))$ onto $\imath(L^2(\cA))$. Hence, (2) holds whenever $\nabla\Run_\cB(y)\in L^2(W^*(y, \imath(\cA)))^d$ for all $y\in\cB_{sa}^d$, where $W^*(y, \imath(\cA))$ is generated by the components of $y$ and $\imath(\cA)$. In fact, if $\Run$ is tracial, i.e., it depends only on the law of the input as defined in \cite{Jekelcoupleings}, and if $\Run_{\cA}: L^2(\cA)^d_{sa}\rightarrow\rrr$ is continuously Fr\'echet differentiable for every $\cA$ in every isomorphism class of $\www$, then condition (2) is guaranteed. The proof of this remark is slightly outside the scope of this paper and can be found in the Ph.D. dissertation of the first author.
\end{rem}

\begin{proof}[Proof of Proposition~\ref{prop:iffstayrelax}]
    \textit{Continuity of $\hat{\alpha}$.} By (1), $\|\nabla\Run_\cB(x)\|_{L^2(\cB)^d}\leq\|\nabla\Run_\cB(0)\|_{L^2(\cB)^d}+L\|x\|_{L^2(\cB)^d}$, so $\nabla\Run_\cB$ is bounded on bounded sets. The $d$ states are decoupled, so $\hat{\alpha}^{(\ind)}$ minimizes the single-state problem in which the other components of the control are fixed. Lemma~\ref{lem:EulerLag}(1), applied to this problem for each $\ind$, gives a representative of $\hat{\alpha}$ in $C([0, T], L^1(\cB)^d)$ with
    \begin{equation}\label{eq:iffstayEL}
        \hat{\alpha}_t-\hat{\alpha}_s=-\int_s^t\Big(i[\imath(\gamma), \hat{\alpha}_r]+i[X_r, \nabla\Run_\cB(X_r)]\Big)\dd r\qquad \text{for all $0\le s<t\le T$,}
    \end{equation}
    where $\nabla\Run_\cB(X_r)\in L^2(\cB)_{sa}^d$ and the commutators are componentwise. Since $\gamma$ is bounded and $\|[X_r, \nabla\Run_\cB(X_r)]^{(\ind)}\|_2\leq 2C\|X_0\|_\infty$ for each $\ind$, the integrand lies in $L^1([0, T], L^2(\cB)^d)$. Hence, $\hat{\alpha}$ has a representative in $C([0, T], L^2(\cB)_{sa}^d)$.

	\smallskip
    \textit{A fixed-point formulation.} We show that if the set in the statement contains some $t_*$, then it is all of $[0, T]$. Fix such a $t_*$. Let $\mathcal{X}:=C([0, T], L^2(\cB)_{sa}^d)$ with the supremum norm (in time). For $\beta\in\mathcal{X}$, let $V^\beta$ be the unitary solution of
    \[
    	V^\beta_r=\un_\cB -\int_{t_*}^r i\beta_uV^\beta_u\,\dd u,\qquad r\in[0, T],
    \]
    given by Corollary~\ref{cor:noiselessunitary} on $[t_*, T]$, and on $[0, t_*]$ after reversing time. Now define $Y^\beta_r:=V^\beta_rX_{t_*}(V^\beta_r)^*$, which satisfies $\|Y^\beta_r\|_\infty=\|X_0\|_\infty$, and define
    \[
    	\Phi(\beta)_r:=\hat{\alpha}_{t_*}-\int_{t_*}^r\Big(i[\imath(\gamma), \beta_u]+i[Y^\beta_u, \nabla\Run_\cB(Y^\beta_u)]\Big)\dd u.
    \]
    By uniqueness, $V^{\hat{\alpha}}_r=U^{\hat{\alpha}}_r(U^{\hat{\alpha}}_{t_*})^*$, so $Y^{\hat{\alpha}}=X$.

	\smallskip
    \textit{$\Phi$ has a unique fixed point.} For any $\beta\in\mathcal{X}$, the path $Y^\beta$ is continuous in $L^2(\cB)^d$, and so is the integrand of $\Phi(\beta)$ by (1). Hence, $\Phi(\beta)\in\mathcal{X}$. For $\kappa>0$, we equip $\mathcal{X}$ with the equivalent norm
    \[
    	\|\beta\|_\kappa:=\sup\nolimits_{r\in[0, T], 1\leq \ind \leq d}e^{-\kappa|r-t_*|}\|\beta_r^{(\ind)}\|_2,
    \]
    so that $\|\beta_u-\beta'_u\|_{L^2(\cB)^d}\leq \sqrt{d}\max_{1\leq \ind \leq d}\|\beta_u^{(\ind)}-\beta'^{(\ind)}_u\|_2\leq \sqrt{d}e^{\kappa|u-t_*|}\|\beta-\beta'\|_\kappa$ for $\beta, \beta'\in\mathcal{X}$ and $u\in[0, T]$. Since 
    \[
    	\biggl|\int_{t_*}^re^{\kappa|u-t_*|}\,\dd u\biggr|\leq \frac{1}{\kappa}e^{\kappa|r-t_*|},
    \]
    Corollary~\ref{cor:noiselessunitary}(3), applied on $[t_*, T]$ and on $[0, t_*]$ after reversing time, gives
    \begin{align*}
    	\|Y^\beta_r-Y^{\beta'}_r\|_{L^2(\cB)^d} &\leq 2\|X_0\|_\infty\|V^\beta_r-V^{\beta'}_r\|_{L^2(\cB)^d} \\
    	&\leq 2\|X_0\|_\infty\biggl|\int_{t_*}^r\|\beta_u-\beta'_u\|_{L^2(\cB)^d}\,\dd u\biggr|\leq\frac{2\sqrt{d}\|X_0\|_\infty}{\kappa}e^{\kappa|r-t_*|}\|\beta-\beta'\|_\kappa.
    \end{align*}
    Writing the difference of the commutators as $[Y^\beta_r-Y^{\beta'}_r, \nabla\Run_\cB(Y^\beta_r)]+[Y^{\beta'}_r, \nabla\Run_\cB(Y^\beta_r)-\nabla\Run_\cB(Y^{\beta'}_r)]$
    we can estimate
    \[
    	\|[Y^\beta_r,\nabla\Run_\cB(Y^\beta_r)] - [Y^{\beta'}_r,\nabla\Run_\cB(Y^{\beta'}_r)]\|_{L^2(\cB)^d} \le 2(C+L\|X_0\|_\infty)\|Y^\beta_r-Y^{\beta'}_r\|_{L^2(\cB)^d},
    \]
    where we used $\|Y^\beta_r\|_\infty=\|Y^{\beta'}_r\|_\infty=\|X_0\|_\infty$. Together with $\|[\imath(\gamma), \beta_r-\beta'_r]^{(\ind)}\|_2\leq 2\|\gamma\|_\infty\|\beta^{(\ind)}_r-\beta'^{(\ind)}_r\|_2$ for each $\ind$, we obtain the estimate
    \[
    	\|\Phi(\beta)-\Phi(\beta')\|_\kappa\leq\biggl(\frac{2\|\gamma\|_\infty}{\kappa}+\frac{C'}{\kappa^2}\biggr)\|\beta-\beta'\|_\kappa,
    \]
    with constant $C':=4\sqrt{d}\|X_0\|_\infty(C+L\|X_0\|_\infty)$.

    For $\kappa$ sufficiently large, $\Phi$ becomes a contraction on $(\mathcal{X}, \|\cdot\|_\kappa)$. The Banach fixed point theorem then implies that $\Phi$ has a unique fixed point, and $\Phi^n(\beta)$ converges to it for every $\beta\in\mathcal{X}$. By \eqref{eq:iffstayEL}, applied to the pair $\{t_*, r\}$ for each $r\in[0, T]$, and $Y^{\hat{\alpha}}=X$, we have $\Phi(\hat{\alpha})=\hat{\alpha}$, and so this fixed point is $\hat{\alpha}$.

	\smallskip
    \textit{Conclusion.} The subspace $\mathcal{X}_\cA:=C([0, T], \imath(L^2(\cA)^d)_{sa})$ of $\mathcal{X}$ is closed, and $\Phi$ maps it into itself. Indeed, let $\beta=\imath\circ\beta'\in\mathcal{X}_\cA$. Since $\imath$ commutes with Bochner integrals, $\imath(V^{\beta'})$ solves the equation for $V^\beta$, so $V^\beta_r=\imath(V^{\beta'}_r)\in\imath(\cA^d)$ by uniqueness. As $X_{t_*}\in\imath(\cA^d)$, also $Y^\beta_r\in\imath(\cA^d)_{sa}$, and then $\nabla\Run_\cB(Y^\beta_r)\in\imath(L^2(\cA)^d)$ by (2). So the integrand of $\Phi(\beta)$ takes values in $\imath(L^2(\cA)^d)$, and so does $\Phi(\beta)$, since $\hat{\alpha}_{t_*}\in\imath(L^2(\cA)^d)$. Starting from the constant path $\hat{\alpha}_{t_*}\in\mathcal{X}_\cA$, the iterates of $\Phi$ stay in $\mathcal{X}_\cA$ and converge to $\hat{\alpha}$. Hence, $\hat{\alpha}\in\mathcal{X}_\cA$, that is, $\hat{\alpha}_t\in\imath(L^2(\cA)^d)$ for all $t\in[0, T]$. Moreover, $V^{\hat{\alpha}}_t\in\imath(\cA^d)$, so $X_t=V^{\hat{\alpha}}_tX_{t_*}(V^{\hat{\alpha}}_t)^*\in\imath(\cA^d)$ for all $t\in[0, T]$, which implies that the set is all of $[0, T]$.
\end{proof}

\section{The necessity of relaxation: an example}\label{sec:relaxnecissary}

In this section, we exhibit a problem whose infimum is attained only in the relaxation (Proposition~\ref{prop:counterexampletoinfacheived} and Corollary~\ref{cor:counterexamplerelaxed}). Such an example needs an infinite-dimensional algebra. Indeed, without noise and for finite-dimensional $\cA$, a minimizer exists in $\cA$ itself. To see this, note that the paths $U^\alpha$ with bounded energy are equicontinuous with values in the compact unitary group of $\cA$, so the Arzel\`a--Ascoli theorem applies, and the energy is weakly lower semicontinuous.

For this reason, we take $\cA$ to be the hyperfinite II$_1$ factor, denoted by $\mathcal{R}$, which is one of the best-behaved infinite-dimensional von Neumann algebras. We consider the noiseless problem of Section~\ref{sec:unrelaxedmin} with $d=1$, $T=1$, $\gamma=0$, $\Run\equiv 0$, initial value $X_0=Y_1$, and final cost $\Fin(X)=\|X-Y_2\|_2$, where $Y_1$, $Y_2\in\mathcal{R}_{sa}$, constructed below, have the same law but are not unitarily conjugate in $\mathcal{R}$. As before, we set $X^\alpha:=X^{\alpha, Y_1}$. 

\smallskip
\textit{The construction.} We write $\mathcal{R}=\overline{\bigotimes_{k=0}^{\infty}\mmm_2(\ccc)}$ with the product of the normalized traces, and $\mathcal{M}_n\subseteq\mathcal{R}$ for the copy of $\bigotimes_{k=0}^{n}\mmm_2(\ccc)$ acting on the first $n+1$ tensor factors. The union $\bigcup_n\mathcal{M}_n$ is $\|\cdot\|_2$-dense in $\mathcal{R}$. Let $e_0:=\mathrm{diag}(1, 0)$ and $e_1:=\mathrm{diag}(0, 1)$. Let $\varphi:=\prod_{k=1}^\infty(1-2^{-k})$, which lies in $(0, 1)$ since $\sum_k2^{-k}<\infty$, and let $c:=10/\varphi$. Define
\[
	A_0:=\mathrm{diag}(c, -c),\qquad A_k:=\mathrm{diag}(1, 1-2^{-k}),\quad k\geq 1,
\]
and let $B_k:=SA_kS$ be $A_k$ with its diagonal entries swapped, where $S:=\begin{pmatrix}0&1\\1&0\end{pmatrix}$. We set
\begin{equation}\label{eq:defofcounterexample}
	Y_{1, n}:=A_0\otimes A_1\otimes\cdots\otimes A_n\otimes\un\otimes\cdots,\qquad Y_{2, n}:=B_0\otimes B_1\otimes\cdots\otimes B_n\otimes\un\otimes\cdots,
\end{equation}
and $Y_j:=\lim_{n\to\infty}Y_{j, n}$ for $j=1, 2$. The limits exist in operator norm, since $\|A_k\|_\infty=\|B_k\|_\infty=1$ for $k\geq 1$, and hence $\|Y_{j, n}-Y_{j, n-1}\|_\infty\leq c\,\|A_n-\un\|_\infty=c\,2^{-n}$.

\smallskip
\textit{The diagonal picture.} Let $\Omega:=\{0, 1\}^{\{0, 1, 2, \ldots\}}$ be the space of infinite words $\omega=(\omega_0, \omega_1, \ldots)$ with the uniform product measure $\nu$, and let $\overline{\omega}:=(1-\omega_0, 1-\omega_1, \ldots)$. The map $\omega\mapsto\overline{\omega}$ preserves $\nu$. For a finite word $w=(w_0, \ldots, w_n)\in\{0, 1\}^{n+1}$, let $\overline{w}:=(1-w_0, \ldots, 1-w_n)$, let $C_w:=\{\omega\in\Omega:\omega_k=w_k\text{ for }k\leq n\}$, and let
\[
	P_w:=e_{w_0}\otimes\cdots\otimes e_{w_n}\otimes\un\otimes\cdots\in\mathcal{M}_n.
\]
Let $\cD\subseteq\mathcal{R}$ be the von Neumann subalgebra generated by all $P_w$, i.e., the diagonal subalgebra. Since $\tau(P_w)=2^{-(n+1)}=\nu(C_w)$, the assignment $P_w\mapsto\id_{C_w}$ extends to a trace-preserving $*$-isomorphism $\cD\cong L^\infty(\Omega, \nu)$, where $L^\infty(\Omega, \nu)$ carries the trace $g\mapsto\int g\,\dd\nu$. Under this isomorphism, $Y_{1, n}$ is the function $\omega\mapsto c\,(-1)^{\omega_0}\prod_{k=1}^{n}(1-2^{-k})^{\omega_k}$, and by uniform convergence, we get
\begin{equation}\label{eq:counterexamplediag}
	Y_1=f, \qquad Y_2=f(\,\overline{\,\cdot\,}\,),\qquad\text{where } f(\omega):= c\,(-1)^{\omega_0}\prod_{k\geq 1}(1-2^{-k})^{\omega_k}.
\end{equation}
For $Y_2$, we used that $B_0=\mathrm{diag}(-c, c)$ and $B_k=\mathrm{diag}(1-2^{-k}, 1)$. Thus, $Y_2$ is $Y_1$ with every letter flipped, and Lemma~\ref{lem:counterexampleintialdefproof} below shows that no unitary in $\mathcal{R}$ implements this flip.

\begin{lem}\label{lem:counterexampleintialdefproof}
	$Y_1$ and $Y_2$ have the same law, but there is no unitary $U\in\mathcal{R}$ with $UY_1U^*=Y_2$.
\end{lem}

\begin{proof}
	We use the representation \eqref{eq:counterexamplediag}. Since $\omega\mapsto\overline{\omega}$ preserves $\nu$, we have that
	\[
		\tau(g(Y_2))=\int g(f(\overline{\omega}))\,\dd\nu(\omega)=\int g(f(\omega))\,\dd\nu(\omega)=\tau(g(Y_1))
	\]
	for every bounded Borel function $g$ on $\rrr$. Hence, $Y_1$ and $Y_2$ have the same law.

	Let $n\geq 0$ and $\varphi_n:=\prod_{k>n}(1-2^{-k})$. For $w\in\{0, 1\}^{n+1}$, let $\pi_w:=\prod_{k=1}^n(1-2^{-k})^{w_k}$, and let
	\[
		J_w:=\bigl\{c\,(-1)^{w_0}\pi_w\,x\,:\,\varphi_n\leq x\leq 1\bigr\}.
	\]
	Then, $f(C_w)\subseteq J_w$, and we claim that the intervals $J_w$, $w\in\{0, 1\}^{n+1}$, are pairwise disjoint. Indeed, let $w\neq w'$. If $w_0\neq w'_0$, then $J_w$ and $J_{w'}$ lie on opposite sides of $0$. Otherwise, let $m\geq 1$ be the first index with $w_m\neq w'_m$, say $w_m=0$ and $w'_m=1$, and let $\pi:=\prod_{k=1}^{m-1}(1-2^{-k})^{w_k}$ be the common part of $\pi_w$ and $\pi_{w'}$. Then
	\[
		\min|J_w|\geq c\,\pi\prod_{k>m}\bigl(1-2^{-k}\bigr)>c\,\pi\bigl(1-2^{-m}\bigr)\geq\max|J_{w'}|,
	\]
	where the strict inequality holds since
	\[
		\prod_{k>m}\bigl(1-2^{-k}\bigr)>1-\sum_{k>m}2^{-k}=1-2^{-m},
	\]
	thus proving the claim.
	
	Since the cylinders $C_w$, $w\in\{0, 1\}^{n+1}$, partition $\Omega$, the claim gives $f^{-1}(J_w)=C_w$, and hence $\{\omega:f(\overline{\omega})\in J_w\}=C_{\overline{w}}$. By \eqref{eq:counterexamplediag}, this means that $\id_{J_w}(Y_1)=P_w$ and $\id_{J_w}(Y_2)=P_{\overline{w}}$.

	Now suppose $U\in\mathcal{R}$ is unitary with $UY_1U^*=Y_2$. Then $U\id_{J_w}(Y_1)U^*=\id_{J_w}(Y_2)$, i.e., $UP_w=P_{\overline{w}}U$ for all finite words $w$. Let $n\geq 1$ and $y\in\mathcal{M}_{n-1}$. For $w\in\{0, 1\}^{n+1}$, the projections $P_w$ and $P_{\overline{w}}$ differ in the tensor factor with index $n$, where $y$ acts trivially, so $P_w\,y^*P_{\overline{w}}=0$. Hence,
	\[
		\tau(y^*U)=\sum_{w\in\{0, 1\}^{n+1}}\tau(y^*UP_w)=\sum_{w\in\{0, 1\}^{n+1}}\tau(y^*P_{\overline{w}}UP_w)=\sum_{w\in\{0, 1\}^{n+1}}\tau(P_wy^*P_{\overline{w}}U)=0.
	\]
	Thus, $U$ is orthogonal to the dense subspace $\bigcup_n\mathcal{M}_n$ of $L^2(\mathcal{R})$, and hence $U=0$, a contradiction.\footnote{This argument was inspired by a \href{https://mathoverflow.net/questions/115875/which-von-neumann-algebras-have-inner-permutation-of-tensor-factors}{MathOverflow answer} by Jesse Peterson.}
\end{proof}

\begin{prop}\label{prop:counterexampletoinfacheived}
	Let $Y_1, Y_2\in\mathcal{R}$ be as in \eqref{eq:defofcounterexample}, and $X_0=Y_1$. Then
	\begin{equation*}
		\Val_\mathcal{R}(Y_1):=\inf\biggl\{\frac12\int_0^1\|\alpha_t\|_2^2\,\dd t+\|X^\alpha_1-Y_2\|_2: \alpha\in L^2([0, 1], L^2(\mathcal{R})_{sa})\biggr\} = \frac{\pi^2}{8},
	\end{equation*}
	and the infimum is not attained in $\mathcal{R}$.
\end{prop}

Since the final cost is $\|\cdot\|_2$ rather than its square, a minimizer would make the final cost vanish, as in the classical problem $\dot{X}_t=\alpha_t$ with cost $\frac12\|\alpha\|_{L^2}^2+|X_1-y|$, whose minimizer hits $y$ whenever $|X_0-y|\leq 1$, since the unsquared final cost has slope $1$ at $y$. Here, $Y_1$ can be steered arbitrarily close to $Y_2$ at cost $\pi^2/8$, but never onto $Y_2$. The following two lemmas and their corollary show that coming close to $Y_2$ cannot be done more cheaply.

\begin{lem}\label{ref:cheapunitaryswapproj}
	Let $(\cA, \tau)$ be a tracial von Neumann algebra, let $P\in\cA$ be a projection, and let $U\in\cA$ be a unitary with $UPU^*=\un-P$. If $A\in L^2(\cA)_{sa}$ satisfies $e^{iA}=U$, then $\|A\|_2\geq \pi/2$.
\end{lem}
\begin{proof}
	The symmetry $Z:=2P-\un$ is self-adjoint and unitary, with $UZU^*=-Z$ and $Z^*UZ=ZUZ^*=-U$. Hence, $U$ and $-U$ have the same spectral measure $\mu_U$ on the unit circle, i.e., $\mu_U$ is invariant under $z\mapsto -z$. Recall the principal argument $\arg:S^1\to(-\pi, \pi]$ from Section~\ref{sec:geodexist}. If $z=e^{i\theta}$ with $\theta\in(-\pi, \pi]$, then $\arg(-z)=\theta\mp\pi$. So $|\arg(z)-\arg(-z)|=\pi$, and 
	\[
		|\arg(z)|^2+|\arg(-z)|^2\geq\frac12|\arg(z)-\arg(-z)|^2=\frac{\pi^2}{2}.
	\]
	By Lemma~\ref{lem:periodunitary}(1), applied to $\arg(U)$ and $A$, we find
	\[
		\|A\|_2^2\geq\|\arg(U)\|_2^2=\int|\arg(z)|^2\,\mu_U(\dd z)=\frac12\int\Bigl(|\arg(z)|^2+|\arg(-z)|^2\Bigr)\,\mu_U(\dd z)\geq\frac{\pi^2}{4}.\qedhere
	\]
\end{proof}

\begin{lem}\label{lem:closeprojeintunitbound}
	Let $P, Q$ be projections of equal trace in a II$_1$ factor $(\cA, \tau)$. Then, there is a unitary $V\in\cA$ with $VPV^*=Q$ and $\|V-\un\|_2\leq 2\|P-Q\|_2$.
\end{lem}
\begin{proof}
	Let $X:=QP+(\un-Q)(\un-P)$. Then
	\[
		\un-X=Q(\un-P)+(\un-Q)P,\qquad P-Q=(\un-Q)P-Q(\un-P),
	\]
	where in both cases the two terms on the right-hand side have orthogonal ranges, so $\|\un-X\|_2=\|P-Q\|_2$. Moreover, $X^*X=PQP+(\un-P)(\un-Q)(\un-P)$ satisfies $0\leq X^*X\leq\un$ and
	\begin{align*}
		\|\un-X^*X\|_2^2 &= \|P(\un-Q)P\|_2^2+\|(\un-P)Q(\un-P)\|_2^2\\
		&\leq\|(\un-Q)P\|_2^2+\|Q(\un-P)\|_2^2=\|P-Q\|_2^2.
	\end{align*}
	Since $0\leq 1-\sqrt{s}\leq 1-s$ for $s\in[0, 1]$, we get $\|\un-|X|\|_2\leq\|P-Q\|_2$ from the previous estimate.

	It remains to find a unitary $V\in\cA$ with $VPV^*=Q$ and $V|X|=X$, since then
	\[
		\|V-\un\|_2\leq\|V-V|X|\|_2+\|X-\un\|_2=\|\un-|X|\|_2+\|X-\un\|_2\leq 2\|P-Q\|_2.
	\]
	Since $\tau(P)=\tau(Q)$ and $\tau(\un-P)=\tau(\un-Q)$, Remark~\ref{rem:finite} gives partial isometries $W, W'\in\cA$ such that $W^*W=P$, $WW^*=Q$, $W'^*W'=\un-P$ and $W'W'^*=\un-Q$. Consequently, $V_0:=W+W'$ is a unitary with $V_0PV_0^*=Q$. Moreover, since $XP=QX$, the element $Z:=V_0^*X$ commutes with $P$. 
	Since $\tau$ restricts to a trace on the von Neumann algebra $\{P\}'\cap\cA$, Remark~\ref{rem:finite} gives a unitary $V_1\in\{P\}'\cap\cA$ with $Z=V_1|Z|$. Since $|Z|=|X|$, the unitary $V:=V_0V_1$ satisfies $V|X|=V_0Z=X$, and since $V_1$ commutes with $P$, also $VPV^*=V_0PV_0^*=Q$.
\end{proof}

\begin{cor}\label{cor:quantcontrolforexample}
	Let $\cA\in\www$ be a II$_1$ factor and $P\in\cA$ be a projection with $\tau(P)=\frac12$, let $\alpha\in L^2([0, 1], L^2(\cA)_{sa})$, and let $U:=U^\alpha_1$. Then, with $\Delta:=\|UPU^*-(\un-P)\|_2$, one obtains
	\[
		\int_0^1\|\alpha_t\|_2^2\,\dd t\geq\frac{\pi^2}{4}-\pi^2\Delta.
	\]
\end{cor}
\begin{proof}
	Since $\tau(UPU^*)=\tau(\un-P)$, Lemma~\ref{lem:closeprojeintunitbound}, applied to $UPU^*$ and $\un-P$, gives a unitary $V$ with $(VU)P(VU)^*=\un-P$ and $\|V-\un\|_2\leq 2\Delta$. Lemma~\ref{ref:cheapunitaryswapproj}, applied to $VU$ and $\arg(VU)$, then gives $\mathrm{dist}(\un, VU)\geq\frac{\pi}{2}$, with $\mathrm{dist}$ as in Corollary~\ref{cor:geoddist}. Hence, by Corollary~\ref{cor:geoddist}, we obtain
	\begin{align*}
		\|\alpha\|_{L^2L^2} &\geq \mathrm{dist}(\un, U)\geq \mathrm{dist}(\un, VU)-\mathrm{dist}(U, VU) \\
		&\geq\frac{\pi}{2}-\frac{\pi}{2}\|VU-U\|_2=\frac{\pi}{2}-\frac{\pi}{2}\|V-\un\|_2\geq\frac{\pi}{2}-\pi\Delta.
	\end{align*}
	If $\Delta\leq\frac12$, squaring gives
	\[
		\|\alpha\|_{L^2L^2}^2\geq\frac{\pi^2}{4}-\pi^2\Delta+\pi^2\Delta^2\geq\frac{\pi^2}{4}-\pi^2\Delta,
	\]
	while if $\Delta>\frac12$, the claim is trivial.
\end{proof}

\begin{proof}[Proof of Proposition~\ref{prop:counterexampletoinfacheived}]
	\textit{Upper bound.} Let $J:=\begin{pmatrix}0&1\\-1&0\end{pmatrix}$, and for $n\in\nnn$, let
	\[
		U^{(n)}:=J\otimes S^{\otimes n}\otimes\un\otimes\cdots\in\mathcal{M}_n.
	\]
	Conjugation by $J$ or by $S$ swaps the diagonal entries of a diagonal matrix in $\mmm_2(\ccc)$, so $U^{(n)}$ conjugates $Y_{1, n}$ to $Y_{2, n}$. Moreover, $J^2=-\un$ and $S^2=\un$, so $(U^{(n)})^2=-\un$. Hence, $(U^{(n)})^*=-U^{(n)}$, and $W_n:=iU^{(n)}$ is a self-adjoint unitary. In particular, $\beta_n:=\frac{\pi}{2}W_n$ satisfies $\|\beta_n\|_2^2=\pi^2/4$ and
	\[
		e^{-i\beta_n}=\cos(\tfrac{\pi}{2})\un-i\sin(\tfrac{\pi}{2})W_n=U^{(n)}.
	\] The constant control $\alpha^{(n)}_t:=\beta_n$ has cost $\frac12\|\beta_n\|_2^2=\frac{\pi^2}{8}$ and $U^{\alpha^{(n)}}_1=U^{(n)}$, so
	\[
		\|X^{\alpha^{(n)}}_1-Y_2\|_2=\|U^{(n)}Y_1(U^{(n)})^*-Y_2\|_2\leq\|Y_1-Y_{1, n}\|_\infty+\|Y_2-Y_{2, n}\|_\infty\xrightarrow[n\to\infty]{}0.
	\]
	Hence, $\Val_\mathcal{R}(Y_1)\leq \pi^2/8$.

	\smallskip
	\textit{Lower bound.} Let $\alpha\in L^2([0, 1], L^2(\mathcal{R})_{sa})$ and $U:=U^\alpha_1$, so that $X^\alpha_1=UY_1U^*$. Consider the projection $P:=e_0\otimes\un\otimes\cdots$ with $\tau(P)=\frac12$. By the proof of Lemma~\ref{lem:counterexampleintialdefproof} with $n=0$, the spectrum of $Y_1$ is contained in $[10, c]$ on the range of $P$ and in $[-c, -10]$ on the range of $\un-P$, and the reverse holds for $Y_2$. So the $1$-Lipschitz function $h(x):=\max\{-10, \min\{x, 10\}\}$ satisfies $h(Y_1)=10(2P-\un)$ and $h(Y_2)=10(2(\un-P)-\un)$. By Proposition~\ref{prop:connesmod}(3), we then obtain
	\[
		\|UY_1U^*-Y_2\|_2\geq\|h(UY_1U^*)-h(Y_2)\|_2=20\|UPU^*-(\un-P)\|_2=20\Delta,
	\]
	where $\Delta:=\|UPU^*-(\un-P)\|_2$. Hence, Corollary~\ref{cor:quantcontrolforexample} yields
	\begin{equation}\label{eq:counterexamplelower}
		\frac12\int_0^1\|\alpha_t\|_2^2\,\dd t+\|X^\alpha_1-Y_2\|_2\geq\frac{\pi^2}{8}+\Big(20-\frac{\pi^2}{2}\Big)\Delta\geq\frac{\pi^2}{8},
	\end{equation}
	i.e., $\Val_\mathcal{R}(Y_1)=\pi^2/8$.

	\smallskip
	\textit{The infimum is not attained.} Suppose that $\alpha$ attains the infimum. Then equality holds in \eqref{eq:counterexamplelower}, which forces $\Delta=0$. Moreover, $\frac12\int_0^1\|\alpha_t\|_2^2\,\dd t\geq \pi^2/8$ by Corollary~\ref{cor:quantcontrolforexample}, and so $\|UY_1U^*-Y_2\|_2=0$ must hold, which is in contradiction to Lemma~\ref{lem:counterexampleintialdefproof}.
\end{proof}

By Theorem~\ref{thm:genrelax}, in the form of Section~\ref{sec:unrelaxedmin}, the infimum is attained in a relaxation. Corollary~\ref{cor:counterexamplerelaxed} below shows, via Proposition~\ref{prop:iffstayrelax}, that every relaxed minimizer lies outside $\mathcal{R}$ at all times.

\begin{cor}\label{cor:counterexamplerelaxed}
	There are an extension $(\cB, \imath)$ of $\mathcal{R}$ and a control $\hat{\alpha}\in C([0, 1], L^2(\cB)_{sa})$ that attains $\Val_\cB(\imath(Y_1))=\Val_\mathcal{R}(Y_1) = \pi^2/8$. For every such $\hat{\alpha}$, we have $X^{\hat{\alpha}}_t\notin\imath(\mathcal{R})$ or $\hat{\alpha}_t\notin\imath(L^2(\mathcal{R}))$ for every $t\in[0, 1]$. In particular, $\hat{\alpha}_0\notin\imath(L^2(\mathcal{R}))$.
\end{cor}

\begin{proof}
	The final cost $\Fin(X)=\|X-Y_2\|_2$ is continuous relative to $\mathcal{R}$ and bounded below, so Theorem~\ref{thm:genrelax}, in the form of Section~\ref{sec:unrelaxedmin}, gives $(\cB, \imath)$ and a minimizer $\hat{\alpha}$ with $\Val_\cB(\imath(Y_1))=\Val_\mathcal{R}(Y_1)$. Since $\Run\equiv0$, the assumptions of Proposition~\ref{prop:iffstayrelax} hold, so $\hat{\alpha}$ has a continuous representative, and the set of times $t$ with $X^{\hat{\alpha}}_t\in\imath(\mathcal{R})$ and $\hat{\alpha}_t\in\imath(L^2(\mathcal{R}))$ is either empty or all of $[0, 1]$. Suppose it is all of $[0, 1]$. Then $\alpha:=\imath^{-1}\circ\hat{\alpha}\in C([0, 1], L^2(\mathcal{R})_{sa})$, and by Remark~\ref{rem:inclusionIto} and uniqueness, $X^{\hat{\alpha}}=\imath(X^\alpha)$. As $\imath$ is trace-preserving, $\alpha$ has the same cost as $\hat{\alpha}$, so it attains $\Val_\mathcal{R}(Y_1)$. This contradicts Proposition~\ref{prop:counterexampletoinfacheived}. Since $X^{\hat{\alpha}}_0=\imath(Y_1)\in\imath(\mathcal{R})$, the last claim then follows.
\end{proof}

\begin{rem}
	Although the example is designed to be a counterexample, it has many desirable properties. The running cost is strongly convex, the final cost is convex, and $\mathcal{R}$ is one of the best-behaved infinite-dimensional tracial von Neumann algebras, being a hyperfinite factor. So even convex costs on a hyperfinite factor do not remove the need for the relaxation.
\end{rem}

\section{Connections and further work}\label{sec:furtherdirections}

We outline some motivations for this work, connections to other areas, and open problems. Throughout, the interest lies in infinite-dimensional algebras, since in finite dimensions compactness gives minimizers directly, as explained at the beginning of Section~\ref{sec:relaxnecissary}.

\subsection{Quantum operator simulation}

Two von Neumann algebras model infinite quantum computers. The first is $L^\infty([0, 1], \mmm_{2^n}(\ccc))$ (Example~\ref{ex:minimizersnotcompact} treats $n=1$), which describes a continuum of $n$-qubit computers running simultaneously. Here, the costs need to couple the computers, since otherwise the problem can be solved pointwise in finite dimensions. We are not aware of such problems in the literature. The second is the large-$n$ limit of an $n$-qubit system, i.e., the completion $\cR$ of $\bigotimes_{k=0}^{\infty}\mmm_2(\ccc)$ with respect to the product of the normalized traces. This is the hyperfinite II$_1$ factor \cite{PopaClaire} of Section~\ref{sec:relaxnecissary}. It seems better suited to operator simulation, where fidelity is often measured in the normalized Frobenius norm or other normalized Schatten $p$-norms \cite{rendon2024improved, assi2026beyond, chen2022quantum}. These norms are the restrictions of the norms of $L^p(\cR)$ to $\bigotimes_{k=0}^{n-1}\mmm_2(\ccc)\subseteq\cR$, which we have used throughout.

In this work, the controls range over all of $L^2(\cA)_{sa}$. In operator simulation, however, one asks how to simulate a control $\alpha^1+\alpha^2$ when only $\alpha^1$ or $\alpha^2$ can be applied at a given time \cite{rendon2024improved, assi2026beyond}, or one restricts the controls to linear combinations of fixed Hamiltonians, rather than the algebra they generate \cite{chen2022quantum}. The methods of this work should extend to such restricted classes, provided that the class can be described in terms of laws, so that it makes sense in the relaxation. Constraints expressed by moment identities pass to limits in law. For instance, if each control $\beta^{(n)}_t$ is either $\alpha^1$ or $\alpha^2$, then $(\beta^{(n)}_t-\alpha^1)(\beta^{(n)}_t-\alpha^2)=0$, and the same identity holds for every limit in law. So the limit does not average the two controls.

\subsection{Pulse-based algorithms and quantum noise}

The reference Hamiltonian $\gamma$ in the control cost was inspired by the drift Hamiltonians of pulse-based quantum algorithms \cite{Tsepulsebased, intropulsebased}. The setting of Proposition~\ref{prop:contractmin} mimics a hot-started quantum computer solving a lowest eigenvalue problem, where $X_0$ is the initial state and the final cost $\langle X_T, H\rangle$ is the energy of $X_T$ for the Hamiltonian $H$. Even when the setting differs, relaxation is a general tool to characterize minimizers, and for genuinely infinite-dimensional systems it may be necessary, as Section~\ref{sec:relaxnecissary} shows.

The free Brownian motions driving the noise are tailored to random matrices, but they also relate to quantum noise. On the full Fock space over $L^2(\rrr_+)$, the free Brownian motion is $B_t=a(\id_{[0, t]})+a^\dagger(\id_{[0, t]})$, where $a$ and $a^\dagger$ are the annihilation and creation operators. Physical systems live on the bosonic and fermionic Fock spaces, which arise from the full Fock space by symmetrization and antisymmetrization. The $q$-Gaussian processes of Bo\.{z}ejko and Speicher \cite{BozejkoSpeicher1991} interpolate between the bosonic case $q=1$, the free case $q=0$, and the fermionic case $q=-1$. Extending our results to $q$-Gaussian noise would bring them closer to quantum stochastic calculus.

\subsection{Hamilton--Jacobi equations in non-commutative variables}\label{sec:connectionHJEQ}

Value functions of control problems, such as $\Val_\cA$, formally solve Hamilton--Jacobi equations, and minimizers describe the characteristics along which the value function evolves. For mean field games, minimizers give rise to Nash equilibria \cite{CardaliaguetMFG}. Since Hamilton--Jacobi equations do not have smooth solutions in general, one works with viscosity solutions or other weak solutions. In the non-commutative setting, viscosity solutions and their finite-dimensional approximations were studied in \cite{FeeVisc, gangbo2025large}, mostly for control problems other than the Liouville--von Neumann equation, and independently of the existence of minimizers. Our relaxation shows that the value function does not change when $\cA$ is replaced by the extension $\cB$. Understanding the Hamilton--Jacobi equation satisfied by $\Val_\cA$, and its relation to the relaxed minimizers, is left for future work.

%We can see many ideas in the commutative problem play out in this problem as well. For example, sets of minimizers can fail to be compact as in \ref{ex:minimizersnotcompact} but the laws of these solutions form a compact set; a lack of compactness on the Hilbert space is rescued by compactness in law. The idea that solutions must be sought for in terms of law is a key insight which led to using ultra-powers in the first place. The law of $[X_n]_{n\in \nnn}$ of the laws $\lambda_{X_n}$ with respect to the filter $\omega$ as observed in \cite{Jekelcoupleings}. Even though the element in the ultra-power is not a limit of the elements in the original algebra, their laws are. This

\subsection{Open problems}

We mention a few problems that are left open by our results, particularly concerning the role of noise in the relaxation.

\textit{Regulator noise without regularization.} Theorem~\ref{thm:genrelaxreg} requires the bound $\|\alpha^\ell_t\|_\infty\leq K$ and the regularization $\nu>0$. As explained in Section~\ref{sec:regulatorrelax}, the control enters the regulator noise linearly and its It\^o correction quadratically, and rapidly oscillating controls have limits that are not of controlled form. It is open whether a relaxation with a suitably enlarged class of controls exists without the bound or without the regularization.

\textit{Structure of relaxed minimizers with noise.} Without noise, Proposition~\ref{prop:iffstayrelax} shows that a relaxed minimizer lies in $\cA$ either at all times or at no time. It is unclear if a similar dichotomy holds with ambient or regulator noise, or which conditions guarantee that a relaxed minimizer lies in $\cA$.

\textit{Regularization by noise.} In classical stochastic control and mean field games, non-degenerate noise often regularizes the value function and selects unique minimizers. In Theorem~\ref{thm:genrelax}, by contrast, the ambient noise was an obstacle, which we could remove by a change of variables. It is open whether sufficiently strong free noise has a regularizing effect here, for instance, whether it forces minimizers into $\cA$.

\section*{Acknowledgements}

The authors thank the IPAM long program \emph{Non-commutative Optimal Transport}, where they met and first discussed this project. We also thank Wilfrid Gangbo, David Jekel, Benjamin Major, Rolando de Santiago, Dimitri Shlyakhtenko, and many other participants in the IPAM program for fruitful conversations on this and related topics. JSH would also like to thank Fraydoun Rezakhanlou for conversations about Hamilton--Jacobi equations and Dyson Brownian motion. This research (done by JSH) was sponsored in part by the Army Research Office and was accomplished under Grant Number W911NF-25-1-0075. The views and conclusions contained in this document are those of the authors and should not be interpreted as representing the official policies, either expressed or implied, of the Army Research Office or the U.S. Government. The U.S. Government is authorized to reproduce and distribute reprints for Government purposes notwithstanding any copyright notation herein. This work (done by JSH) was partially supported by the Air Force Office of Scientific Research under Award No.\ FA9550-18-1-0502. Research of JSH was also supported in part by NSF grant DMS-2154578 and NSF grant DMS-2348633. OT was partially supported by the Netherlands Organisation for Scientific Research (NWO) under Grant No.\ 680.92.18.05 and NGF.1582.22.009. 

The authors acknowledge using Claude (Anthropic) to help structure, proofread, and edit the manuscript. All mathematical results and arguments are the authors' own, and the authors verified all content and take full responsibility for it.

\appendix
\section{Proofs for Section~\ref{sec:Background}}\label{app:background}
This appendix contains the proofs of the results in Section~\ref{sec:Background} that are not taken from the literature, in the order in which the results appear there.

\subsection{Absolutely continuous curves}\label{app:AC}
Proofs for Section~\ref{sec:AC}.

\begin{proof}[Proof of Lemma~\ref{lem:limofAC}]
    We adapt the argument of \cite[Section~3.3]{ambrosioGradientFlow}, where it is given for the function $h(x)=x^2$. Let $M:=\sup_n\int_0^Th(m_n(t))\,\dd t$ and $L:=\liminf_n\int_0^Th(m_n(t))\,\dd t$. Since $h$ is convex and non-decreasing, it is continuous and $h\geq h(0)$. Passing to a (not relabelled) subsequence, we may assume that $\int_0^Th(m_n(t))\,\dd t\to L$.

    Fix $\epsilon>0$. By superlinearity there is some $K>0$ with $0\leq x\leq\epsilon h(x)$ for $x\geq K$, so that
    \[
    	\int_{\{m_n> K\}}m_n(r)\,\dd r\leq\epsilon\int_{\{m_n> K\}}h(m_n(r))\,\dd r\leq\epsilon\big(M+T|h(0)|\big)\qquad\text{for all $n\ge 1$.}
    \]
    Hence, $(m_n)_n$ is bounded and uniformly integrable in $L^1([0, T])$. By the Dunford--Pettis theorem, a further (not relabelled) subsequence converges weakly in $L^1([0, T])$ to some $A\geq 0$.

    For $s\leq t$, testing the weak convergence with $\id_{[s, t]}$ gives
    \[\varrho\big(f(s), f(t)\big)\leq\liminf_{n\to\infty}\varrho_n\big(f_n(s), f_n(t)\big)\leq\lim_{n\to\infty}\int_s^tm_n(r)\,\dd r=\int_s^tA(r)\,\dd r.\]
    So $f$ is absolutely continuous, and by minimality of the metric derivative, $m\leq A$ almost everywhere.

    Since $h$ is convex and lower semicontinuous, the functional $g\mapsto\int_0^Th(g(t))\,\dd t$ on $L^1([0, T])$ is weakly lower semicontinuous. As $h$ is non-decreasing, we then conclude that
    \[
    	\int_0^Th(m(t))\,\dd t\leq\int_0^Th(A(t))\,\dd t\leq\liminf_{n\to\infty}\int_0^Th(m_n(t))\,\dd t=L.
    \]
    For $h(x)=x^p$ this shows $m\in L^p([0, T])$.
\end{proof}

\subsection{Laws and the GNS construction}\label{app:laws}
Proofs for Section~\ref{sec:laws}.

\begin{proof}[Proof of Lemma~\ref{lem:lawcompact}]
    \textit{The limit functional.} Since $|\mu_{y^{(n)}}(m)|\leq 1$ for every $*$-monomial $m$, and there are countably many $*$-monomials, a diagonal argument gives a (not relabelled) subsequence along which $\mu_{y^{(n)}}(m)$ converges for every $m$, hence $\mu_{y^{(n)}}(p)$ converges for every $p$. Write $\mathcal{P}:=\ccc\langle x_j, x_j^*: j\in J\rangle$. The limit $\mu$ is linear and satisfies, for all $p, q\in\mathcal{P}$ and $j\in J$,
    \[\mu(1)=1,\qquad\mu(pq)=\mu(qp),\qquad\mu(p^*p)\geq 0,\qquad\mu\big((x_jp)^*(x_jp)\big)\leq\mu(p^*p),\]
    because each of these properties holds for $\mu_{y^{(n)}}$ and passes to the limit.

    \textit{The GNS construction.} The form $\langle p, q\rangle:=\mu(q^*p)$ is a positive semi-definite sesquilinear form on $\mathcal{P}$. Let $\mathcal{N}:=\{p: \mu(p^*p)=0\}$, and let $\hhh$ be the completion of $\mathcal{P}/\mathcal{N}$. We write $[p]$ for the class of $p$. Since $\mathcal{P}$ has a countable spanning set, $\hhh$ is separable. By the bound above, $\|[x_jp]\|\leq\|[p]\|$. Hence, $x_j\mathcal{N}\subseteq\mathcal{N}$, and left multiplication by $x_j$ induces a well-defined contraction on $\mathcal{P}/\mathcal{N}$, which extends to a contraction $y_j\in\mathscr{B}(\hhh)$. Since
    \[
    	\langle [x_jp], [q]\rangle=\mu(q^*x_jp)=\mu((x_j^*q)^*p)=\langle [p], [x_j^*q]\rangle,
    \]
    the operator induced by left multiplication by $x_j^*$ is $y_j^*$. Consequently, $p(y)[q]=[pq]$ for all $p, q\in\mathcal{P}$, and in particular, $p(y)\xi=[p]$ with $\xi:=[1]$. Since $\mu(1)=1$, $\xi$ is a unit vector, and it is cyclic for the $*$-algebra $\mathcal{P}(y):=\{p(y): p\in\mathcal{P}\}$.

    \textit{The trace.} Let $\cB:=W^*(y_j: j\in J)\subseteq\mathscr{B}(\hhh)$ be the weak operator closure of $\mathcal{P}(y)$, and let $\tau_\cB(b):=\langle b\,\xi, \xi\rangle$. This state is 
    \begin{enumerate}[label=\textit{(\roman*)}]
    	\item \emph{normal} on $\cB$, and $\tau_\cB(p(y))=\langle[p], [1]\rangle=\mu(p)$,
    	\item \emph{tracial}. For $a, b\in\mathcal{P}(y)$ this is the identity $\mu(pq)=\mu(qp)$. For fixed $a\in\mathcal{P}(y)$, both $b\mapsto\tau_\cB(ab)$ and $b\mapsto\tau_\cB(ba)$ are weak operator continuous, so $\tau_\cB(ab)=\tau_\cB(ba)$ for all $b\in\cB$. Fixing $b\in\cB$ and repeating the argument in $a$ gives the identity for all $a, b\in\cB$,
    	\item \emph{faithful}. If $b\in\cB$ and $\tau_\cB(b^*b)=0$, then for every $c\in\cB$,
    \[
    	\|b\,c\,\xi\|^2=\tau_\cB(c^*b^*b\,c)=\tau_\cB(b\,c\,c^*b^*)\leq\|c\|^2\tau_\cB(bb^*)=\|c\|^2\tau_\cB(b^*b)=0.
    \]
    So $b$ vanishes on the dense subspace $\mathcal{P}(y)\xi\subset \cB\xi$, hence $b=0$.
    \end{enumerate}

    Thus, $(\cB, \tau_\cB)$ is a tracial von Neumann algebra generated by the contractions $y_j$, with $\mu_y=\mu$. It acts on a separable Hilbert space, so its pre-dual is separable. Hence, $\cB\in\www$. This proves (1).

    \textit{Uniqueness.} For (2), the map $p(y)\mapsto p(z)$ is well defined and isometric for $\|\cdot\|_2$, since $\|p(y)\|_2^2=\mu_y(p^*p)=\mu_z(p^*p)=\|p(z)\|_2^2$. As $\{p(y)\}$ and $\{p(z)\}$ are dense in $L^2(W^*(y))$ and $L^2(W^*(z))$, it extends to a unitary $V:L^2(W^*(y))\to L^2(W^*(z))$ with $V\un=\un$ and $Vp(y)=p(z)V$ for every $p$. Hence, $x\mapsto VxV^*$ is a normal $*$-isomorphism from $W^*(y)$ onto $W^*(z)$ with $p(y)\mapsto p(z)$, and it is trace-preserving, since $\tau(x)=\langle x\un, \un\rangle$.
\end{proof}

\begin{proof}[Proof of Lemma~\ref{lem:lawembedding}]
    We first establish an estimate that we use repeatedly in this proof. We claim that if $x_1, \dots, x_r$ and $x'_1, \dots, x'_r$ are elements of a tracial von Neumann algebra with operator norms at most $C\geq 1$, then
    \begin{equation}\label{eq:momentperturb}
        \big|\tau(x_1\cdots x_r)-\tau(x'_1\cdots x'_r)\big|\leq C^{r-1}\sum_{k=1}^r\|x_k-x'_k\|_2.
    \end{equation}
    Indeed, $x_1\cdots x_r-x'_1\cdots x'_r=\sum_{k=1}^r v_k(x_k-x'_k)w_k$ with $v_k:=x'_1\cdots x'_{k-1}$ and $w_k:=x_{k+1}\cdots x_r$. By the trace property and the Cauchy--Schwarz inequality, we then obtain
    \begin{align*}
    	|\tau(v_k(x_k-x'_k)w_k)| &= |\tau(w_kv_k(x_k-x'_k))|\leq\|(w_kv_k)^*\|_2\|x_k-x'_k\|_2\\
    	&\leq\|w_kv_k\|_\infty\|x_k-x'_k\|_2\leq C^{r-1}\|x_k-x'_k\|_2.
    \end{align*}

    Note that every $*$-polynomial in the variables of $a$ alone is also a $*$-polynomial in the variables of $(a, z^{(n)})$. Since $\tau_\cA(q(a))$ does not depend on $n\in\nnn$, convergence in law gives $\tau_\cA(q(a))=\tau_\cB(q(a'))$ for every such $q$, i.e., $a$ and $a'$ have the same law. By Lemma~\ref{lem:lawcompact}(2), $q(a)\mapsto q(a')$ extends to a trace-preserving $*$-isomorphism $\imath$ from $W^*(a)=\cA$ onto $W^*(a')\subseteq\cB$, with $\imath(a_k)=a'_k$. As an injective $*$-homomorphism, $\imath$ preserves operator norms, and since it is trace-preserving, it also preserves $\|\cdot\|_2$.

    Now fix $b_1, \dots, b_m\in\cA$. By linearity it suffices to treat a $*$-monomial $p$ of degree $r$, so that $p(b, z^{(n)})$ is a product of $r$ factors, each of which is one of $b_i$, $b_i^*$, $z^{(n)}_j$, $(z^{(n)}_j)^*$. Let $C:=\max\{1, \|b_1\|_\infty, \dots, \|b_m\|_\infty\}$. First suppose that $b_i=q_i(a)$ for $*$-polynomials $q_i$. Then $p(b, z^{(n)})=P(a, z^{(n)})$, where $P$ is the $*$-polynomial obtained by substituting $q_i$ for the $i$-th variable, and $\imath(b_i)=q_i(a')$, so $p(\imath(b), z)=P(a', z)$. The claim then follows from the convergence in law of $(a, z^{(n)})$ to $(a', z)$.

    In general, fix $\epsilon>0$. The unital $*$-algebra $\{q(a)\}$ of $*$-polynomials in $a$ is weak operator dense in $\cA=W^*(a)$, which we represent on $L^2(\cA)$. By the Kaplansky density theorem \cite[Theorem~II.4.8]{TakesakitheoryofopI}, each $b_i$ is the strong operator limit of a net $q_{i, \omega}(a)$ with $\|q_{i, \omega}(a)\|_\infty\leq\|b_i\|_\infty$. Applying the strong convergence to the vector $\un\in L^2(\cA)$ gives $\|q_{i, \omega}(a)-b_i\|_2\to 0$, so we may choose $q_i$ with $\|q_i(a)\|_\infty\leq\|b_i\|_\infty$ and $\|q_i(a)-b_i\|_2<\epsilon$. Since $\|x^*\|_2=\|x\|_2$ by the trace property, also $\|q_i(a)^*-b_i^*\|_2<\epsilon$. Since $z^{(n)}_j$ are contractions, all the factors have operator norm at most $C$, and so \eqref{eq:momentperturb} gives
    \[
    	\big|\tau_\cA\big(p(b, z^{(n)})\big)-\tau_\cA\big(p(q(a), z^{(n)})\big)\big|\leq rC^{r-1}\epsilon\qquad\text{for every $n\in\nnn$.}
    \]
    Since $\imath$ preserves operator norms and $\|\cdot\|_2$, and $\imath(q_i(a))=q_i(a')$, the same bound holds in $\cB$, giving
    \[
    	\big|\tau_\cB\big(p(\imath(b), z)\big)-\tau_\cB\big(p(q(a'), z)\big)\big|\leq rC^{r-1}\epsilon.
    \]
    By the first case, $\tau_\cA(p(q(a), z^{(n)}))\to\tau_\cB(p(q(a'), z))$. Hence,
    \[
    	\limsup_{n\to\infty}\big|\tau_\cA\big(p(b, z^{(n)})\big)-\tau_\cB\big(p(\imath(b), z)\big)\big|\leq 2rC^{r-1}\epsilon,
    \]
    and the claim follows after sending $\epsilon\to0$.
\end{proof}

\begin{proof}[Proof of Lemma~\ref{lem:lawapprox}]
    By linearity, it suffices to show $\tau(p(y^{(n)}))\to\tau(p(y))$ for a $*$-monomial of the form $p=x_{j_1}^{\epsilon_1}\cdots x_{j_r}^{\epsilon_r}$, $\epsilon_k\in\{1, *\}$. Since $\|x^*-x'^*\|_2=\|x-x'\|_2$, \eqref{eq:momentperturb} gives
    \[
    	\big|\tau(p(y^{(n)}))-\tau(p(y^{(n), L}))\big|\leq C^{r-1}\sum_{k=1}^r\sup_{m\in\nnn}\|y^{(m)}_{j_k}-y^{(m), L}_{j_k}\|_2,
    \]
    and similarly $|\tau(p(y))-\tau(p(y^L))|\leq C^{r-1}\sum_k\|y_{j_k}-y^L_{j_k}\|_2$. Given $\epsilon>0$, we can choose $L$ such that both right-hand sides are at most $\epsilon$, and then $n_0$ such that $|\tau(p(y^{(n), L}))-\tau(p(y^L))|\leq\epsilon$ for $n\geq n_0$. This gives $|\tau(p(y^{(n)}))-\tau(p(y))|\leq 3\epsilon$ for $n\geq n_0$, which concludes the proof.
\end{proof}

\begin{proof}[Proof of Corollary~\ref{cor:lawfunc}]
    Choose $*$-polynomials $P_M$ with $\|F-P_M\|_K\leq1/M$. Since $\|F(z)\|_\infty\leq\|F\|_K$ and $\|P_M(z)\|_\infty\leq\|F\|_K+1$ for all $z$ with $\|z_j\|_\infty\leq K$, all elements below are bounded by a common constant. For fixed $M$, the families $(y^{(n)}, P_M(y^{(n)}))$ converge in law to $(y, P_M(y))$, since their moments are moments of $y^{(n)}$ and $y$. They approximate $(y^{(n)}, F(y^{(n)}))$ and $(y, F(y))$ within $1/M$ in operator norm, hence in $L^2$, uniformly in $n$. Lemma~\ref{lem:lawapprox}, with $M$ as the approximation index, gives the claim.
\end{proof}

\begin{proof}[Proof of Lemma~\ref{lem:curvelimit}]
    \textit{Limits at rational times.} Since $\cA$ has separable pre-dual, it is generated by a countable family $\mathcal{G}$ of contractions. Let $Q:=([0, T]\cap\mathbb{Q})\cup\{T\}$. For each $n$, consider the countable family of contractions consisting of $\mathcal{G}$ and the $Y^{(n)}_{j, q}$, $j\in J$, $q\in Q$. By Lemma~\ref{lem:lawcompact}, along a subsequence these families converge in law to a family of contractions that generates some $\cB\in\www$. Let $Y_{j, q}$ be the limit of $Y^{(n)}_{j, q}$. By Lemma~\ref{lem:lawembedding}, with $\mathcal{G}$ in the role of $(a_k)$, there is a trace-preserving inclusion $\imath:\cA\hookrightarrow\cB$ sending each element of $\mathcal{G}$ to its limit, and (1) holds whenever $t_1, \dots, t_m\in Q$. Moreover, $\cB=W^*\big(\imath(\cA)\cup\{Y_{j, q}: j\in J,\ q\in Q\}\big)$.

	\smallskip
    \textit{All times.} Since $\|x\|_2^2=\tau(x^*x)$ is a moment, (1) on $Q$ gives
    \[\|Y_{j, q}-Y_{j, q'}\|_2=\lim_{n\to\infty}\|Y^{(n)}_{j, q}-Y^{(n)}_{j, q'}\|_2\leq\omega(|q-q'|),\qquad q, q'\in Q.\]
    So $q\mapsto Y_{j, q}$ is uniformly continuous into $L^2(\cB)$, and since $Q$ is dense in $[0, T]$, it extends uniquely to a continuous map $t\mapsto Y_{j, t}$ into $L^2(\cB)$. Each $Y_{j, t}$ is the $L^2$-limit of contractions $Y_{j, q_r}$ with $q_r\to t$, so $|\tau(Y_{j, t}y)|=\lim_r|\tau(Y_{j, q_r}y)|\leq\|y\|_1$ for every $y\in\cB$. By the duality $\cB\simeq L^1(\cB)^*$, $Y_{j, t}$ is an element of $\cB$ with $\|Y_{j, t}\|_\infty\leq 1$. In particular, $Y_{j, t}\in W^*(Y_{j, q}: q\in Q)$, since the unit ball of a von Neumann subalgebra of $\cB$ is closed in $L^2(\cB)$, so the generating property from \textit{Limits at rational times} holds with all times.

    To prove \textit{(1)} for general times, fix $b_1, \dots, b_l$, $j_1, \dots, j_m$, $t_1, \dots, t_m$ and $p$, write $b:=(b_1, \dots, b_l)$, let $C:=\max\{1, \|b_1\|_\infty, \dots, \|b_l\|_\infty\}$, and let $\epsilon>0$. Choose $q_1, \dots, q_m\in Q$ with $\omega(|q_a-t_a|)\leq\epsilon$ and $\|Y_{j_a, q_a}-Y_{j_a, t_a}\|_2\leq\epsilon$ for all $a$. Applying \eqref{eq:momentperturb} to each monomial of $p$ gives
    \[
    	\Big|\tau_\cA\big(p(b, Y^{(n)}_{j_1, t_1}, \dots, Y^{(n)}_{j_m, t_m})\big)-\tau_\cA\big(p(b, Y^{(n)}_{j_1, q_1}, \dots, Y^{(n)}_{j_m, q_m})\big)\Big|\leq C_p\,\epsilon
    \]
    for all $n$, where $C_p$ depends only on $p$ and $C$. The same bound holds in $\cB$ for the limit paths, since $\imath$ preserves operator norms. Together with \textit{(1)} at the times $q_a$, this gives
    \[
    	\limsup_{n\to\infty}\Big|\tau_\cA\big(p(b, Y^{(n)}_{j_1, t_1}, \dots, Y^{(n)}_{j_m, t_m})\big)-\tau_\cB\big(p(\imath(b), Y_{j_1, t_1}, \dots, Y_{j_m, t_m})\big)\Big|\leq 2C_p\,\epsilon,
    \]
    and \textit{(1)} follows by letting $\epsilon\to 0$. Finally, \textit{(1)} at the times $s, t$ gives 
    \[
    	\|Y_{j, t}-Y_{j, s}\|_2=\lim_{n\to\infty}\|Y^{(n)}_{j, t}-Y^{(n)}_{j, s}\|_2\leq\omega(|t-s|),
    \]
    so the limit paths have the modulus $\omega$.

    \textit{Proof of (2).} If the $Y^{(n)}_j$ are self-adjoint, then by \textit{(1)},
    \[\|Y_{j, t}-Y_{j, t}^*\|_2^2=\lim_{n\to\infty}\|Y^{(n)}_{j, t}-(Y^{(n)}_{j, t})^*\|_2^2=0.\]
    If the $Y^{(n)}_j$ are unitary, then the same argument applied to $\|Y_{j, t}^*Y_{j, t}-\un\|_2^2$ and $\|Y_{j, t}Y_{j, t}^*-\un\|_2^2$ shows that $Y_{j, t}$ is also unitary.
\end{proof}

\begin{proof}[Proof of Lemma~\ref{lem:costbounded}]
    \textit{(1)} Suppose otherwise. Then there are extensions $(\cB_n, \imath_n)$ and $X_n\in(\cB_n)_{sa}^d$, $U_n\in\mathscr{U}(\cB_n)^d$ with $\|X_n\|_\infty\leq R$ and $|\mathscr{C}_{\cB_n}(X_n, U_n)|\to\infty$. Since $\cA_0\in\www$, it is generated by a countable family $g=(g_k)_{k\in\nnn}$ of contractions. By Lemma~\ref{lem:lawcompact}(1), applied to the families $(\imath_n(g), X_n/R, U_n)$, a subsequence converges in law to some $(g', X/R, U)$ that generates an algebra $\cB\in\www$, with $X\in\cB_{sa}^d$, $\|X\|_\infty\leq R$ and $U\in\mathscr{U}(\cB)^d$. Each $\imath_n(g)$ has the same law as $g$, so $g'$ has the same law as $g$, and by Lemma~\ref{lem:lawcompact}(2) there is a trace-preserving inclusion $\imath:\cA_0\hookrightarrow\cB$ with $\imath(g_k)=g'_k$. Along the subsequence, the joint moments \eqref{eq:jointmoments} converge whenever $a_1, \dots, a_l$ are $*$-polynomials in $g$. For general $a_1, \dots, a_l\in\cA_0$, the Kaplansky density argument in the proof of Lemma~\ref{lem:lawembedding} applies verbatim, since each $\imath_n$ preserves operator norms and $\|\cdot\|_2$. Hence all joint moments converge, and continuity gives $\mathscr{C}_{\cB_n}(X_n, U_n)\to\mathscr{C}_\cB(X, U)\in\rrr$, a contradiction.
	
	\smallskip
    \textit{(2)} Let $C:=\max\{1, \sup_n\|X_n\|_\infty, \|X\|_\infty, \|a_1\|_\infty, \dots, \|a_l\|_\infty\}$. Each monomial in \eqref{eq:jointmoments} is a product of factors of operator norm at most $C$, and the factors involving $X_n$, $U_n$ and $U_n^*$ converge in $L^2(\cB)^d$, since $\|U_n^*-U^*\|_2=\|U_n-U\|_2$. By \eqref{eq:momentperturb}, all joint moments of $(X_n, U_n)$ with $\cA_0$ converge to those of $(X, U)$, and (2) follows from continuity.
\end{proof}

\subsection{The Borel functional calculus}\label{app:Borel}
Proofs for Section~\ref{sec:Borelcalc}.

\begin{proof}[Proof of Proposition~\ref{prop:connesmod}]
    \textit{(1)} For Borel sets $A, B\subseteq\rrr$ let $\nu(A\times B):=\tau(E^X_AE^Y_B)$. By the trace property, $\nu(A\times B)=\tau(E^X_AE^Y_BE^X_A)\geq 0$. Since $\tau$ is normal and $E^X$, $E^Y$ are projection-valued measures, $\nu$ is countably additive in each variable separately. As in \cite[Proposition~I.1]{76Connes}, such a finite positive bimeasure extends uniquely to a positive Borel measure $\nu$ on $\rrr^2$. Its marginals are $\nu(A\times\rrr)=\tau(E^X_A)=\mu_X(A)$ and $\nu(\rrr\times B)=\mu_Y(B)$.
	
	\smallskip
    \textit{(2)} For simple functions $f=\sum_kc_k\id_{A_k}$ and $g=\sum_jd_j\id_{B_j}$,
    \[
    	\langle f(X), g(Y)\rangle=\sum_{k, j}c_k\overline{d_j}\,\tau(E^Y_{B_j}E^X_{A_k})=\sum_{k, j}c_k\overline{d_j}\,\nu(A_k\times B_j)=\int f(x)\overline{g(y)}\,\dd\nu(x, y).
    \]
    By (1) and Proposition~\ref{prop:funccalcLp}, both sides are continuous in $(f, g)\in L^2(\mu_X)\times L^2(\mu_Y)$, and simple functions are dense, so the identity holds for all $f\in L^2(\mu_X)$ and $g\in L^2(\mu_Y)$. Expanding $|f(x)-g(y)|^2$ and using $\int|f(x)|^2\dd\nu=\|f(X)\|_2^2$ and $\int|g(y)|^2\dd\nu=\|g(Y)\|_2^2$, which hold by (1), gives
    \[
    	\int |f(x)-g(y)|^2\, \dd\nu(x, y)=\|f(X)\|_2^2-2\re\langle f(X), g(Y)\rangle+\|g(Y)\|_2^2=\|f(X)-g(Y)\|_2^2.
    \]

    \textit{(3)} By (1), $\nu$ is concentrated on $S_X\times S_Y$. Fixing $y_0\in S_Y$, the assumption gives $|f(x)|\leq|f(y_0)|+L|x-y_0|$ for $x\in S_X$, so $f\in L^2(\mu_X)$ since $X\in L^2(\cA)$, and similarly $f\in L^2(\mu_Y)$. Applying (2) to $f$, to the identity and to $g$,
    \begin{align*}
    	\|f(X)-f(Y)\|_2^2 &= \int |f(x)-f(y)|^2\,\dd\nu\leq L^2\int (x-y)^2\, \dd\nu \\
    	&= L^2\|X-Y\|_2^2\leq\int|g(x)-g(y)|^2\,\dd\nu=\|g(X)-g(Y)\|_2^2.\qedhere
    \end{align*}
\end{proof}

\subsection{Bochner integration}\label{app:Bochner}
Proofs for Section~\ref{sec:Bochner}.

\begin{proof}[Proof of Proposition~\ref{prop:Bochnerfacts}]
    Parts \textit{(1)}, \textit{(3)} and \textit{(4)} are standard (see \cite[Chapter~2]{Bochint}).

	\smallskip
    \textit{(2)} Since $f$ is continuous, its image lies in the closed linear span of $\{f_q: q\in\qqq\cap[0, T]\}$, which is a separable subspace of $\bbb$. Moreover, $f^{-1}(O)$ is open, hence Lebesgue measurable, for every open $O\subseteq\bbb$. So $f$ is Bochner measurable by Proposition~\ref{prop:Pettis}(3). Finally, $t\mapsto\|f_t\|_\bbb$ is continuous on the compact interval $[0, T]$, hence bounded and integrable, so $f$ is Bochner integrable by \textit{(1)}.

	\smallskip
    For \textit{(5)}, by polarization $\langle f_t, g_t\rangle=\frac14\sum_{k=0}^3 i^k\|f_t+i^kg_t\|^2$. Each $t\mapsto f_t+i^kg_t$ is Bochner measurable, so its norm is measurable, and $\|f_t+i^kg_t\|^2\leq 2\|f_t\|^2+2\|g_t\|^2$ is integrable.
\end{proof}

\begin{proof}[Proof of Lemma~\ref{lem:Bochcomposition}]
    By H\"older's inequality in $\cA$ and then in time,
    \begin{align*}
    	\int_0^T\|f_tg_t\|_{L^{r_2}(\cA)}^{r_1}\,\dd t &\leq \int_0^T \Big(\|f_t\|_{L^{p_2}(\cA)}\|g_t\|_{L^{q_2}(\cA)}\Big)^{r_1}\,\dd t \\
    	&\leq \bigg(\int_0^T \|f_t\|^{p_1}_{L^{p_2}(\cA)}\,\dd t\bigg)^{r_1/p_1}\bigg(\int_0^T \|g_t\|_{L^{q_2}(\cA)}^{q_1}\,\dd t\bigg)^{r_1/q_1} < +\infty.
    \end{align*}
    It remains to check Bochner measurability. Let $s^{(n)}$ and $u^{(n)}$ be simple functions with $s^{(n)}\to f$ in $L^{p_2}(\cA)$ and $u^{(n)}\to g$ in $L^{q_2}(\cA)$ almost everywhere. Then $s^{(n)}u^{(n)}$ is a simple function with values in $L^{r_2}(\cA)$, and at every $t$ outside the two exceptional null sets,
    \[
    	\|s^{(n)}_tu^{(n)}_t-f_tg_t\|_{L^{r_2}(\cA)}\leq\|s^{(n)}_t-f_t\|_{L^{p_2}(\cA)}\|u^{(n)}_t\|_{L^{q_2}(\cA)}+\|f_t\|_{L^{p_2}(\cA)}\|u^{(n)}_t-g_t\|_{L^{q_2}(\cA)}\to 0.\qedhere
    \]
\end{proof}

\begin{proof}[Proof of Lemma~\ref{lem:boundedproduct}]
    \textit{(1)} Let $K:=\sup_n\|h^{(n)}\|_\infty$. For $p=1$, fix $\epsilon>0$ and $g\in L^\infty(\cA)$ satisfying $\|f-g\|_1<\epsilon$. Then,
    \[
    	\|fh^{(n)}\|_1\leq K\epsilon+\|g\|_\infty\|h^{(n)}\|_2.
    \] 
    Hence, $\limsup_{n\to\infty}\|fh^{(n)}\|_1\leq K\epsilon$, and similarly for $h^{(n)}f$. 
    
    For $p=2$, write $\|fh^{(n)}\|_2^2 =\tau(f^*f\,h^{(n)}(h^{(n)})^*)$ and $\|h^{(n)}f\|_2^2=\tau(ff^*\,(h^{(n)})^*h^{(n)})$, and apply the case $p=1$ to $f^*f, ff^*\in L^1(\cA)$ and the bounded sequences $h^{(n)}(h^{(n)})^*$, $(h^{(n)})^*h^{(n)}$, whose $L^2$ norms are at most $K\|h^{(n)}\|_2$.

	\smallskip
    \textit{(2)} Let $C:=\|h\|_{L^\infty L^\infty}$. For almost every $t\in[0,T]$, we have that $\|f_th_t\|_2\leq\|f_t\|_2\|h_t\|_\infty\leq C\|f_t\|_2$. So if $t\mapsto f_th_t$ is Bochner measurable, then it is in $L^2([0, T], L^2(\cA))$. Thus, we only need to prove measurability. We do this by approximating $f$ and $h$ by simple functions and controlling the product at each fixed time with \textit{(1)}.

    Let $\mathsf{B}_C:=\{y\in L^\infty(\cA):\|y\|_\infty\leq C\}$, which is closed in $L^2(\cA)$. Since $h$ is Bochner measurable, there is a Lebesgue null set $N_1$ such that $h([0, T]\backslash N_1)$ is separable in $\mathsf{B}_C$. Let $\{d_m\}_{m\in\nnn}$ be dense in $h([0, T]\backslash N_1)$. For $t\in[0,T]\backslash N_1$, set $r^{(k)}_t:=d_m$, where $m\leq k$ is the smallest index minimizing $\|h_t-d_m\|_2$, and set $r^{(k)}_t:=0$ for $t\in N_1$. Since $\{t:\|h_t-d_m\|_2<\|h_t-d_{m'}\|_2\}$ are measurable, each $r^{(k)}$ is a simple function with values in $\mathsf{B}_C$. Moreover, $r^{(k)}_t\to h_t$ in $L^2(\cA)$ for every $t\in[0,T]\backslash N_1$.

    Similarly, since $f\in L^2([0, T], L^2(\cA))$, there are simple functions $s^{(k)}:[0, T]\to L^2(\cA)$ and a Lebesgue null set $N_2$ such that $s_t^{(k)}\to f_t$ in $L^2(\cA)$ for every $t\in[0,T]\backslash N_2$. The function $s^{(k)}r^{(k)}$ is then simple with values in $L^2(\cA)$. Fix $t\in[0,T]\backslash (N_1\cup N_2)$. Then,
    \[
    	\|s^{(k)}_tr^{(k)}_t-f_th_t\|_2\leq \|s^{(k)}_t-f_t\|_2\|r^{(k)}_t\|_\infty+\|f_t(r^{(k)}_t-h_t)\|_2\leq C\|s^{(k)}_t-f_t\|_2+\|f_t(r^{(k)}_t-h_t)\|_2.
    \]
    The first term tends to zero by the choice of $s^{(k)}$. For the second term, apply (1) with $p=2$ to the fixed element $f_t\in L^2(\cA)$ and the sequence $y^{(k)}:=r^{(k)}_t-h_t$, which satisfies $\|y^{(k)}\|_\infty\leq 2C$ and $\|y^{(k)}\|_2\to 0$. Hence, $s^{(k)}r^{(k)}\to fh$ in $L^2(\cA)$ almost everywhere, so $t\mapsto f_th_t$ is Bochner measurable. The same argument with $r^{(k)}s^{(k)}$ applies to $t\mapsto h_tf_t$.
	
	\smallskip
    \textit{(3)} We have $\|(f^{(n)}-f)h^{(n)}\|_{L^2L^2}\leq C\|f^{(n)}-f\|_{L^2L^2}\to 0$. Also, $\|f_t(h^{(n)}_t-h_t)\|_2\to 0$ for almost every $t\in[0,T]$ by (1), dominated by $2C\|f_t\|_2$. This proves $f^{(n)}h^{(n)}\to fh$, and the proof of $h^{(n)}f^{(n)}\to hf$ follows similarly. Finally, since
    \[
    	f^{(n)}h^{(n)}g^{(n)}-fhg=(f^{(n)}h^{(n)}-fh)g^{(n)}+fh(g^{(n)}-g),
    \]
    the Cauchy--Schwarz inequality and $|\tau(y)|\leq\|y\|_1\leq\|y\|_2$ yield the assertion. The proof for the sequence $\tau(f^{(n)}h^{(n)})g^{(n)}$ follows the same strategy.
\end{proof}

\begin{proof}[Proof of Proposition~\ref{prop:fundthmBoch}]
    $(1)\!\Leftrightarrow\! (2)$: Since $L^q(\cA)$ is reflexive, this is \cite[Remark~1.1.3]{ambrosioGradientFlow}, which also shows that $\|f'_t\|_{L^q(\cA)}$ is the metric derivative of $f$ at $t$ for almost every $t\in[0,T]$.

    $(2)\!\Rightarrow\! (3)$: Take $g=f'$.

    $(3)\!\Rightarrow\! (1)$ and $(2)$: From $\|f_t-f_s\|_{L^q(\cA)}\leq \int_s^t \|g_r\|_{L^q(\cA)}\dd r$ and $t\mapsto\|g_t\|_{L^q(\cA)}\in L^p([0, T])$, $f$ is $AC_p$. Then $\frac1h\int_t^{t+h}g_r\,\dd r\to g_t$ in $L^q(\cA)$ for almost every $t\in[0,T]$ by the Lebesgue differentiation theorem for Bochner integrals. Consequently, $f$ is differentiable almost everywhere with $f'=g$, which proves (2).
\end{proof}

\subsection{Free It\^o calculus}\label{app:Ito}
Proofs for Section~\ref{sec:noisepreliminaries}.

\begin{proof}[Proof of Proposition~\ref{prop:itoisometry} and \eqref{eq:condexpincrement}]
    For $k=l$ the proposition is \cite[Propositions 3.1.1 and 3.1.2]{FreeStocCalcBS}. For $k\neq l$ it suffices to treat simple biprocesses, and then to note that, for $x, y\in\cA_s$, freeness gives $\tau\big((B^l_t-B^l_s)x(B^k_t-B^k_s)y\big)=\tau\big((B^l_t-B^l_s)(B^k_t-B^k_s)\big)\tau(x)\tau(y)=0$. The same computation, with $y$ ranging over $\cA_s$, gives \eqref{eq:condexpincrement}.
\end{proof}

\begin{proof}[Proof of Lemma~\ref{lem:simpleapprox}]
    Let $h:=T/n$ and $t_j:=jh$ for $j=0, \dots, n$. For $g\in L^2([0, T], L^2(\cA))$ we define $P_ng$ by $(P_ng)_t:=0$ for $t\in[0, t_1)$ and
    \[
    	(P_ng)_t:=\frac1h\int_{t_{j-1}}^{t_j}g_r\,\dd r\qquad\text{for $t\in [t_j, t_{j+1})$, $j\geq 1$,}
    \]
    and we set $f^{(n)}:=P_nf$. Since $f|_{[0, t_j]}\in L^2([0, t_j], L^2(\cA_{t_j}))$, the value $x_j$ of $f^{(n)}$ on $[t_j, t_{j+1})$ lies in $L^2(\cA_{t_j})$. It is self-adjoint if $f$ is, since the adjoint commutes with Bochner integrals. If $\|f_t\|_\infty\leq C$ for almost every $t$, then, since the ball $\{x:\|x\|_\infty\leq C\}$ is convex and closed in $L^2(\cA)$, $\|x_j\|_\infty\leq C$, and in particular $x_j\in\cA_{t_j}$.

    By the Cauchy--Schwarz inequality, $\|P_ng\|_{L^2([0, T], L^2(\cA))}\leq\|g\|_{L^2([0, T], L^2(\cA))}$ for every $g$. If $g$ is continuous, then $\|(P_ng)_t-g_t\|_2\leq\sup_{|r-r'|\leq 2h}\|g_r-g_{r'}\|_2$ for $t\geq t_1$, and $\|(P_ng)_t-g_t\|_2\leq\sup_r\|g_r\|_2$ for $t<t_1$, so $P_ng\to g$ in $L^2([0, T], L^2(\cA))$. Continuous functions are dense in $L^2([0, T], L^2(\cA))$, since simple functions are and indicator functions of measurable sets can be approximated in $L^2([0, T])$ by continuous functions. Given $\epsilon>0$, choose a continuous $g$ with $\|f-g\|_{L^2L^2}<\epsilon$. Then $\|P_nf-f\|_{L^2L^2}\leq 2\epsilon+\|P_ng-g\|_{L^2L^2}$, and the claim follows.
\end{proof}

\begin{proof}[Proof of Proposition~\ref{prop:BSbound}]
    Since $\|x\otimes y-x'\otimes y'\|\leq\|x-x'\|_2\|y\|_2+\|x'\|_2\|y-y'\|_2$, the map $(x, y)\mapsto x\otimes y$ is continuous from $L^2(\cA)\times L^2(\cA)$ to $L^2(\cA\overline{\otimes}\cA)$. Hence, each $a^j\otimes b^j$ is Bochner measurable, it takes values in $L^2(\cA_t\overline{\otimes}\cA_t)$ on $[0, t]$, and $\|a^j\otimes b^j\|\leq\|a^j\|_{L^\infty L^\infty}\|b^j\|_{L^\infty L^\infty}$. So $\psi\in L^2([0, T], L^2(\cA\overline{\otimes}\cA))^{pm}$.

    Fix $s\leq t$, and write $C_j:=\|a^j\|_{L^\infty L^\infty}$ and $D_j:=\|b^j\|_{L^\infty L^\infty}$. Apply Lemma~\ref{lem:simpleapprox} to $\id_{[s, t]}a^j$ and to $b^j$, with mesh $h=T/n$, to obtain $a^{j,(n)}$ and $b^{j,(n)}$. Then $\psi^{(n)}:=\sum_ja^{j,(n)}\otimes b^{j,(n)}$ is a simple adapted biprocess. By construction, $a^{j,(n)}$ vanishes outside $[s, t+2h]$, and the projective tensor norm of $\psi^{(n)}_r$ is at most $\sum_jC_jD_j$. So \cite[Theorem 3.2.1]{FreeStocCalcBS} gives
    \[
    	\Big\|\int_0^T\psi^{(n)}_r\#\dd B_r\Big\|_\infty\leq 2\sqrt2\,(t-s+2h)^{1/2}\sum_jC_jD_j.
    \]
    By the estimate above, $\psi^{(n)}\to\id_{[s, t]}\psi$ in $L^2([0, T], L^2(\cA\overline{\otimes}\cA))$. So by our It\^o isometry, Proposition~\ref{prop:itoisometry}, $\int_0^T\psi^{(n)}_r\#\dd B_r\to\int_s^t\psi_r\#\dd B_r$ in $L^2(\cA)$. Since balls of $\cA$ are closed in $L^2(\cA)$, the bound passes to the limit $n\to\infty$.
\end{proof}

\begin{proof}[Proof of Lemma~\ref{lem:leftpoint}]
    Let $\psi_r:=a_r\otimes b_r$, and let $\psi^\pi_r:=a_{t_j}\otimes b_{t_j}$ for $r\in[t_j, t_{j+1})$. Then $\psi^\pi$ is a simple adapted biprocess with $\int_0^t\psi^\pi_r\#\dd B_r=\sum_ja_{t_j}\Delta B_jb_{t_j}$, and for $r\in[t_j, t_{j+1})$,
    \[
    	\|\psi_r-\psi^\pi_r\|_{L^2(\cA\overline{\otimes}\cA)}\leq\|a_r-a_{t_j}\|_2\|b_r\|_2+\|a_{t_j}\|_2\|b_r-b_{t_j}\|_2\leq 2C\omega(h).
    \]
    The It\^o isometry (Proposition~\ref{prop:itoisometry}) gives the first estimate. The second follows from $\|a_rb_r-a_{t_j}b_{t_j}\|_2\leq\|a_r-a_{t_j}\|_2\|b_r\|_\infty+\|a_{t_j}\|_\infty\|b_r-b_{t_j}\|_2\leq 2C\omega(h)$.
\end{proof}

\begin{proof}[Proof of Lemma~\ref{lem:traceint2term}]
    Write $S_t:=\sum_k\int_0^t\psi^k_r\#\dd B^k_r$ and $F_t:=\int_0^tf_r\,\dd r$. In both cases, we have that $Z\in C([0, T], L^2(\cA))$. In case (1) this is clear. In case (2), $Z$ is continuous in $L^1(\cA)$ and bounded, and $\|x\|_2^2\leq\|x\|_\infty\|x\|_1$. Fix $t$ and a partition $0=t_0<\cdots<t_J=t$, and write $\Delta Z_j:=Z_{t_{j+1}}-Z_{t_j}$, and similarly $\Delta S_j$ and $\Delta F_j$. Note that $\Delta F_j=\Delta Z_j-\Delta S_j\in L^2(\cA)$. Then
    \[
    	\|Z_t\|_2^2-\|Z_0\|_2^2=\sum\nolimits_j 2\re\langle \Delta Z_j, Z_{t_j}\rangle +\|\Delta Z_j\|_2^2.
    \]
    By Proposition~\ref{prop:itoisometry}, $\langle\Delta S_j, Z_{t_j}\rangle=0$, $\langle\Delta S_j, \Delta S_{j'}\rangle=0$ for $j\neq j'$, and $\sum_j\|\Delta S_j\|_2^2=\int_0^t\sum_k\|\psi^k_r\|^2\dd r$. Moreover, $\sum_j\langle\Delta F_j, Z_{t_j}\rangle=\int_0^t\langle f_r, Z_{r^-}\rangle\,\dd r$, where $r^-$ is the left endpoint of the partition interval containing $r$. As the mesh tends to zero, this tends to $\int_0^t\langle f_r, Z_r\rangle\,\dd r$. In case (1), this follows from continuity of $Z$ in $L^2(\cA)$. In case (2), it follows from Lemma~\ref{lem:boundedproduct}(1) and dominated convergence. It remains to consider $\sum_j\|\Delta Z_j\|_2^2-\|\Delta S_j\|_2^2$.

    In case (1), $\sum_j\|\Delta F_j\|_2^2\leq \max_j\|\Delta F_j\|_2\int_0^t\|f_r\|_2\,\dd r\to 0$, so by Cauchy--Schwarz
    \[
    	\Big|\sum\nolimits_j\|\Delta Z_j\|_2^2-\|\Delta S_j\|_2^2\Big|\leq \sum\nolimits_j 2\|\Delta S_j\|_2\|\Delta F_j\|_2+\|\Delta F_j\|_2^2\to 0.
    \]
    In case (2), substituting $\Delta S_j=\Delta Z_j-\Delta F_j$ gives $\|\Delta Z_j\|_2^2-\|\Delta S_j\|_2^2=2\re\langle\Delta F_j, \Delta Z_j\rangle-\|\Delta F_j\|_2^2\leq 2\re\langle\Delta F_j, \Delta Z_j\rangle$. Now
    \[
    	\sum\nolimits_j\langle\Delta F_j, \Delta Z_j\rangle=\int_0^t\langle f_r, Z_{r^+}-Z_{r^-}\rangle\,\dd r,
    \]
    where $r^+$ is the right endpoint. The differences $Z_{r^+}-Z_{r^-}$ are uniformly bounded and tend to zero in $L^2(\cA)$, uniformly in $r$. So this tends to zero by Lemma~\ref{lem:boundedproduct}(1) and dominated convergence.
\end{proof}

\begin{proof}[Proof of Lemma~\ref{lem:mixitoformula}]
    \textit{Reduction to simple coefficients.} Approximate the drifts $f, g$ and every factor $a, b$ of the noise coefficients by Lemma~\ref{lem:simpleapprox}, with the same bounds, and let $Z^{(n)}$ and $\tilde{Z}^{(n)}$ be the It\^o processes with the approximating coefficients and the same initial values. By Proposition~\ref{prop:itoisometry}, the estimate in the proof of Proposition~\ref{prop:BSbound}, and $\|\int_0^t(f^{(n)}_r-f_r)\,\dd r\|_2\leq T^{1/2}\|f^{(n)}-f\|_{L^2L^2}$, we have $Z^{(n)}_t\to Z_t$ in $L^2(\cA)$ uniformly in $t$, and similarly for $\tilde{Z}^{(n)}$. By Proposition~\ref{prop:BSbound}, $Z^{(n)}_t$ and $\tilde{Z}^{(n)}_t$ are bounded in operator norm, uniformly in $n\in\nnn$ and $t\in[0,T]$.

    Each term in the formula for $Z^{(n)}$ and $\tilde{Z}^{(n)}$ is built by products, tensor products and traces from finitely many factors that are bounded uniformly in $n$ and converge in $L^2([0, T], L^2(\cA))$. For instance, $(a^{(n)}\otimes b^{(n)})(\un\otimes\tilde{Z}^{(n)})=a^{(n)}\otimes b^{(n)}\tilde{Z}^{(n)}$ and $\llangle a^{(n)}\otimes b^{(n)}, c^{(n)}\otimes d^{(n)}\rrangle=\tau(b^{(n)}c^{(n)})a^{(n)}d^{(n)}$. As in the proof of \eqref{eq:momentperturb}, $\|x_1\cdots x_r-x'_1\cdots x'_r\|_2\leq C^{r-1}\sum_k\|x_k-x'_k\|_2$ for factors of operator norm at most $C$. Hence, the drift terms converge in $L^1([0, T], L^1(\cA))$, and the noise biprocesses converge in $L^2([0, T], L^2(\cA\overline{\otimes}\cA))$, so the noise terms converge in $L^2(\cA)$ by the It\^o isometry, Proposition~\ref{prop:itoisometry}. Thus, it suffices to prove the formula when $\psi^k, \eta^k$ are simple adapted biprocesses and $f, g$ are piecewise constant and adapted. Then $Z$ and $\tilde{Z}$ are bounded and continuous in $L^2(\cA)$.

	\smallskip
    \textit{Discrete product rule.} Fix $t$ and a partition $0=t_0<\cdots<t_J=t$ of mesh $h$ that refines the partitions of the coefficients. Write $\Delta Z_j=\Delta S_j+\Delta F_j$ for the noise and drift parts of $Z_{t_{j+1}}-Z_{t_j}$, and similarly $\Delta\tilde{Z}_j=\Delta\tilde{S}_j+\Delta\tilde{F}_j$. Then
    \[
    	Z_t\tilde{Z}_t-Z_0\tilde{Z}_0=\sum\nolimits_j \Delta Z_j\,\tilde{Z}_{t_j}+Z_{t_j}\Delta \tilde{Z}_j+\Delta Z_j\Delta \tilde{Z}_j.
    \]
    
    \textit{First-order sums.} Since $\tilde{Z}_{t_j}\in\cA_{t_j}$, we have 
    \[
    	\Delta Z_j\tilde{Z}_{t_j}=\int_{t_j}^{t_{j+1}}\sum_k(\psi^k_r(\un\otimes \tilde{Z}_{t_j}))\#\dd B^k_r+\int_{t_j}^{t_{j+1}}f_r\tilde{Z}_{t_j}\,\dd r,
    \] 
    and its sum $\sum_j\Delta Z_j\tilde{Z}_{t_j}$ converges in $L^2(\cA)$ to $\int_0^t\sum_k(\psi^k_r(\un\otimes \tilde{Z}_r))\#\dd B^k_r+\int_0^tf_r\tilde{Z}_r\,\dd r$ as $h\to 0$. This follows from the It\^o isometry, Proposition~\ref{prop:itoisometry}, since $\tilde{Z}$ is continuous in $L^2(\cA)$ and $\|\psi^k_r(\un\otimes x)\|\leq\sum_i\|a^k_{i, r}\|_2\|b^k_{i, r}\|_\infty\|x\|_2$ for $\psi^k_r=\sum_ia^k_{i, r}\otimes b^k_{i, r}$, which is bounded uniformly in $r$ for simple biprocesses. The same holds for $\sum_jZ_{t_j}\Delta \tilde{Z}_j$.

	\smallskip
    \textit{Second-order sum.} In $\sum_j\Delta Z_j\Delta\tilde{Z}_j$, the terms containing a drift part are negligible. Indeed, 
    \[
    	\|\Delta F_j\|_\infty\leq\int_{t_j}^{t_{j+1}}\|f_r\|_\infty \dd r\to 0\qquad\text{uniformly in $j$,}
    \]
    while $\sum_j\|\Delta F_j\|_\infty\leq\int_0^t\|f_r\|_\infty \dd r$ and $\sum_j\|\Delta \tilde{Z}_j\|_2^2$ stay bounded. Therefore, $\sum_j\|\Delta F_j\Delta \tilde{Z}_j\|_2\to 0$ by the Cauchy--Schwarz inequality, and similarly for $\Delta S_j\Delta \tilde{F}_j$. On $[t_j, t_{j+1}]$, write $\Delta S_j=\sum_k\psi^k_{t_j}\#\Delta B^k_j$ and $\Delta \tilde{S}_j=\sum_k\eta^k_{t_j}\#\Delta B^k_j$, with $\psi^k_{t_j}, \eta^k_{t_j}\in\cA_{t_j}\otimes\cA_{t_j}$ and $\Delta B^k_j:=B^k_{t_{j+1}}-B^k_{t_j}$. By \eqref{eq:condexpincrement}, applied to elementary tensors $a\otimes b$ and $c\otimes d$ and extended by bilinearity, we then find
    \[
    	\sfE_{\cA_{t_j}}\big(\Delta S_j\Delta \tilde{S}_j\big)=(t_{j+1}-t_j)\sum_k\llangle \psi^k_{t_j}, \eta^k_{t_j}\rrangle=\int_{t_j}^{t_{j+1}}\sum_k\llangle \psi^k_r, \eta^k_r\rrangle\,\dd r.
    \]
    The differences $D_j:=\Delta S_j\Delta \tilde{S}_j-\sfE_{\cA_{t_j}}(\Delta S_j\Delta \tilde{S}_j)$ satisfy $D_j\in L^2(\cA_{t_{j+1}})$ and $\sfE_{\cA_{t_j}}(D_j)=0$, so they are pairwise orthogonal. Since $\|\Delta B^k_j\|_\infty=2(t_{j+1}-t_j)^{1/2}$, we get $\|D_j\|_2\leq C(t_{j+1}-t_j)$, and hence $\|\sum_jD_j\|_2^2\leq C^2 th\to 0$. This gives
    \[
    	\sum_j\Delta Z_j\Delta \tilde{Z}_j\;\longrightarrow\;\int_0^t\sum_k\llangle \psi^k_r, \eta^k_r\rrangle\, \dd r\qquad\text{in $L^2(\cA)$},
    \]
    which proves the formula.
\end{proof}

\begin{proof}[Proof of Lemma~\ref{lem:pathlimitadapted}]
    \textit{(1)} By definition, $(\cB_t)$ is increasing, and $\cB_t$ contains $\imath(\cA_t)$ and $Y_{j, t}$.

	\smallskip
    \textit{(2)} Since $\imath$ is a trace-preserving $*$-homomorphism, $\imath(B^k_0)=0$, $\imath(B^k_t)\in\imath(\cA_t)\subseteq\cB_t$, and each increment $\imath(B^k_t-B^k_s)$ has the semi-circular distribution of variance $t-s$. Fix $s<t$. It remains to show that the von Neumann algebras $\cC_k:=W^*\big(\imath(B^k_t-B^k_s)\big)$, $k\in I$, and $\cB_s$ are free.

    By the Kaplansky density theorem and \eqref{eq:momentperturb}, freeness of unital $*$-algebras passes to the von Neumann algebras that they generate. The algebra $\cB_s$ is generated by the $*$-algebra $\mathcal{S}$ generated by $\imath(\cA_s)$ and the $Y_{j, r}$, $j\in J$, $r\leq s$, and $\cC_k$ is generated by the $*$-algebra $\mathcal{P}_k$ of polynomials in $\imath(B^k_t-B^k_s)$. So let $x_1, \dots, x_M$ be centered elements, each in $\mathcal{S}$ or in one of the $\mathcal{P}_k$, such that the consecutive elements lie in different algebras. We show that $\tau_\cB(x_1\cdots x_M)=0$.

    Each $x_a\in\mathcal{S}$ is of the form $p_a(\imath(b_1), \dots, \imath(b_l), Y_{j_1, r_1}, \dots, Y_{j_m, r_m})$ with $b_c\in\cA_s$ and $r_c\leq s$, and we set $x_a^{(n)}:=p_a(b_1, \dots, b_l, Y^{(n)}_{j_1, r_1}, \dots, Y^{(n)}_{j_m, r_m})$. Similarly, each $x_a\in\mathcal{P}_k$ is of the form $p_a(\imath(B^k_t-B^k_s))$, and we set $x_a^{(n)}:=p_a(B^k_t-B^k_s)$. Then,
    \begin{enumerate}[label=\textit{(\roman*)}]
    	\item $x_a^{(n)}\in\cA_s$ if $x_a\in\mathcal{S}$, since the paths $Y^{(n)}_j$ are adapted, and $x_a^{(n)}\in W^*(B^k_t-B^k_s)$ if $x_a\in\mathcal{P}_k$,
    	\item by Lemma~\ref{lem:curvelimit}(1), applied with the elements $b_c$ and $B^k_t-B^k_s$ of $\cA$, every joint moment of the $x_a^{(n)}$ converges to the corresponding joint moment of the $x_a$. In particular, we have that $c_a^{(n)}:=\tau_\cA(x_a^{(n)})\to\tau_\cB(x_a)=0$.
    \end{enumerate}
    As $\cA_s$ and the $W^*(B^k_t-B^k_s)$, $k\in I$, are free in $\cA$, \textit{(i)} gives
    \[
    	\tau_\cA\Big(\big(x_1^{(n)}-c_1^{(n)}\big)\cdots\big(x_M^{(n)}-c_M^{(n)}\big)\Big)=0\qquad\text{for all $n\in\nnn$.}
    \]
    Expanding the product and using \textit{(ii)}, we find that the left-hand side converges to $\tau_\cB(x_1\cdots x_M)$, which is therefore $0$.
\end{proof}

\bibliographystyle{abbrv}
\bibliography{refs}

\end{document}